\documentclass[12pt, reqno]{amsart}
\usepackage[margin=2cm]{geometry}
\usepackage{subfig}
\usepackage{bm}

\usepackage[colorlinks=true,linkcolor=blue,citecolor=blue,urlcolor=blue,citebordercolor={0 0 1},urlbordercolor={0 0 1},linkbordercolor={0 0 1}]{hyperref} 

\usepackage{amsmath,amsbsy,amssymb,amsbsy,amstext,verbatim,amsthm,mathrsfs,tikz-cd}
\usepackage[mathcal]{eucal}
\usepackage[all]{xy}
\usepackage{enumitem}

\theoremstyle{plain}
\newtheorem{thm}{Theorem}[section]

\newtheorem{cor}[thm]{Corollary}
\newtheorem{lemma}[thm]{Lemma}
\newtheorem{prop}[thm]{Proposition}

\newtheorem{defn}[thm]{Definition}

\newtheorem{definition}[thm]{Definition}

\newtheorem{remark}[thm]{Remark}

\newtheorem{example}[thm]{Example}

\theoremstyle{remark}

\makeatletter
\def\makeCal#1{\expandafter\newcommand\csname c#1\endcsname{\mathcal{#1}}}
\def\makeBB#1{\expandafter\newcommand\csname b#1\endcsname{\mathbb{#1}}}
\def\makeFrak#1{\expandafter\newcommand\csname f#1\endcsname{\mathfrak{#1}}}
\count@=0 \loop \advance\count@ 1 \edef\y{\@Alph\count@}
\expandafter\makeCal\y \expandafter\makeBB\y \expandafter\makeFrak\y
\ifnum\count@<26 \repeat

\newcommand {\id}{\operatorname{id}}
\newcommand{\coker}{\operatorname{coker}}
\newcommand{\im}{\operatorname{im}}

\newcommand {\Hom}{\operatorname{Hom}}
\newcommand {\lHom}{\operatorname{\mathcal{H}om}}

\newcommand{\End}{\operatorname{End}}
\newcommand{\lEnd}{\operatorname{\mathcal{E}nd}}
\newcommand {\Aut}{\operatorname{Aut}}
\newcommand {\<}{\langle}
\renewcommand {\>}{\rangle}
\newcommand{\half}{\tfrac{1}{2}}
\newcommand{\tensor}{\otimes}
\renewcommand{\O}{\mathscr{O}}
\newcommand{\isom}{\cong}

\newcommand{\SL}{\operatorname{SL}}
\newcommand{\GL}{\operatorname{GL}}

\newcommand{\lra}{\longrightarrow}
\newcommand{\lRa}[1]{\stackrel{#1}{\longrightarrow}}
\newcommand{\lLa}[1]{\stackrel{#1}{\longleftarrow}}
\newcommand{\Pic}{\operatorname{Pic}}
\newcommand{\Sym}{\operatorname{Sym}}
\renewcommand{\leq}{\leqslant}

\newcommand{\Spec}{\operatorname{Spec}}
\newcommand{\Ext}{\operatorname{Ext}}

\newcommand{\Coh}{\operatorname{Coh}}

\newcommand{\into}{\hookrightarrow}

\newcommand{\D}{D}
\newcommand{\Tw}{\operatorname{Tw}}
\newcommand{\tw}{\operatorname{tw}}
\newcommand{\Boom}{\operatorname{Boom}}
\newcommand{\Filt}{\operatorname{Filt}}
\newcommand{\Base}{\operatorname{Base}}
\newcommand{\ord}{\operatorname{ord}}

\newcommand{\per}{\operatorname{per}}
\newcommand{\supp}{\operatorname{supp}}
\newcommand{\bw}{\mathbf{w}}
\newcommand{\bn}{\mathbf{n}}

\newcommand{\bv}{\mathbf{v}}
\newcommand{\bs}{\mathbf{s}}
\newcommand{\bl}{{\boldsymbol\ell}}
\renewcommand{\Sym}{\operatorname{Sym}}

\newcommand{\NS}{\operatorname{NS}}

\newcommand{\Cone}{\operatorname{Cone}}
\newcommand{\DFilt}{\operatorname{DFilt}}
\newcommand{\rep}{\operatorname{rep}}

\newcommand{\Pairs}{\operatorname{Pairs}}
\newcommand{\ch}{\operatorname{ch}}
\newcommand{\bbR}{\mathbf{R}}
\newcommand{\bbL}{\mathbf{L}}
\newcommand{\vf}{\operatorname{vf}}
\newcommand{\ps}{\operatorname{ps}}
\renewcommand{\ss}{\operatorname{ss}}
\newcommand{\Hqe}{\operatorname{Hqe}}
\newcommand{\cHom}{\operatorname{\mathcal{H}om}}

\newcommand{\Isom}{\operatorname{Isom}}
\newcommand{\Ltensor}{\otimes}

\newcommand{\bcA}{\boldsymbol{\cA}}
\newcommand{\bcB}{\boldsymbol{\cB}}
\newcommand{\bcC}{\boldsymbol{\cC}}
\newcommand{\bcD}{\boldsymbol{\cD}}
\newcommand{\bcP}{\boldsymbol{\cP}}
\newcommand{\Fen}{\boldsymbol{F}}
\newcommand{\blob}{{\scriptscriptstyle{\bullet}}}
\newcommand{\Stab}{\operatorname{Stab}}
\newcommand{\Conn}{\operatorname{Conn}_q}
\newcommand{\Vect}{\operatorname{Vect}}
\newcommand{\rk}{\operatorname{rk}}
\newcommand{\Perf}{\operatorname{Perf}}

\begin{document}

\title{Boomerangs, elliptic curves and del Pezzo surfaces}
\author{Pierrick Bousseau}
\address{Mathematical Institute, University of Oxford, Andrew Wiles Building, Woodstock Road, Oxford OX2 6GG, UK}
\email{pierrick.bousseau@maths.ox.ac.uk}
\author{Tom Bridgeland}
\address{School of Mathematical and Physical Sciences, University of Sheffield, Hicks Building, Hounsfield Road, Sheffield S3 7RH, UK}
\email{t.bridgeland@sheffield.ac.uk}
\author{Luca Giovenzana}
\address{Department of Mathematics, University of Antwerp, Middelheimlaan 1, 2020 Antwerp, Belgium}
\email{luca.giovenzana@uantwerpen.be}
\begin{abstract}
We study moduli spaces of coherent sheaves on an elliptic curve $C$ equipped with a pair of filtrations with semistable factors of ascending slope. They arise naturally as spaces of generalised monodromy data for $q$-difference connections. They also parameterise what we call boomerangs: filtrations of the zero object in  $\D^b\Coh(C)$ with semistable factors of ascending phase. Our main result relates moduli spaces of boomerangs with certain fixed numerical types to complements of embeddings of $C$ as an anti-canonical divisor in a del Pezzo surface.
\end{abstract}
\maketitle
\setcounter{tocdepth}{1}

\tableofcontents


\section{Introduction}

This paper is concerned with moduli spaces parameterising coherent sheaves on an elliptic curve
$C$ equipped with a pair of \emph{ascending filtrations} (also called \emph{anti-Harder-Narasimhan filtrations}).  These objects can be more symmetrically viewed
as what we shall call \emph{boomerangs}: filtrations of the zero object in the derived category $\D^b\Coh(C)$
with semistable factors of ascending phase.
Our original motivation is that such objects arise naturally as
 generalised monodromy data for $q$-difference connections. Although this relation will play no role in the paper, 
 we include a brief exposition in Section \ref{qconn} below.

Our main result relates moduli spaces of boomerangs
of certain fixed numerical types to spaces of the form $Z\setminus C$, where $Z$ is a del Pezzo surface and $C\subset Z$ is an embedding of $C$ as an anti-canonical divisor.  When combined with the Riemann-Hilbert correspondence for $q$-difference connections \cite{BvdP}, it provides a description of the spaces of generalised monodromy data for the  $q$-difference connections appearing in the Lax description of the $q$-Painlev{\'e} equations.  

It is worth noting that derived category techniques will play an essential role in the proof of our main result.  In fact, given the original motivation, it is a surprise to find so many non-trivial aspects of the theory of derived categories appearing in our work. In particular, we make use of the periodicity of the Auslander-Reiten translation for a quiver of type $A$, the action of $\SL_2(\bZ)$ on the derived category of an elliptic curve, and the basic properties of exceptional collections on del Pezzo surfaces.

\subsection{Double ascending filtrations}

Let $C$ be a smooth complex projective curve of genus 1.   We denote by $r(E)$ and $d(E)$   the {rank} and {degree} of a coherent sheaf $E\in \Coh(C)$, and set $\ch(E)=(r(E),d(E))\in \bZ^2$. We define the slope  $\mu(E)=d(E)/r(E)$, where a torsion sheaf is taken to have slope $+\infty$.  Recall that a nonzero sheaf $E\in \Coh(C)$ is {semistable} if all proper subsheaves $0\neq A\subsetneq E$ satisfy $\mu(A)\leq \mu(E)$, and {stable} if this inequality is always strict. A semistable sheaf is {polystable} if it is a direct sum of stable sheaves.

\begin{definition}
\label{dintro}
A \emph{double ascending  filtration} on a sheaf $E\in \Coh(C)$ is a pair of filtrations
\[0=P_0\subset P_1\subset \cdots \subset P_p=E, \qquad 0=Q_0\subset Q_1\subset \cdots \subset Q_q=E,\]
such that $U_j=P_j/P_{j-1}$ and $V_k=Q_k/Q_{k-1}$ are  nonzero and semistable, with
\[\mu(U_1)< \cdots < \mu(U_p), \qquad \mu(V_1)< \cdots < \mu(V_q).\]
\end{definition}

To encode the numerical type of our filtrations we introduce the notion of a \emph{balanced seed}. This is an unordered collection   
of not necessarily distinct, non-zero elements $\bw=\{w_i:i\in I\}\subset \bZ^2$ satisfying $\sum_i w_i=0$.   Embedding $\bZ^2\subset \bR^2=\bC$ there is an associated lattice polygon obtained by joining the vectors $\sqrt{-1}\cdot w_i$ in anti-clockwise order of phase. 

 A double ascending filtration is called \emph{polystable} if the objects $U_j$ and $V_k$ are all polystable. We can then write the associated graded objects in the form
\[U=\bigoplus_{j=1}^p U_j=\bigoplus_{j\in J} A_j^{\oplus m_j}, \qquad V=\bigoplus_{k=1}^q V_k=\bigoplus_{k\in K} B_k^{\oplus n_k},\]
with the $A_j$ stable, pairwise non-isomorphic sheaves indexed by  $J$,  and similarly for the $B_k$.

 The \emph{numerical type}  or \emph{$N$-type} of a polystable double ascending filtration is  the balanced seed consisting of the vectors
 \[\bw=\{w_i:i\in I\}=\{+m_j\cdot \ch(A_j): j\in J\}\cup \{-n_k\cdot \ch(B_k):k\in K\}\subset \bZ^2.\]
 Once this $N$-type is fixed, there is a more refined,
continuous invariant, called the \emph{$K$-type}, consisting of the collection of nonzero elements \[\bs = \{s_i : i\in I\}=\{[A_j]:j\in J\}\cup \{-[B_k]:k\in K\}\subset K(C),\] in the Grothendieck group of $\Coh(C)$. This in fact determines the
stable objects $A_j$ and $B_k$ up to isomorphism. The definition of the $N$-type and $K$-type  of a double ascending filtration which is not polystable is more involved and will be explained in Sections \ref{vf} and \ref{sec:moduli}  below. 

We will focus attention on a class of balanced seeds which we call \emph{balanced seeds of del Pezzo
type}. There is a partially-defined operation called mutation on balanced seeds, and those of del
Pezzo type split into 10 mutation-equivalence classes (up to the natural action of $\GL_2(\bZ)$) which are in natural bijection with the 10
deformation classes of del Pezzo surfaces. 
The associated  lattice polygons  include the 16 reflexive
polygons.

A particular consequence of our main result 
is the following simpler statement.

\begin{thm}
\label{preview}
Fix a balanced seed $\bw$ of del Pezzo type. Consider the
moduli space of coherent sheaves on $C$ equipped with a double ascending filtration of $N$-type $\bw$ and  $K$-type $\bs$. Then for a generic choice of $\bs$ this moduli space is isomorphic
to (a trivial $\bC^*$-gerbe over) the complement $Z\setminus C$, where $Z$ is a del Pezzo surface of the deformation type defined by $\bw$, and $C\subset Z$ is an embedding as an anti-canonical divisor.
\end{thm}

We give a more complete statement in Theorem \ref{b} below.
It shows that, up to natural actions of the groups $\Aut(C)$ and $\Pic^0(C)$,  a dense open subset of the space of possible  ordered $K$-types
 naturally parameterises anti-canonical pairs $(Z,C)$ together with a framing of the N\'eron-Severi
group $\NS(Z)$. Thus all possible anti-canonical complements $Z\setminus C$ arise as moduli spaces of double ascending
filtrations.

\subsection{Boomerangs}
Let $\D(C)=\D^b\Coh(C)$ denote the bounded derived category of $C$. The data of a sheaf $E\in \Coh(C)$ with a double ascending filtration 
can be equivalently encoded in what we call a boomerang: a certain kind of filtration of the zero object in  $D(C)$.

An object $E\in \D(C)$ is called semistable if it is a shift of a semistable sheaf. We can similarly define what it means for $E\in \D(C)$ to be stable or polystable.
A semistable object $E\in \D(C)$ has a phase $\phi(E)\in \bR$, which is defined  by the relations $\tan(\pi \phi(E))=\mu(E)$ and $\phi(E)\in (-\half,\half]$ when $E\in \Coh(C)$, and then  extended to all semistable objects by requiring $\phi(E[k])=\phi(E)+k$. 

\begin{definition}
\label{below2}
A \emph{boomerang} of period $h\in \bN$ in $\D(C)$ is a sequence of morphisms 
\[0=R_0\lRa{f_1} R_1 \lRa{f_2}\cdots\lRa{f_{h-1}} R_{h-1}\lRa{f_h} R_h=0,\]
such that  $T_i=\Cone(f_i)$ is nonzero and semistable for each $1\leq i\leq h$  and \[\phi(T_1)<\phi(T_2)<\cdots<\phi(T_h)<\phi(T_1)+2.\]
\end{definition}

There is an operation on boomerangs of period $h$ which we call \emph{rotation}. If a boomerang has semistable factors $T_1,\ldots, T_h$ then the rotation has factors $T_2,\ldots,T_h,T_1[2]$. Rotating $h$ times has the same effect as the double shift $[2]$. The best way to define rotation is to view boomerangs as functors from the derived category of the $A_{h-1}$ quiver. Rotation then corresponds to pre-composition with the inverse of the Auslander-Reiten translation functor. 
In Section \ref{fi} we prove

\begin{thm}
\label{o}
There are natural equivalences of categories between the following objects (in each case the morphisms are taken to be isomorphisms):
\begin{itemize}
\item[(i)] coherent sheaves on $C$ equipped with double ascending filtrations,
\item[(ii)] boomerangs in $\D(C)$ with phases $\phi(T_i)\in (\phi, \phi+2]$ for some fixed $\phi\in \bR$,
\item[(iii)] rotation-equivalence classes of boomerangs in $\D(C)$.
\end{itemize}
\end{thm}

Although abstract, the notion of a boomerang is more symmetric than that of a double ascending filtration.  In particular, using the action of the group of (anti)-auto-equivalences of $\D(C)$, it is immediate that the moduli space of rotation-equivalence classes of boomerangs with fixed $N$-type $\bw=\{w_i:i\in I\}\subset \bZ^2$ depends only on the orbit of $\bw$ under the action of $\GL_2(\bZ)$. 

\begin{remark}
Definition \ref{below2} makes sense in any triangulated category $\D$ equipped with a stability condition. In this general setting boomerangs essentially coincide with the objects of the vertex category appearing in the work of Haiden, Katzarkov, Kontsevich and Pandit \cite[Section 2.5]{HKKP}. See also Remark \ref{genfilt} below.
\end{remark}

\subsection{Main results}
We now give a more detailed summary of our main results.
Let  $C$ be a smooth projective curve of genus 1, and $\bw = \{w_i : i \in I\}\subset \bZ^2$  a balanced seed. We can uniquely write $w_i = \ell_i\cdot v_i$ with $\ell_i\in \bN$ 
and $v_i\in \bZ^2$ primitive. A \emph{balanced $K$-lift} of $\bw$ is  a collection of elements $\bs=\{s_i:i\in I\}\subset  K(C)$ satisfying
\[\ch(s_i)=v_i, \qquad \sum_{i\in I} \ell_i\cdot s_i=0.\]
As with the balanced seed $\bw$ itself, this collection is unordered: two such collections are considered to be the same if they differ by a permutation $\sigma$ of the set $I$ satisfying $w_{\sigma(i)}=w_i$ for all $i\in I$. These permutations form a finite group $G_\bw$, which is trivial precisely if the elements of $\bw$ are pairwise distinct.

 We introduce a moduli space  $\Boom_\bw(C)$ parameterising coherent sheaves on $C$ equipped with a double ascending filtration of $N$-type $\bw$. We also define a space  $\Base_\bw(C)$ parameterising all possible balanced $K$-lifts of $\bw$.%

\begin{thm}
\label{routine}
\begin{itemize}
\item[(i)] The space $\Boom_\bw(C)$ is an algebraic  stack of finite type,

\item[(ii)] The polystable filtrations form an open substack $\Boom^0_\bw(C)\subset \Boom_\bw(C)$,

\item[(iii)] The space $\Base_\bw(C)$ is a smooth projective scheme, 

\item[(iv)] Sending a double ascending filtration to its $K$-type defines a  map
\begin{equation}
\label{intro_pi}
\pi\colon \Boom^0_\bw(C)\to \Base_\bw(C).\end{equation}
\end{itemize}
\end{thm}  

The proof of Theorem \ref{routine} is fairly routine, and we state it here mainly to introduce notation. However there is a small subtlety hiding in (ii) since  one would not normally expect polystable sheaves to be open in the stack of semistable sheaves. The reason (ii) holds is that when defining families of ascending filtrations we insist that the ranks of the endomorphism groups of the semistable factors are locally constant. Further explanations about this can be found in Section \ref{vf}. Let us also note here that the spaces $\Boom^0_\bw(C)$ and $\Base_\bw(C)$ carry natural actions of the group
\[\Aut^0\D(C)=\Aut(C)\ltimes \Pic^0(C),\]
where the group $\Aut(C)$ of automorphisms of $C$ acts by pullback, and the group $\Pic^0(C)$ acts by tensor product, and the map $\pi$ intertwines these actions. The action on $\Base_\bw(C)$ need not be free, and in what follows quotients by the group $\Aut^0\D(C)$ are always to be understood in the sense of stacks. 

Let us now assume that the balanced seed $\bw$ is of del Pezzo type. We refer to Definition \ref{defn_dp} below for the definition. Given a del Pezzo surface $Z$ we denote by $\NS(Z)=H^2(Z,\bZ)$ its N\'eron-Severi group. Choose a reference del Pezzo surface $Z_\bw$ of 
the deformation type determined by $\bw$. We then introduce a space $\Pairs_\bw(C)$  parameterising data \begin{itemize}
\item[(i)]  a del Pezzo surface $Z$,
\item[(ii)] an anti-canonical divisor $D\subset Z$ which is isomorphic to $C$,
\item[(iii)] an isometry $\theta\colon \NS(Z_\bw)\to \NS(Z)$ satisfying $\theta(K_{Z_\bw})=K_Z$.
\end{itemize}
In Section \ref{mdpp} we use a Torelli-type theorem for del Pezzo pairs to  prove

\begin{thm}
\label{thm_open_intro}
$\Pairs_\bw(C)$ is a  smooth Deligne--Mumford stack. Choosing a well-cut very strong exceptional collection on $Z_\bw$ defines a period map
\begin{equation*}p_\bw\colon \Pairs_\bw(C)\lra \Base_\bw(C)/\Aut^0\D(C).\end{equation*}
The image of this map is a dense open substack, and the map is a $G_\bw$-torsor over its image.
\end{thm}

Let $\cZ\setminus \cD\to \Pairs_\bw(C)$ be the universal family whose fibre over a point $(Z,D, \theta)$ is the complement $Z\setminus D$. We denote by
\[\eta\colon \Coh_0^1(\cZ\setminus \cD)\lra \Pairs_\bw(C)\]
the relative moduli stack of skyscraper sheaves on the fibres of this family. Its fibre over a point $(Z,D,\theta)$ is the product $(Z\setminus D)\times {\operatorname{B}}{\bC^*}$, where ${\operatorname{B}}{\bC^*}$ denotes the trivial $\bC^*$-gerbe.

\begin{thm}
\label{b}
There is a Cartesian diagram
\begin{equation}\label{eq_cart_intro}\begin{tikzcd}\Coh_0^1(\cZ\setminus \cD)\arrow{d}[swap]{\eta}\arrow{r}{b_\bw} &\Boom^0_\bw(C)/\Aut^0\D(C)\arrow{d}{\pi} \\ \Pairs_\bw(C) \ar{r}{p_\bw}& \Base_\bw(C)/\Aut^0\D(C)
\end{tikzcd}\end{equation}
in which $\pi$ is the map of Theorem \ref{routine}, and $p_\bw$ is the period map of Theorem \ref{thm_open_intro}.
\end{thm}

Taking fibres of the vertical arrows in the diagram \eqref{eq_cart_intro} recovers Theorem \ref{preview}. When the elements of $\bw$ are pairwise distinct, both horizontal arrows in the diagram \eqref{eq_cart_intro} are open embeddings. In the body of the paper the space $\Pairs_\bw(C)$ is denoted $\cM(Z_0,C)$, where $Z_0=Z_\bw$. Theorem \ref{thm_open_intro} is a consequence of Cor. \ref{cor_isom_base_star}. Theorem \ref{b} appears as Cor. \ref{cor_main_2}.

Let us say a few words about the proof of Theorem \ref{b}. For more details the reader should consult Section \ref{sec:bdp}. Suppose $\bE=(E_1,\ldots,E_n)$ is a very strong exceptional collection of bundles on a del Pezzo surface $Z$ with dual collection $\bF=(F^n,\ldots, F^1)$. Consider the collection $\bw$ of vectors
\[w_i=r(E_i)\cdot (r(F^i),c_1(F^i)\cdot (-K_Z))\in \bZ^2.\]
Then we prove, see Theorem \ref{thm_bijection}, that $\bw$ is a balanced seed of del Pezzo type, and that in fact, up to the natural action of $\GL_2(\bZ)$,  all balanced seeds of del Pezzo type arise in this way.

The map $b_\bw$ in the diagram \eqref{eq_cart_intro} is defined as follows. The exceptional collection $\bE$  induces a semi-orthogonal decomposition of $\D(Z)=\D^b\Coh(Z)$ and hence defines canonical filtrations of every object in $\D(Z)$ with factors which are direct sums of shifts of the objects $F^i$. Consider an embedding $s\colon C\into Z$ whose image is an anti-canonical divisor, and choose a point $x\in Z\setminus C$. 
Applying the functor $\mathbf{L} s^*$ to the canonical filtration of the skyscraper sheaf $\O_x$   defines a filtration of the zero object in $\D(C)$ whose factors are direct sums of the stable objects $\mathbf{L} s^*(F^i)$. We show that if $\bE$ satisfies an additional condition  (see Definition \ref{good}), this gives rise to  a boomerang of $N$-type $\bw$.

\subsection{Example: $\bP^2$}
\label{eggegg} 
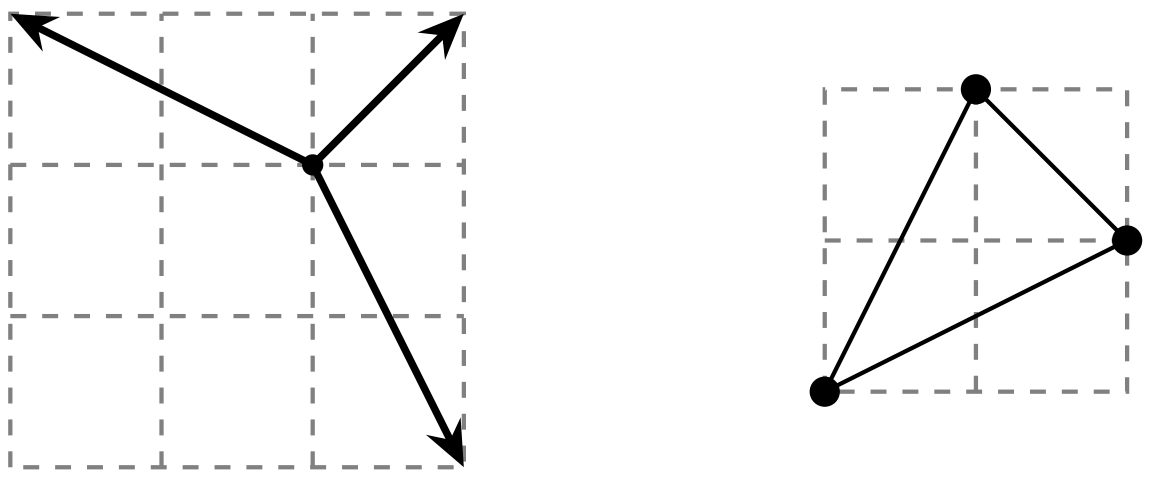
\begin{figure}[ht]
\begin{minipage}{0.22\textwidth}
    \centering 
\begin{tikzpicture}[scale=1, >={Stealth[length=3mm,width=2.5mm]}]
\draw[dashed, gray, thick] (-2,-2) rectangle (1,1);

\draw[dashed, gray, thick] (-1,-2) -- (-1,1);
\draw[dashed, gray, thick] (0,-2) -- (0,1);
\draw[dashed, gray, thick] (-2,-1) -- (1,-1);
\draw[dashed, gray, thick] (-2,0) -- (1,0);
\fill (0,0) circle (2pt);
\draw[->, line width=1.4pt] (0,0) -- (1,1);
\draw[->, line width=1.4pt] (0,0) -- (-2,1);
\draw[->, line width=1.4pt] (0,0) -- (1,-2);

\end{tikzpicture}
\end{minipage}
\begin{minipage}{0.32\textwidth}
\centering
\begin{tikzpicture}[scale=1]
\draw[dashed, gray, thick] (0,0) rectangle (2,2);
\draw[dashed, gray, thick] (1,0) -- (1,2);
\draw[dashed, gray, thick] (0,1) -- (2,1);
\draw[thick]
(0,0) -- (2,1) -- (1,2) -- cycle;
\fill (0,0) circle (0.10);
\fill (2,1) circle (0.10);
\fill (1,2) circle (0.10);
\end{tikzpicture}
\end{minipage}
 \caption{A balanced seed  of del Pezzo type corresponding to $\bP^2$ and the associated lattice polygon.\label{new_fig}}
\end{figure}

 Consider the balanced seed $\bw=\{(1,-2),(1,1),(-2,1)\}$ shown in Figure \ref{new_fig}.
It is of del Pezzo type and is in the mutation-equivalence class corresponding to $\bP^2$. Note that the vectors $w_i$ generate the usual toric fan for $\bP^2$. In this case  our moduli space is closely related to the moduli space of stable triples on an elliptic curve studied by Polishchuk in \cite{Poli}.

Double ascending filtrations of $N$-type $\bw$ take the form
\[0=P_0\subset P_1\subset P_2=E, \qquad 0=Q_0\subset Q_1=E,\]
with semistable factors $U_1=P_1$, $U_2=P_2/P_1$ and $V_1=E$ with Chern characters $(1,-2)$, $(1,1)$ and $(2,-1)$ respectively. Since all these vectors are primitive, the factors are automatically stable, and so the double filtration is polystable. The associated boomerangs are filtrations
\[
\begin{tikzcd}[column sep=small]
0 \arrow[rr] && P_1 \arrow[rr] \arrow[dl]   && P_2 \arrow[rr] \arrow[dl] && 0  \arrow[dl] \\
& U_1 \arrow[ul, dashed]  &&  U_2 \arrow[ul, dashed] && V_1[1] \arrow[ul, dashed]
\end{tikzcd}\]

The space $\Base_\bw(C)$ parameterises the possible $K$-theory classes of the factors $U_1,U_2$  and $V_1$. Since $[V_1]=[U_1]+[U_2]$ and the classes $[U_i]\in K(C)$ are equivalent data to the objects $U_i\in \Pic(C)$, we find that  \[\Base_\bw(C)=\Pic^{-2}(C)\times \Pic^1(C)\isom C^2.\]

Once we have fixed $U_1,U_2$, and hence also $V_1$, the corresponding fibre of the map $\pi$ from \eqref{intro_pi} parameterises short exact sequences
\begin{equation}\label{exten}0\lra U_1\lRa{f} V_1\lRa{g} U_2\lra 0\end{equation}
up to isomorphism, i.e. up to automorphisms of $U_1,U_2,V_1$ acting in the obvious way.

Since $\Hom_C(U_1,V_1)=\bC^3$ there is a $\bP^2$ family of nonzero maps $f$ up to scale. All these maps are injective, and if $\coker(f)$ is torsion-free then it is necessarily isomorphic to $U_2$. Thus the fibre of  $\pi$ is the space of nonzero maps $f$ with torsion-free cokernel, considered up to scale, modulo the trivial action of $\bC^*$. 
For each point $x\in C$ there is a short exact sequence
\[0\lra U_1\lRa{f} V_1\lRa{g} \O_x\oplus L\lra 0,\]
with $L\in \Pic^0(C)$ fixed by the condition $[\O_x]+[L]=[U_2]\in K(C)$. This gives an embedding $C\into \bP^2$ whose image is precisely the set of nonzero maps $f$ up to scale whose cokernel is not torsion-free.
Thus the fibre of the map $\pi$  we are interested in is isomorphic to $(\bP^2\setminus C)\times B\bC^*$, in agreement with Theorem \ref{b}.

\subsection{Link to $q$-difference connections}
\label{qconn}
A key motivation to study double ascending filtrations is that they arise naturally as generalised monodromy data of  $q$-difference connections. Although this relation will play no role in this paper, we give a brief summary of the link here. We refer to \cite{BvdP,Moch,SauloyBook, vdP} for more on this topic.

Fix $q\in \bC^*$ with $0<|q|< 1$ and consider the subgroup $q^{\bZ}\subset \bC^*$. 

\begin{defn}
A $q$-difference connection  is a $q^{\bZ}$-equivariant  algebraic bundle on $\bC^*$.
\end{defn}

Writing $m_q\colon \bC^*\to \bC^*$ for the automorphism $x\mapsto qx$, a $q$-difference connection is therefore  an algebraic vector  bundle $F$ on $\bC^*$ equipped with a bundle isomorphism $\lambda\colon F\to m_q^*(F)$. 
Since any bundle on $\bC^*$ is trivial, we can choose a basis
 $F\isom \O_{\bC^*}^{\oplus r}$, and the isomorphism $\lambda$ then becomes a matrix $\Lambda\in \GL_r(\bC[x^{\pm 1}])$. A section $s\in H^0(\bC^*,F)$ is then $\bZ$-invariant precisely if it satisfies the $q$-difference equation $s(qx)=\Lambda(x)s(x)$.

A more algebraic point of view on $q$-difference connections goes via  the non-commutative algebra \[\bC_q[x^{\pm 1}]:=\bC\<x^{\pm 1},y^{\pm 1}\>/(y x - q x y ).\] %
There is  an equivalence of categories between $q$-difference connections and left $\bC_q[x^{\pm 1}]$-modules which are free of finite rank as  $\bC[x^{\pm 1}]$-modules.
There are then obvious variations on the definition of a $q$-difference connection obtained by replacing  $\bC[x^{\pm 1}]$  by, for example, the field $\bC(x)$ of rational functions, or the field $\bC\{x\}$ of germs of meromorphic functions at $x=0$. In particular, the $q$-difference connections arising in applications are often defined by matrices $\Lambda(x)$ whose determinant has zeroes or poles in $\bC^*$, and therefore define modules over $\bC_q(x)$.

 In the category of complex manifolds the quotient $C_q=\bC^*/q^{\bZ}$ exists and is an elliptic curve. A $q$-difference connection on $\bC^*$ determines a  $\bZ$-equivariant holomorphic bundle on $\bC^*$, and hence a holomorphic bundle  $E$ on the quotient $C_q$. The $q$-difference connection contains more information than the associated bundle $E$ on $C_q$ however. In particular, there are two canonical filtrations 
\begin{equation}
\label{filt}0=P_0\subset P_1\subset \cdots \subset P_p=E, \qquad 0=Q_0\subset Q_1\subset \cdots \subset Q_q=E,\end{equation}
defined by the local behaviour of solutions near $x=0$ and $x=\infty$. 
These filtrations are obtained by base-changing from $\bC_q[x^{\pm 1}]$ to  $\bC_q\{x\}$ and $\bC_q\{x^{-1}\}$ respectively, where the results of Sauloy \cite{Sauloy} give canonical filtrations, which then induce ascending filtrations of the bundle $E$. 
 
Given an elliptic curve $C$ let us denote by $\Vect(C)^{++}$ the category of bundles on $C$ equipped with two filtrations whose factors are  semistable bundles of ascending phase. Each of the two filtrations should be viewed as a $\bQ$-filtration, with the steps in the filtration being indexed by the slopes of the corresponding factors. The morphisms in the category are then maps of bundles which preserve both $\bQ$-filtrations.  We denote by $\Conn(\bC^*)$ the category of $q$-difference connections.

\begin{thm}[{\cite[Theorem 1.1]{BvdP}}]
\label{qrh}
Sending a $q$-difference connection to the bundle $E$ equipped with the canonical filtrations \eqref{filt} defines an equivalence of categories
\[\Conn(\bC^*) \isom \Vect(C_q)^{++}.\]
\end{thm}

This result is an analogue of the Riemann-Hilbert correspondence for $q$-difference connections. The statement is due to Kontsevich and Soibelman  (see e.g. \cite{Ktalk}, \cite[Section 1.5.1]{Moch}). 
 There is a second version, also proved in \cite{BvdP}, which relates $q$-connections over $\bC(x)$ to bundles equipped with double ascending filtrations in which the last factor of each filtration is allowed to be a torsion sheaf: see \cite[Theorem 1.2 and Remark 5.6]{BvdP}. 

\subsection{Related work and further directions}

In this section we briefly describe some additional background context for our main results and mention some natural directions for further research.

\subsubsection{Analogy with Hitchin moduli spaces}

Via Theorem \ref{qrh}, the moduli spaces of boomerangs considered in this paper can be viewed as parameterising generalised monodromy data for $q$-difference connections on $\bC^*$. They should be thought of as being analogous to wild character varieties, which parameterise generalised monodromy data for flat connections on curves with possibly irregular singularities. In the terminology of non-abelian Hodge theory they are therefore Betti spaces.

The associated de Rham spaces parameterise $q$-difference connections on $\bC^*$, and the equivalence of Theorem \ref{qrh} should give rise to a Riemann-Hilbert map between the de Rham and Betti spaces which is an isomorphism of complex manifolds, but not of algebraic varieties.
The Dolbeault spaces are obtained by setting $q=1$  and parameterise multiplicative Higgs bundles, i.e. bundles equipped with an automorphism. 

The famous non-abelian Hodge correspondence of Hitchin \cite{Hitchin1987}, Donaldson \cite{Donaldson1987}, Corlette \cite{Corlette1988} and Simpson \cite{Simpson1992}, extended to the case of irregular singularities by Biquard and Boalch \cite{BiquardBoalch2004}, relates semistable Higgs bundles to solutions of Hitchin's equations, and leads to a smooth identification between the Dolbeault and de Rham moduli spaces, which then becomes a hyperk{\"a}hler manifold. The analogous structures in the world of $q$-connections were addressed in a deep work of Takuro Mochizuki \cite{Moch}. The role of solutions to Hitchin's equations is played by doubly periodic monopoles on $\bR^3$.  Moduli spaces of doubly periodic monopoles have been studied by Cherkis--Ward \cite{cherkis_ward} and Cherkis \cite{cherkis2014phases}. 

\subsubsection{$q$-Painlev{\'e} and del Pezzo type}
Under the equivalence of Theorem \ref{qrh}, fixing the balanced seed of a double ascending filtration corresponds to fixing the Newton polygon of the corresponding $q$-connection. This is analogous to fixing the discrete data associated to a flat connection, for example the gauge group $G$, the genus $g$ of the curve, and the orders of poles.

In the context of wild character varieties with $G=\SL_2(\bC)$ there is a residue map which records the monodromy of a local system at the unramified poles.  The fibres of this map are the symplectic leaves of the standard Poisson structure. 
When  $g=0$ there are 10 choices of pole orders for which these symplectic leaves  are surfaces. The corresponding fibres of the de Rham  spaces are Sakai surfaces of additive type \cite{Sak}, and the associated flat connections give the 10 Lax forms for the Painlev{\'e} equations. The symplectic leaves of the Dolbeault spaces are rational elliptic surfaces. 

There is an analogous list of 10  balanced seeds up to mutation and the action of $\SL_2(\bZ)$ which arise in the Lax descriptions of the $q$-Painlev{\'e} equations \cite{Murata}.  These are precisely the balanced seeds of del Pezzo type appearing in Theorems \ref{preview} and \ref{b}.  The map \eqref{intro_pi} should be thought of as being analogous to the residue map, and by Theorem \ref{b} its generic fibres are indeed symplectic surfaces. We do not know whether these are the only balanced seeds with this property.  The corresponding symplectic leaves of the de Rham spaces are the Sakai surfaces of multiplicative type \cite{Sak}, and the symplectic leaves of the Dolbeault spaces are the rational elliptic surfaces studied in  \cite{GG}.

The problem of describing the space of generalised monodromy data for the $q$-connections appearing in the Lax descriptions of the $q$-Painlev{\'e} equations has been discussed by several authors. Ohyama, Ramis, Sauloy \cite{ORS}, and Joshi and Roffelsen \cite{JR2} studied the case of $q$-Painlev{\'e} VI. In \cite{JR2} it was shown that the monodromy manifold is the complement of an elliptic curve in a smooth Segre surface, which is a del Pezzo surface of degree $4$. We will briefly revisit this example in our framework in Section \ref{eggy}. The example of $q$-Painlev{\'e} IV is discussed in \cite{JR1}.

\subsubsection{Five-dimensional SCFTs and Calabi--Yau threefolds}
Moduli spaces of boomerangs are expected to describe the Coulomb branches on $\mathbb R^3\times T^2$ of five-dimensional superconformal field theories (SCFTs) engineered by webs of 5-branes ending on 7-branes in IIB string theory, where the balanced seed of the boomerangs encodes the combinatorics of the brane web \cite{cherkis2014phases}. The same theories can be engineered by M-theory on some noncompact local Calabi–Yau threefolds. When the decorated lattice polygon of a balanced seed (see Section \ref{aa}) has no white dots, the corresponding Calabi--Yau threefold is toric \cite{aharony1998webs, LV}. The possibly non-toric Calabi–Yau threefolds corresponding to general decorated lattice polygons with white dots are constructed in \cite{AAB}, building on \cite{AAB_KSBA}, and are further studied in
\cite{arguz20265d, bourget20265d}, where they are referred to as \emph{generalized toric Calabi--Yau threefolds}. 
In particular, the 10 mutation-equivalence classes of balanced seeds of del Pezzo type correspond to the 10 rank-one five-dimensional SCFTs of $E_n$-type \cite{seiberg}, and the corresponding local Calabi--Yau threefolds are the 10 deformation classes of local del Pezzo surfaces \cite{IMS, morrison_seiberg}. 
Moreover, when the five-dimensional superconformal field theory admits a gauge-theoretic description, we expect the corresponding moduli space of boomerangs to be closely related to the elliptic Coulomb branches arising from a suitable elliptic cohomological generalization of the BFN (Braverman--Finkelberg--Nakajima) construction \cite{elliptic_zastava, webster2026geometry}.

\subsubsection{Deformation theory and CY2}
We expect the moduli spaces of boomerangs to admit a natural
relative CY2 structure, which should
lead to a symplectic structure on their smooth fibres over
$\Base_{\bw}(C)$. 
Assuming that generic boomerangs have only scalar
automorphisms, the dimension of $\Boom_{\bw}(C)$ after
rigidification should be
\[
2\left(
|\mathrm{Int}(\Delta)_{\bZ}|
-\sum_{i=1}^n \frac{\ell_i(\ell_i-1)}{2}
\right)+n-1,
\]
where $\Delta$ is the lattice polygon associated with $\bw$,
$|\mathrm{Int}(\Delta)_{\bZ}|$ is the number of lattice points contained in the interior of $\Delta$,
and $n$ is the number of elements of the seed. Since
$\dim \Base_{\bw}(C)=n-1$, the expected relative dimension
is twice the quantity in parentheses. In the case of balanced
seeds of del Pezzo type, this is consistent with Theorem~\ref{b},
which identifies the generic fibres with complements
$Z\setminus C$ of smooth anti-canonical divisors in del Pezzo
surfaces. Such complements carry a natural holomorphic
symplectic form, with a simple pole along $C$. We expect this form
to agree with the symplectic structure arising from the
deformation theory of boomerangs.

\subsubsection{Boomerangs in other categories}

As mentioned above, boomerangs can be defined in any triangulated category $\cD$ equipped with a stability condition $\sigma$, and form the objects of the vertex category of Haiden, Katzarkov, Kontsevich and Pandit \cite[Section 2.5]{HKKP}.  The case when $\cD$ is the bounded derived category of the $A_2$ quiver is discussed in \cite[Example 2.24]{HKKP}, following earlier work \cite{HKS}. In the most interesting case, when $\sigma$ has 3 stable objects up to shift, the vertex category is shown to be equivalent to the category of torsion sheaves on the complement of the $\mu_6$-orbifold point in the weighted projective line of type $(2,3,6)$.  It would be interesting to consider other categories $\cD$. In particular, it seems natural to expect a higher-dimensional version of our main results which would relate moduli spaces of boomerangs in the derived category of a K3 surface $X$  to complements of anti-canonical embeddings of $X$ in Fano 3-folds.

\subsection*{Conventions} We take $\bN=\{1,2,3,\dots\}$. We work over $\bC$. A variety is an integral scheme of finite type.

\subsection*{Acknowledgements} This paper owes a major debt to Maxim Kontsevich's talk \cite{Ktalk} which discussed a Riemann-Hilbert correspondence relating $q$-difference connections to coherent sheaves equipped with double ascending filtrations. Further information was gleaned from a talk of Yan Soibelman in 2025. The second author is grateful to  Fabrizio Del Monte for introducing him to $q$-difference connections, and to Bernhard Keller, Anya Nordskova and Marius van der Put for useful discussions.

\subsection*{Use of AI tools} This paper was written by the authors. After a complete draft existed, we used Anthropic's Claude (Fable 5.2) to read the manuscript critically. It identified several errors and gaps in the draft and proposed corrections, including to the statements of some results and to a number of proofs. The authors have checked all of these changes and take full responsibility for the contents of the paper.


\section{Preliminaries on derived categories}

This section contains some well-known results from the theory of derived categories that will be useful later. The three topics covered are the Auslander-Reiten translation of an $A$-type quiver,  auto-equivalences and semistable objects on elliptic curves, and exceptional collections on del Pezzo surfaces.

\subsection{Quivers of type $A$ }
\label{quiv}

Let $Q_h$ denote the quiver with vertices labelled by integers $1\leq i<h$ and with one arrow from vertex $i$ to vertex $i-1$ for each $1<i< h$. Thus $Q_h$ is a linear orientation of the $A_{h-1}$ Dynkin diagram. 

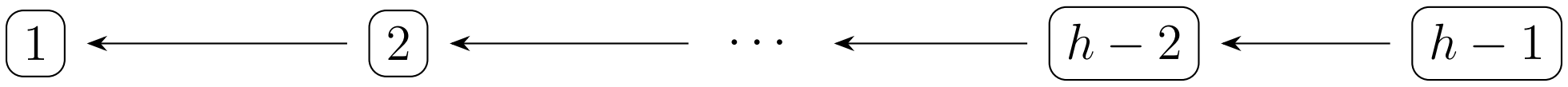
\[\begin{tikzpicture}[->, >=Stealth, node distance=3cm,
   shorten <=5pt, shorten >=5pt]
  \node[draw, rectangle, rounded corners] (1) {$1$};
  \node[draw, rectangle,rounded corners] (2) [right of=1] {$2$};
  \node (dots) [right of=2] {$\cdots$};
  \node[draw, rectangle,rounded corners] (h-2) [right of=dots] {$h-2$};
  \node[draw, rectangle,rounded corners] (h-1) [right of=h-2] {$h-1$};
  \draw (2) -- (1);
  \draw (dots) -- (2);
  \draw (h-1) -- (h-2);
  \draw (h-2) -- (dots);
\end{tikzpicture}
\]

Let $\rep(Q_h)$ be the abelian category of finite-dimensional $\bC$-representations of $Q_h$.
For integers $1\leq i\leq j<h$ we denote by $(ij)\in \rep(Q_h)$ the representation which assigns the vector space $\bC$  to all vertices $k$ in the range $i\leq k\leq j$, and the zero vector space at all other vertices, and which assigns the identity map to any arrow connecting two vertices in the range $i\leq k\leq j$.  

The  representations $P_i=(1 i)$ for $1\leq i <h$ are the indecomposable projective objects in $\rep(Q_h)$, and satisfy
\begin{equation}
\label{proj_hom}
\Hom_{Q_h}(P_{i},P_{j})=\begin{cases}\bC & \text{ if }i\leq j,\\
0 &\text{otherwise.}\end{cases}\end{equation}
The objects $W_i = (i i)$ are simple. For each $1<i < h$ there is a   short exact sequence
\begin{equation}
\label{proj_res}0\lra P_{i-1}\lRa{f_i} P_i\lra W_i\lra 0.\end{equation}

Let $\cC_h=\D^b\rep(Q_h)$ be the bounded derived category of $\rep(Q_h)$. This $\bC$-linear triangulated category has a Serre functor $\cS\in \Aut (\cC_h)$ and the composition $\tau=\cS\circ [-1]\in \Aut(\cC_h)$ is known as  Auslander-Reiten (AR) translation. Let us define $W_h=P_{h-1}[1]$.

\begin{prop}
\label{sun}
\begin{itemize}
\item[(i)] $\tau(W_i)\isom W_{i-1}$ for $1< i \leq h$ and $\tau(W_1)\isom W_h[-2]$.
\item[(ii)] $\tau^{h}\isom [-2]\in \Aut (\cC_h)$.
\end{itemize}
\end{prop}

\begin{proof}
Part (ii) is \cite[Theorem 8.2]{Kel}. Given this, to prove part (i) we just need to show that $\tau(W_i)=W_{i-1}$ for $1<i\leq h$. This is of course well-known, but since we couldn't find an explicit reference we give a proof.

An object $S\in \cC_h$ is isomorphic to the 1-dimensional representation $W_i$ precisely if 
\[\Hom_{Q_h}^k(P_j,S)=\begin{cases} \bC &\text{if   $k=0$ and $i=j$},\\ 0 &\text{otherwise,}\end{cases}\]
for all $1\leq j<h$. On the other hand, the functor $\tau$ satisfies
\[\Hom_{Q_h}^k(M,\tau(N))\isom \Hom_{Q_h}^{1-k}(N,M)^*,\]
for all objects $M,N\in \cC_h$.   Thus, using Kronecker delta notation, it is enough to show that
\[ 
\dim_{\bC} \Ext^k_{Q_h}(W_{i},P_j)=\delta_{k,1}\,\delta_{i-1,j},\]
for $1<i\leq h$ and $1\leq j<h$.
When $i=h$ this is immediate from \eqref{proj_hom}. When $i<h$ it  also follows from \eqref{proj_hom} using the  projective resolution \eqref{proj_res}.
\end{proof}

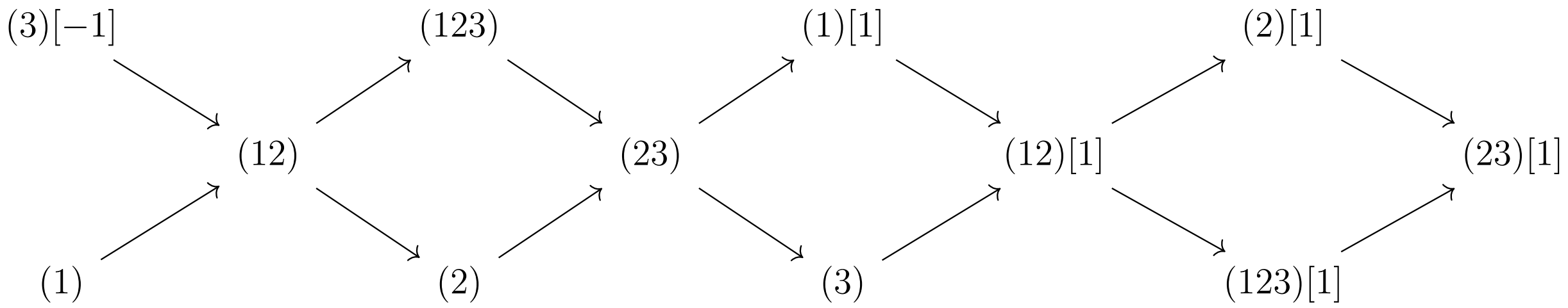
\begin{figure}[ht]
\begin{tikzpicture}[baseline= (a).base]
\node[scale=.9] (a) at (0,0){
\begin{tikzcd}
 (3)[-1]\ar[dr] && (123)\ar[dr] && (1)[1]\ar[dr] && (2)[1]\ar[dr] \\
 & (12)\ar[ur]\ar[dr] && (23)\ar[ur]\ar[dr] && (12)[1]\ar[ur]\ar[dr] && (23)[1] \\
 (1)\ar[ur] && (2)\ar[ur] && (3)\ar[ur] && (123)[1] \ar[ur]
\end{tikzcd}
};\end{tikzpicture}
\caption{\label{ar}A fundamental domain for the action of even shifts on the AR quiver of the category $\cC_4=\D^b\rep(A_{3}).$ The AR translation functor $\tau$ preserves the rows and moves objects one position to the left.}
\end{figure}

Note that the objects $W_1,\ldots , W_h$ and 
 their even shifts form the bottom row of the AR quiver of the category $\cC_h$ (see Figure \ref{ar}).

\subsection{Elliptic curves}
\label{stab}

 Let $C$ be a smooth projective curve of genus 1. We consider the abelian category of coherent sheaves $\Coh(C)$ and its bounded derived category $\D(C)=D^b\Coh(C)$.  Let $K(C)$ be the Grothendieck group of $\D(C)$ and equip it with the  Euler form
\[\chi(E_1,E_2):=\sum_{i\in \bZ} (-1)^i \dim_{\bC} \Hom^i_C(E_1,E_2),\]
which is skew-symmetric by Serre duality. The numerical Grothendieck group $N(C)$ is the quotient of $K(C)$ by the kernel of this form.
 
 We write  $r(E)$ and $d(E)$ for the rank and degree of a sheaf respectively.
 The Chern character defines a group homomorphism
\begin{equation}
\label{chmap}\ch=(r,d)\colon K(C)\to \bZ^2,\end{equation}
which, by Riemann-Roch,  descends to the numerical Grothendieck group and induces an isomorphism $N(C)\isom \bZ^2$. The image of the Euler form is the skew-symmetric form
\[\<(r_1,d_1),(r_2,d_2)\>=r_1d_2-r_2d_1.\]
There is an isomorphism of groups \begin{equation}
\label{ch0}\Pic^0(C)\to \ch^{-1}(0), \qquad L\mapsto [L]-[\O_C].\end{equation}

Let $\Aut \D(C)$ be the group of exact $\bC$-linear auto-equivalences of $\D(C)$. We set
\[\Aut^0 \D(C):=\Aut(C)\ltimes \Pic^0(C)\subset \Aut \D(C),\]
where the group  $\Pic^0(C)$ acts  by tensor product.
There is a short exact sequence of groups
\begin{equation}\label{ses}1\lra \Aut^0\D(C)\times \bZ\lra \Aut \D(C)\lra \SL_2(\bZ)\lra 0,\end{equation}
where $\bZ$ acts by powers of the second shift $[2]$, and the second map takes an auto-equivalence to its action on $N(C)\isom \bZ^2$. 

We assume that the reader is familiar with the basic definitions concerning Bridgeland stability conditions, see e.g. \cite{Stab}. Given a stability condition $\sigma=(Z,\cP)$ on a triangulated category $\cD$, and a phase $\phi\in \bR$, we denote by $\cP(\phi)\subset \cD$ the full subcategory of semistable objects of phase $\phi\in \bR$, and by $\cP((\phi,\phi+1])\subset \cD$ the full subcategory consisting of objects whose Harder-Narasimhan factors have phases in the interval $(\phi,\phi+1]$. This is the heart of a bounded t-structure on $\cD$, and in particular, an abelian category. We denote by $\phi(E)\in \bR$ the phase of a semistable object of $\cD$.

Specialising to the case $\cD=\D(C)$, we 
denote by $\Stab(C)$ the space of numerical, locally-finite  stability conditions on $\D(C)$. We recall  from \cite[Lemma 8.2]{Stab} the actions of the groups $\Aut \D(C)$ and $\widetilde{\operatorname{GL}}_2^+(\bR)$ on this complex manifold.

\begin{thm}
\label{orbit}
The space $\Stab(C)$ forms a single orbit under the action of $\widetilde{\GL_2^+}(\bR)$.
\end{thm}

\begin{proof}
See \cite[Theorem 9.1]{Stab}.
\end{proof}

It follows from Theorem \ref{orbit} that there is a well-defined class of semistable objects in $\D(C)$, independent of the choice of  stability condition. Moreover this class is preserved by all elements of $\Aut \D(C)$.

\begin{lemma}
\label{new_lemma}
\begin{itemize}
\item[(i)] If $E\in \D(C)$ is semistable then $E[p]\in \Coh(C)$ for some $p\in \bZ$,

\item[(ii)] $E\in \Coh(C)$ is semistable iff it is either a slope semistable bundle or a torsion sheaf,

\item[(iii)] $E\in \Coh(C)$ is stable iff it is either a slope stable bundle or a skyscraper sheaf $\O_x$.
\end{itemize}
\end{lemma}

\begin{proof}
These claims are immediate from the standard construction of stability conditions on $\D(C)$ explained in \cite{Stab}.
\end{proof}

\begin{lemma}
\label{inde}
\begin{itemize}
\item[(i)] If  $E\in \D(C)$ is nonzero there are implications
\[E\text{ stable } \implies E\text{ indecomposable } \implies E\text{ semistable } \]
\item[(ii)]
A nonzero object $E\in \D(C)$ is stable iff it is semistable and $\ch(E)\in \bZ^2$ is primitive.

\item[(iii)]Suppose $E_1,E_2\in \D(C)$ are stable. Then
\[[E_1]=[E_2]\in K(C)\iff E_1=E_2[2p]\text{ for some }p\in \bZ.\]
\end{itemize}
\end{lemma}

\begin{proof} For part (i) we can assume $E\in \Coh(C)$ is a sheaf. The first implication is then standard, and the second is easily proved by applying Serre duality  to a destabilising sequence. 

For (ii) we can apply an element of $\Aut \D(C)$ and using \eqref{ses} reduce to the case $r(E)=0$, when the claim is clear from Lemma \ref{new_lemma}.

One implication in (iii) is trivial, so suppose $[E_1]=[E_2]\in K(C)$. By \eqref{ses} we can apply an element of $\Aut \D(C)$ and reduce to the case $r(E_1)=r(E_2)=0$. Moreover by Lemma \ref{new_lemma}\,(i) we can take $E_i[2p_i]\in \Coh(C)$ for integers $p_i\in \bZ$, and it is enough to consider the case $p_1=p_2=0$. Then by Lemma \ref{new_lemma} (iii) we have $E_i=\O_{x_i}$,  and the claim follows from the isomorphism \eqref{ch0} together with the fact that the line bundle $\O_C(x_1-x_2)$ is trivial only if $x_1=x_2$. 
\end{proof}

It will often be convenient to fix a particular stability condition $\sigma=(Z,\cP)\in \Stab(C)$, for example so as to be able to speak about phases of semistable objects. We specify $\sigma$ by taking the central charge
\[Z(E)=r(E)+ d(E)\sqrt{-1},\]
and insisting  that the  subcategory $\cP((-\half,\half])\subset \D(C)$  coincides with  $\Coh(C)\subset \D(C)$.

If $S\in \D(C)$ is a stable object there is a corresponding spherical twist $\Tw_S\in \Aut \D(C)$. For every $E\in \D(C)$ there is a triangle
\[\Hom^{\blob}_C(S,E)\tensor S\lra E\lra \Tw_S(E).\]
We have $\Tw_S=\Tw_{S[n]}$ for all $n\in \bZ$, and $\Tw_S(S)=S$.

\begin{lemma}
\label{used}
Suppose $S_1,S_2\in \D(C)$ are stable objects and $\Phi\in \Aut \D(C)$.  Then  the objects $\Phi(S_i)$ are also stable. Moreover   
\[\phi(S_1)\leq \phi(S_2)\implies \phi(\Phi(S_1))\leq \phi(\Phi(S_2)),\]
and if the first inequality is strict, so is the second.
\end{lemma}

\begin{proof}
 Note that by definition, the action of $\widetilde{\operatorname{GL}}_2^+(\bR)$ on $\Stab(C)$ preserves stable objects and the orderings of phases. The claims then follow immediately from Theorem \ref{orbit} which implies that $\Phi(\sigma)=g\cdot \sigma$ for some $g\in \widetilde{\operatorname{GL}}_2^+(\bR)$. 
\end{proof}

\begin{lemma}
\label{preserve}
If $S\in \D(C)$ is stable and $\phi(S)=\phi$ then $\Tw_S(\cP((\phi,\phi+1]))=\cP((\phi,\phi+1])$.
\end{lemma}

\begin{proof}
Set $\cA=\cP((\phi,\phi+1])$ and take $E\in \cA$. We must show that $\Tw_S(E)\in \cA$. It is enough to consider the case when $E$ is semistable since any object of $\cA$ has a Harder-Narasimhan  filtration whose factors are semistable objects of $\cA$. We can then use Jordan-H{\"o}lder filtrations to further reduce to the case when $E$ is stable.
The assumption $E\in \cA$ implies $\phi(S)< \phi(E)\leq \phi(S)+1$. Since $\Tw_S(S)=S$ we can apply Lemma \ref{used} with $\Phi=\Tw_S$ to deduce that $\phi(S)< \phi(\Tw_S(E))\leq \phi(S)+1$.  This gives $\Tw_S(E)\in \cA$ as required. This shows that $\Tw_S(\cA)\subset \cA$, and since both of these subcategories are hearts of bounded t-structures on $\D(C)$, they must be equal. 
\end{proof}

\subsection{Del Pezzo surfaces}
\label{ec}

 Let $Z$ be a del Pezzo surface and denote by  $\D(Z)=\D^b\Coh(Z)$ the bounded derived category of coherent sheaves on $Z$. The Grothendieck group $K(Z)$
 is a free abelian group of rank $3\leq n\leq 11$, and is equipped with the Euler  form
 \[\chi(E_1,E_2):=\sum_{i\in \bZ} (-1)^i \dim_{\bC} \Hom^i_Z(E_1,E_2),\]
 which is neither symmetric nor skew-symmetric.

Given $E\in \Coh(Z)$ we  define the rank $r(E)$ and degree $d(E)=c_1(E)\cdot (-K_Z)$. This gives rise to a canonical map \[(r,d)\colon K(Z)\to \bZ^2.\] If $E$ is a torsion-free sheaf we define the slope  $\mu(E)=d(E)/r(E)\in \bQ$, and if $E$ is torsion we set $\mu(E)=+\infty$. 

We refer the reader to \cite{bondal} for the general theory of exceptional collections in triangulated categories, and to \cite{KN,KO} for the specific case of derived categories of del Pezzo surfaces. 

\begin{prop}
\label{pop}
Every exceptional object in $\D(Z)$ is a shift of an exceptional  sheaf $E$, and either
\begin{itemize}
\item[(i)] $E$ is a $\mu$-stable bundle or 
\item[(ii)] $E=\O_D(i)$ is the push-forward of a line bundle from an  exceptional curve $D\subset Z$.
\end{itemize}
Moreover, if $s\colon C\into Z$ is the embedding of a smooth anti-canonical divisor then 
$\bbL s^*(E)=s^*(E)$ is a stable sheaf on $C$.
\end{prop}

\begin{proof}
For the first statement see \cite[Props. 2.9 and 2.10]{KO}. The second  follows from \cite[Lemma 3.6]{KO} after noting that any bundle $E$ on $C$ satisfying $\Hom_C(E,E)=\bC$ is necessarily stable.
\end{proof}

\begin{prop}
\label{any}
Suppose $(E_1,E_2)$ is an exceptional pair of sheaves on $Z$. Then 
\[
\chi(E_1,E_2)=r(E_1)d(E_2)-r(E_2)d(E_1).\]
Moreover, the space $\Ext^p_Z(E_1,E_2)$ is nonzero for at most one $p\in \bZ$, and this $p$ lies in $\{0,1\}$. 
\end{prop}

\begin{proof}
The first statement follows from the anti-symmetrisation of the Riemann-Roch formula as in \cite[Section 1.1]{KO}. The second  is \cite[Cor. 2.11]{KO}.
\end{proof}
Prop. \ref{any} immediately implies that for an exceptional pair of sheaves $(E_1,E_2)$ on $Z$
\begin{itemize}
\item[(i)] $\Hom_Z(E_1,E_2)\neq  0\iff \mu(E_1)<\mu(E_2)$,
\item[(ii)] $\Ext^1_Z(E_1,E_2)\neq  0\iff\mu(E_1)>\mu(E_2)$,
\item[(iii)] $\Hom_Z^\blob(E_1,E_2)=0\iff \mu(E_1)=\mu(E_2)$.
\end{itemize}

Given a full exceptional collection $\bE=(E_1,\ldots,E_n)$ in $\D(Z)$ there is a unique dual full exceptional collection  $\bF=(F^n,\ldots, F^1)$ such that
\[\Hom^p_Z(E_i,F^j)=\begin{cases} \bC &\text{if } p=0\text{ and }i=j,\\0& \text{otherwise}.\end{cases}\]
Note that the natural indexing of the collection $\bF$ goes in the opposite direction to that of $\bE$. 

Assume now that the collection $\bE$ is strong. Set $E=\bigoplus_{i=1}^{n} E_i$ and introduce the non-commutative algebra $A=\End_Z(E)$. Let
\[ \cB=\{G\in \D(Z): \Hom^p_Z(E,G)=0\text{ unless }p=0\}.\]
Then $\cB\subset \D(Z)$ is the heart of a bounded t-structure and $\Hom_Z(E,-)$ gives an equivalence between $\cB$ and the category of finite-dimensional right $A$-modules. Under this equivalence the objects $E_i$ correspond to indecomposable projective modules, and the objects $F^j$ correspond to simple modules.  

A \emph{helix} on $Z$ is a sequence of objects $(E_i : i\in \bZ)$ in $\D(Z)$ such that
\begin{itemize}
\item[(i)] for each $i\in \bZ$ the corresponding \emph{thread} $(E_{i+1}, \ldots, E_{i+n})$ is a full exceptional collection,
\item[(ii)] $E_{i+n}=E_i\tensor \omega_Z^{-1}$ for all $i\in \bZ$.
\end{itemize}
Note that this is what was called a helix of type $(n,3)$ in \cite{BS}. Any full exceptional collection $(E_1,\ldots,E_n)$ extends uniquely to a helix $(E_i:i\in \bZ)$.

A helix $(E_i : i\in \bZ)$ on $Z$ is called \emph{geometric} if for all $i<j$
 \[\Hom^p_Z(E_i,E_j)=0\text{ unless }p=0.\]
 A full exceptional collection $\bE=(E_1,\ldots, E_n)$ in $\D(Z)$ is called \emph{very strong} if
\[\Hom^p_Z(E_i,E_j\tensor \omega_Z^{-k})=0,\]
for all $p\neq 0$ when $1\leq i,j\leq n$ and $k\geq 0$.
This is equivalent to the condition that $\bE$ arises as a thread in a geometric helix. 

\begin{prop} \label{prop_very_strong}
\begin{itemize}
\item[(i)] Suppose $\bE=(E_1,\ldots, E_n)$ is a very strong full exceptional collection in $\D(Z)$. Then there is a unique $p\in \bZ$ such that all objects $E_i[p]$ lie in $\Coh(Z)$. Moreover, each $E_i[p]$ is a bundle.

\item[(ii)] If $\bE=(E_1,\ldots, E_n)$ is a full exceptional collection  of bundles in $\D(Z)$, then $\bE$ is very strong precisely if 
\[\mu(E_1)\leq \mu(E_2)\leq \cdots \leq \mu(E_n)\leq \mu(E_1)+K_Z^2.\]
\end{itemize}
\end{prop}

\begin{proof}
Part (i) is \cite[Lemma 4.6]{bousseau2026geometric}, and part (ii) follows from \cite[Prop. 4.7]{bousseau2026geometric}.
\end{proof}

As reviewed in \cite[Prop. 4.8]{bousseau2026geometric}, very strong exceptional collections of bundles exist on every del Pezzo surface $Z$.

\begin{example}
The
exceptional collection of bundles $(\O,\O(1,0),\O(3,1),\O(4,1))$ on $\bP^1\times \bP^1$ is full and strong but not very strong. Indeed, we have 
$\mu(E_1)=0 \leq \mu(E_2)=2 \leq \mu(E_3)=8 \leq \mu(E_4)=10$, but $\mu(E_4)=10  > \mu(E_1)+K_Z^2=8$. 
\end{example}

We will use the following refinement of the notion of a very strong exceptional collection, obtained by requiring the final inequality in Prop. \ref{prop_very_strong}(ii) to be strict.

\begin{defn}
\label{good}
A very strong exceptional collection of bundles $\bE=(E_1, \dots, E_n)$ is called \emph{well-cut} if $\mu(E_n)<\mu(E_1)+K_Z^2$.
\end{defn}

Well-cut very strong exceptional collections of bundles always exist on del Pezzo surfaces by the following result.

\begin{lemma} \label{lem_well_cut}
Let $\bE=(E_1,\dots,E_n)$ be a very strong exceptional collection of bundles in $D(Z)$. Then the helix $(E_j: j\in\bZ)$ generated by $\bE$ contains a well-cut thread $(E_{i+1},\dots,E_{i+n})$ for some $i\in\bZ$.
\end{lemma}

\begin{proof}
By Prop. \ref{prop_very_strong}(ii), we have 
\[\mu(E_1)\leq \mu(E_2)\leq \cdots \leq \mu(E_n)\leq \mu(E_1)+K_Z^2\,.\]
Therefore, if $\bE$ is not well-cut, there exists a unique $1\leq r < n$ such that 
$\mu(E_n)=\mu(E_1)+K_Z^2=\dots =\mu(E_r)+K_Z^2$ and $\mu(E_n) <\mu(E_{r+1})+K_Z^2$. Then, since
\[ \mu(E_{n+r})
=\mu(E_r \otimes \omega_Z^{-1})=\mu(E_r)+K_Z^2=\mu(E_n)<\mu(E_{r+1})+K_Z^2\,,\]
the thread 
$(E_{r+1}, \dots, E_n, E_{n+1}, \dots, E_{n+r})$ is well-cut.
\end{proof}


\section{Boomerangs}
\label{fi}

In this section we consider boomerangs in the abstract setting of a  triangulated category $\cD$ equipped with a stability condition.  In later sections we  specialise to the case when $\cD=\D^b\Coh(C)$ is the bounded derived category of coherent sheaves on an elliptic curve.

 We will always make the technical assumption that $\cD$ is an algebraic triangulated category in the sense of Keller \cite[Section 3.6]{Kell}. This is the case, for example, whenever $\cD$ is the bounded derived category of an abelian category. This assumption will be used in Section  \ref{wednesday}  below.

We begin with the definition of a $\sigma$-boomerang of period $h\in \bN$. We  then give two alternative descriptions: as a double ascending filtration in an abelian category, and as an exact functor from the bounded derived category of the $A_{h-1}$ quiver (more precisely, a suitable enhancement of such).

Much of what we do in this section can also be found in the work of Haiden, Katzarkov, Kontsevich and Pandit \cite[Section 2.5]{HKKP}.
The objects of their vertex category $\cV(\sigma)$ are precisely the double ascending filtrations appearing in Definition \ref{df}. They also prove a version of the crucial boomerang rotation property Lemma \ref{bij}. The main difference in their treatment is that they consider general maps of filtrations rather than just isomorphisms: see Remark \ref{genfilt}.

\subsection{Boomerangs}
\label{subsection_boom}

  Let $\sigma=(Z,\cP)$ be a stability condition on a triangulated category $\cD$. 
\begin{definition}
\label{defn}
A \emph{boomerang} of period $h\in \bN$ is a sequence of morphisms  in $\cD$
\begin{equation}
\label{boom}0=R_0\lRa{f_1} R_1 \lRa{f_2}\cdots\lRa{f_{h-1}} R_{h-1}\lRa{f_h} R_h=0,\end{equation}
such that  $T_i=\Cone(f_i)$ is nonzero and semistable for each $1\leq i\leq h$  and \[\phi(T_1)<\phi(T_2)<\cdots<\phi(T_h)<\phi(T_1)+2.\]
\end{definition}

Given two  boomerangs 
$(R_\blob, f_\blob)$ and $(R'_\blob,f'_\blob)$
with the same period $h$, an isomorphism 
\[\theta_\blob\colon (R_\blob,f_\blob)\to (R'_\blob,f'_\blob)\] is a  collection of isomorphisms $\theta_i\colon R_i\to R'_i$ in $\cD$ fitting into a commutative diagram
\[\begin{tikzcd}[column sep=large]
R_0\ar{r}{f_1}\ar{d}{\theta_0} &R_1 \ar{r}{f_2}\ar{d}{\theta_1} &\cdots \ar{r}{f_{h-1}} & R_{h-1} \ar{d}{\theta_{h-1}}\ar{r}{f_{h}} &R_h \ar{d}{\theta_h}\\
R'_0\ar{r}{f'_{1}} &R'_1 \ar{r}{f'_2} &\cdots \ar{r}{f'_{h-1}} &  R'_{h-1} \ar{r}{f'_{h}} &R'_h 
\end{tikzcd}\]
We denote by $\Boom_h(\cD,\sigma)$ the category whose objects are boomerangs of period $h$, and whose morphisms are isomorphisms of boomerangs.

We define the \emph{phase range} of a boomerang as in Definition \ref{defn} to be the  interval $[\phi(T_1),\phi(T_h)]\subset \bR$. For each $\phi\in  \bR$ we define a full subcategory \[\Boom^\phi_h(\cD,\sigma)\subset \Boom_h(\cD,\sigma)\] whose objects are boomerangs with phase range contained in $(\phi,\phi+2]$.

We say that a boomerang as in Definition \ref{defn}  
is \emph{polystable} if each of the semistable factors $T_i$ is polystable, i.e. a direct sum of stable objects, which are then  necessarily of the same phase. 

\subsection{Double ascending filtrations}
Fix $\phi\in \bR$ and set $\cA:=\cP((\phi,\phi+1])\subset \cD$.  

\begin{definition}
\label{df}
A \emph{double ascending filtration} of an object $E\in \cA$  is a pair of filtrations in $\cA$
\begin{equation}
\label{df2}0=P_0\subset P_1\subset \cdots \subset P_p=E, \qquad 0=Q_0\subset Q_1\subset \cdots \subset Q_q=E,\end{equation}
such that $U_i=P_i/P_{i-1}$ and $V_i=Q_i/Q_{i-1}$ are nonzero and semistable, with
\[\phi(U_1)< \cdots < \phi(U_p), \qquad \phi(V_1)< \cdots < \phi(V_q).\]
We call  $p,q\in \bN$  the \emph{lengths} of the double filtration, and  $h=p+q$ the \emph{total length}.
\end{definition}

Suppose given objects $E,E'\in \cA$ equipped with double ascending filtrations $(P_\blob,Q_\blob)$ and $(P'_\blob,Q'_\blob)$, of lengths $p,q$ and $p',q'$ respectively. We say that an isomorphism $\theta\colon E\to E'$  is \emph{filtration-preserving}  if $\theta(P_i)=P'_i$ for  $1\leq i\leq p$ and $\theta(Q_j)=Q'_j$  for  $1\leq j\leq q$.  The existence of such an isomorphism implies  that $p=p'$ and $q=q'$.
 We denote by $\DFilt_h^\phi(\cD,\sigma)$ the category whose objects are objects of $\cA$ equipped with double ascending filtrations of total length $h$, and whose  morphisms are filtration-preserving isomorphisms. 

\begin{remark}
\label{genfilt}
Suppose given a stability condition $\sigma$ on a triangulated category $\cD$, and a heart $\cA=\cP((\phi,\phi+1])$ as above. In \cite[Section 2.5]{HKKP} the authors associate to this data  a vertex category $\cV(\sigma)$ consisting of objects of $\cA$ equipped with two  ascending filtrations exactly as in Definition \ref{df}. These filtrations are to be considered as $\bR$-filtrations, with the terms being indexed by the phases of the corresponding factors. The morphisms in $\cV(\sigma)$ are then morphisms in $\cA$ which preserve  both  $\bR$-filtrations.  A crucial fact proved in \cite[Lemma 4.13]{HKS} is that all morphisms of ascending filtrations are in fact strict, and it follows from this  that  $\cV(\sigma)$ is a finite-length abelian category. In this paper we will only need to consider the subcategory $\DFilt^\phi(\cD,\sigma)\subset \cV(\sigma)$ consisting of objects of $\cV(\sigma)$ and isomorphisms between them.
\end{remark}

\begin{prop}
\label{lem_doubly_filtered}
For any  $h\in \bN$ there is an equivalence of categories
\[\Boom_h^\phi(\cD,\sigma)\isom \DFilt_h^\phi(\cD,\sigma).\]
\end{prop}

\begin{proof}
Consider a boomerang of period $h$
\[0=R_0\lRa{f_1} R_1 \lRa{f_2}\cdots\lRa{f_{h-1}} R_{h-1}\lRa{f_h} R_h=0\]
with  phase range contained in $(\phi,\phi+2]$.   Introduce the factors $T_i=\Cone(f_i)$ and set $\phi_i=\phi(T_i)$. For $1\leq i<j\leq h$ we define \[f_{i,j}=f_j\circ \cdots f_{i+1}\colon R_i\to R_j.\]

 There is a unique index $0\leq p \leq  h$ such that $\phi_i\in (\phi,\phi+1]$ for $i\leq p$, and $\phi_{i}\in (\phi+1,\phi+2]$ for $i>p$. 
The cones of the maps $f_i$ fit into triangles
\begin{equation}
\label{hot}R_{i-1}\lRa{f_i} R_i \lra T_i.\end{equation}
We have $R_0=0$ and $T_i\in \cA$ for $1\leq i\leq p$, so by ascending induction  we get $R_i\in \cA$ for $1\leq i\leq p$, and this implies $p<h$. Similarly, since $R_h=0$ and $T_i[-1]\in \cA$ for $p< i\leq h$, by descending induction we get $R_i\in \cA$ for $p< i\leq h$, which implies $p>0$.
Thus $R_i\in \cA$ for all $1\leq i \leq h$ and the triangles \eqref{hot} define short exact sequences in $\cA$
    \begin{gather}0\lra R_{i-1}\lRa{f_i} R_i\lra T_i\lra 0,\qquad \ \ \ \ \; 1\leq i\leq p,\\
    0\lra T_i[-1]\lra R_{i-1}\lRa{f_i} R_i\lra 0, \qquad p< i\leq h.\end{gather}
     
Take $E=R_p\in \cA$ and set $q=h-p$. To define a double ascending filtration on $E$ we set
\[P_i=\im(f_{i,p})\subset E\text { for } 1\leq i \leq p, \qquad Q_i=\ker(f_{p,p+i})\subset E\text{ for }1\leq i \leq q.\] The factors of the two filtrations are \[P_i/P_{i-1}\isom T_i \text{ for } 1\leq i \leq p, \qquad Q_i/Q_{i-1}\isom T_{p+i}[-1]\text{ for }1\leq i\leq q,\]
and therefore satisfy the conditions of Definition \ref{df}.

This construction defines a functor \[\Boom_h^\phi(\cD,\sigma)\to \DFilt^\phi_h(\cD,\sigma),\] which is easily checked to be an equivalence. The inverse functor sends a double ascending filtration \eqref{df2} to the boomerang
\[0=P_0\to P_1\to\cdots\to P_{p-1}\to P_p=E=Q_q\to Q_q/Q_1\to \cdots\cdots \to Q_q/Q_{q-1}\to Q_q/Q_q=0,\]
whose semistable factors are the objects $U_i$ for $1\leq i\leq p$ and $V_i[1]$ for $1\leq i \leq q$. 
\end{proof}

\subsection{Categorical boomerangs}

In this section and the next we explain the relationship between boomerangs  and the derived categories of quivers of type $A$. We use the notation introduced in Section \ref{quiv}. In particular the quiver $Q_h$ is a linear orientation of the $A_{h-1}$ Dynkin diagram, $\rep(Q_h)$ is its category of finite-dimensional $\bC$-representations, and $\cC_h=\D^b\rep(Q_h)$.

Define $\cP_h\subset \rep(Q_h)\subset \cC_h$ to be the full subcategory consisting of the indecomposable projective objects $P_1,\ldots,P_{h-1}$.  For each $1<i<h$ choose a nonzero morphism $f_i\colon P_{i-1}\to P_i$.  We then have a chain of  morphisms in $\cP_h$
\begin{equation}
\label{chain}0=P_0\lRa{f_1} P_1\lRa{f_2} P_2\lra \cdots \lra P_{h-2}\lRa{f_{h-1}} P_{h-1}\lRa{f_h} P_h=0,\end{equation}
where we set $P_0=P_h=0$ and $f_1=f_h=0$.

We say that a functor $F\colon \cP_h\to \cD$ has the \emph{boomerang property} if for each $1\leq i \leq h$ the object $T_i=\Cone(F(f_i))$  is nonzero and semistable, and  
\begin{equation}
\label{phasess}\phi(T_1)<\phi(T_2)<\cdots<\phi(T_h)<\phi(T_1)+2.\end{equation}

Given small $\bC$-linear categories $\cA,\cB$ we denote by $\cHom(\cA,\cB)$ the category whose objects are  $\bC$-linear functors $ \cA\to \cB$ and whose morphisms are morphisms of functors (natural transformations). We denote by $\Isom(\cA,\cB)$ the subcategory with the same objects and whose morphisms are isomorphisms of functors.

Define $\Boom^{\#}_h(\cD,\sigma)$ to be the full subcategory of $\Isom(\cP_h,\cD)$ whose objects are  functors with the boomerang property. Applying such a functor $F$ to the chain of maps \eqref{chain} gives a boomerang in $\cD$. This defines a functor \begin{equation}
\label{functor}\chi\colon \Boom^{\#}_h(\cD,\sigma)\to \Boom_h(\cD,\sigma).\end{equation} Note that $\chi$ depends on the choices of the maps $f_i$ but different choices give isomorphic functors.

\begin{lemma}
\label{obv_fun}
The functor $\chi$ is an equivalence of categories.
\end{lemma}

\begin{proof}
This is immediate because, by \eqref{proj_hom}, all maps in $\cP_h$ are scalar multiples of either an identity map or a composite of the maps $f_i$.
\end{proof}

The AR translation $\tau$ defines a symmetry  of the derived category $\cC_h$ which is not visible at the level of the subcategory $\cP_h$. We would like to produce a version of Lemma \ref{obv_fun} that relates boomerangs to $\bC$-linear triangulated functors $\cC_h\to \cD$. Pre-composing with $\tau^{-1}$ will then allow us to define an interesting operation on boomerangs which we call rotation.

We say that a $\bC$-linear triangulated functor $F\colon \cC_h\to \cD$ has the boomerang property if the restriction to $\cP_h$ does. Note that this is the case precisely if the objects $T_i=F(W_i)$ are nonzero and semistable and satisfy \eqref{phasess}. Let us define $\Boom^\bigtriangleup_h(\cD,\sigma)$ to be the full subcategory of 
$\Isom(\cC_h,\cD)$ consisting of such functors. This category indeed has an action of $\bZ$ given by pre-composing with  $\tau^{-1}$. There is also a functor \begin{equation}
\label{chi1}\chi\colon \Boom^\bigtriangleup_h(\cD,\sigma)\to \Boom_h(\cD,\sigma),\end{equation}
obtained by restricting $F$ to $\cP_h\subset \cC_h$ and applying the functor \eqref{functor}. Unfortunately the functor \eqref{chi1} is not obviously an equivalence. The problem is the usual one with non-uniqueness of cones in triangulated categories: a functor $F\colon \cP_h\to \cD$ need not extend uniquely to a triangulated functor $F\colon \cC_h\to \cD$. 
To fix this problem we will need to consider dg categories. 

\subsection{Enhanced boomerangs}
\label{wednesday}
We follow the notation from  \cite[Section 4]{Kell}. All categories are linear over $\bC$. 
Given small dg categories $\bcA,\bcB$  we denote by $\cHom(\bcA,\bcB)$ the dg category of dg functors $\bcA\to \bcB$. There is also a derived version of this category denoted $\bbR \cHom(\bcA,\bcB)$ which is a well-defined object in the homotopy category  of dg categories $\Hqe$. The category of quasi-functors is the ordinary category $H^0(\bbR \cHom(\bcA,\bcB))$.  We write \[\bbR\Isom(\bcA,\bcB)\subset H^0(\bbR \cHom(\bcA,\bcB))\]
for the subcategory which has the same objects, and whose morphisms are the isomorphisms in $H^0(\bbR \cHom(\bcA,\bcB))$. There is a canonical functor
 \begin{equation}
 \label{h0}  H^0(\bbR\cHom(\bcA,\bcB))\to \cHom(H^0(\bcA),H^0(\bcB))\end{equation}sending a quasi-functor $\bcA\to \bcB$ to the induced functor  $H^0(\bcA)\to H^0(\bcB)$. 
 
We can view $\cP_h$ as a dg category $\bcP_h$ in which all morphisms have degree 0. The category $\bcC_h$ of twisted complexes in $\bcP_h$ is a   pre-triangulated category  which satisfies $H^0(\bcC_h)=\cC_h$. We also choose an enhancement of $\cD$, i.e. a pre-triangulated dg category $\bcD$ such that $H^0(\bcD)=\cD$. Given a quasi-functor $\Fen\colon \bcC_h\to \bcD$, we denote by $F\colon \cC_h\to \cD$ the image under the functor \eqref{h0}. Note that $F$ is automatically triangulated. We say that $\Fen$ has the boomerang property if $F$ does. 

\begin{definition}
The category $\Boom^\diamondsuit_h(\bcD,\sigma)$ of \emph{enhanced boomerangs} of period $h$ is the full subcategory of $\bbR \Isom(\bcC_h,\bcD)$ whose objects are quasi-functors with  the boomerang property.
\end{definition}

Given an enhanced boomerang  $\Fen\colon \bcC_h\to \bcD$ we can restrict the induced functor  $F\colon \cC_h\to \cD$ to the subcategory $\cP_h\subset \cC_h$ and so, via Lemma \ref{obv_fun}, obtain a boomerang in $\cD$.
This defines a functor \[\chi\colon \Boom^\diamondsuit_h(\bcD,\sigma)\to \Boom_h(\cD,\sigma).\]

\begin{prop}
\label{monday}
The functor $\chi$ is an equivalence of categories. 
\end{prop}

\begin{proof}
By \cite[Section 4.5]{Kell}, the canonical map $\bcP_h\to \bcC_h$ induces an equivalence of categories \[H^0(\bbR\cHom(\bcC_h,\bcD))\to H^0(\bbR\cHom(\bcP_h,\bcD)).\]
It is enough to consider boomerangs whose phase range is contained in a given interval $(\phi,\phi+2]$. There is then a heart $\cB=\cP((\phi,\phi+1])\subset \cD$ containing all the objects $R_i$ and $R'_i$.  We can then replace $\bcD$ by the corresponding full subcategory $\bcB$. Note that since $\cB$ is the heart of a t-structure, we have $\Hom^{i}_{\cB}(B_1,B_2)=0$ for all $B_1,B_2\in \cB$ and all $i<0$.  Applying Lemma \ref{dg} shows that \eqref{h0} defines an equivalence
\[H^0(\bbR\cHom(\bcP_h,\bcB))\to \cHom(\cP_h,\cB)\,.\] The result then follows from Lemma \ref{obv_fun}.
\end{proof}

We say that the cohomology of a  dg category $\bcA$ is concentrated in certain degrees if for all objects $a_1,a_2\in \bcA$ the graded vector space $H^\blob(\Hom^\blob_{\bcA}(a_1,a_2))$ is concentrated in these degrees. 

\begin{lemma}
\label{dg}
Let $\bcA$ and $\bcB$ be dg categories, and suppose that the cohomology of $\bcA$ is concentrated in degree 0 and the cohomology of $\bcB$ is concentrated in non-negative degrees. Then \eqref{h0} is an equivalence.
\end{lemma}

\begin{proof}
Since $\bcA$ is connective we can use \cite[Lemma 3.6]{Chen} to replace $\bcB$ by its connective cover. Since $\tau_{\leq 0}(\bcA)\to \bcA$ is a weak equivalence we can also replace $\bcA$ by its connective cover. Then $\bcA\to H^0(\bcA)$ is a weak equivalence, and similarly for $\bcB$, and we have reduced to the case when $\bcA$ and $\bcB$ are concentrated in degree 0.
It is then immediate that the natural functor
\begin{equation}
\label{morn}H^0(\cHom(\bcA,\bcB))\to \cHom(H^0(\bcA),H^0(\bcB))\end{equation}
is an equivalence. Now use the description of the category $H^0(\bbR\cHom(\bcA,\bcB))$ as a localisation of $H^0(\cHom(\bcA,\bcB))$ appearing just after \cite[Theorem 4.5]{Kell}. Since \eqref{morn} is an equivalence, no localisation is required, and we conclude that \eqref{h0} is also an equivalence. 
\end{proof}

\subsection{Rotations and auto-equivalences}

Recall the AR translation functor $\tau\colon \cC_h\to \cC_h$ from Section \ref{quiv}. Since it can be expressed as  a derived functor,  this functor lifts to a quasi-equivalence $\tau\colon \bcC_h\to\bcC_h$. Given an enhanced  boomerang $\Fen\colon \bcC_h\to \bcD$ its \emph{rotation} is defined to be the enhanced boomerang \[r(\Fen):=\Fen\circ \tau^{-1}\colon \bcC_h\to \bcD.\]
 Note that $r(\Fen)$ has the boomerang property thanks to Prop. \ref{sun}(i): if the boomerang defined by $\Fen$  has factors $T_1,\ldots, T_h$, where $T_i=F(W_i)$, then that defined by $r(\Fen)$ has factors $T_2,\ldots, T_{h},T_1[2]$.  Applying powers of $r$  defines an action of $\bZ$ on the category $\Boom^\diamondsuit_h(\bcD,\sigma)$. 
 We can use the equivalence of Prop. \ref{monday} to transfer this to an action on $\Boom_h(\cD,\sigma)$. Prop. \ref{sun}(ii) shows that $r^h$  has the same effect as  $[2]$.
 
 We say that two boomerangs $(R_\blob,f_\blob)$ and $(R'_\blob,f'_\blob)$  are \emph{rotation-equivalent} if $(R_\blob,f_\blob)\isom r^k(R'_\blob,f'_\blob)$ for some $k\in \bZ$. Comparing the phases of the factors shows that there is at most one $k\in \bZ$ for which this is true. 
We define a category $\Boom^{\circlearrowright}_h(\cD,\sigma)$ whose isomorphism classes are rotation-equivalence classes of   boomerangs of period $h$. The  objects are  boomerangs $(R_\blob,f_\blob)$, and  a morphism $(R_\blob,f_\blob)\to (R'_\blob,f'_\blob)$  is an isomorphism of  boomerangs $(R_\blob,f_\blob)\to r^k(R'_\blob,f'_\blob)$ for some $k\in \bZ$. Compositions are defined in the obvious way. 

\begin{lemma}
\label{bij}
For each $\phi\in \bR$ there is an equivalence of categories
\[\Boom_h^\phi(\cD,\sigma)\isom \Boom^{\circlearrowright}_h(\cD,\sigma).\]
\end{lemma}

\begin{proof}
There is an obvious faithful functor which is the identity on objects and morphisms. The fact that it is an equivalence follows immediately from the observation that  there is exactly one rotation of any given boomerang which has phase range contained in $(\phi,\phi+2]$.
\end{proof}

Suppose two stability conditions $\sigma_1,\sigma_2$ on $\cD$ lie in the same orbit of $\widetilde{\GL_2^+}(\bR)$. Then although the subcategory of $\cD$ consisting of semistable objects is the same for $\sigma_1,\sigma_2$, the definition of the phase $\phi_{\sigma_i}(E)$ of a semistable object $E\in \cD$ may be different. Nonetheless, given two semistable objects $E,F$ we have $\phi_{\sigma_1}(E)< \phi_{\sigma_1}(F)$ if and only if $\phi_{\sigma_2}(E)< \phi_{\sigma_2}(F)$. It follows that there is a canonical equivalence  $\Boom_h(\cD,\sigma_1)\isom \Boom_h(\cD,\sigma_2)$. This does not restrict to an equivalence between the subcategories $\Boom^\phi_h(\cD,\sigma_i)$ of boomerangs with constrained phase range, but it does commute with rotation and hence induces a canonical equivalence  $\Boom^{\circlearrowright}_h(\cD,\sigma_1)\isom \Boom^{\circlearrowright}_h(\cD,\sigma_2)$.

 Given  $\sigma\in \Stab(\cD)$ let us denote by $\Aut_{[\sigma]}(\cD)\subset \Aut(\cD)$ the subgroup of auto-equivalences which preserve the orbit $[\sigma]=\widetilde{\GL_2^+}(\bR)\cdot \sigma\subset \Stab(\cD)$. 
The above discussion then gives

\begin{lemma}
\label{do}
The group $\Aut_{[\sigma]}(\cD)$ acts naturally on the category $\Boom^{\circlearrowright}_h(\cD,\sigma)$.\end{lemma}

In the rest of the paper we will focus on the case $\cD=\D^b\Coh(C)$ with $C$ smooth projective curve of genus 1. Combining  Theorem \ref{orbit} with Lemma \ref{do} we find that the category $\Boom^{\circlearrowright}_h(\cD,\sigma)$ is independent of the choice of stability condition $\sigma\in \Stab(C)$, and  carries  a natural action of the full auto-equivalence group $\Aut \D(C)$. Via the sequence \eqref{ses} this essentially entails an action of the group $\SL_2(\bZ)$. Note that this action is not visible from the point of view of double ascending filtrations in the category $\Coh(C)$.


\section{Balanced seeds}

In this section we introduce the notion of a balanced seed, which  will be used later to encode the numerical types of  boomerangs on elliptic curves. In Sections \ref{aa} and \ref{bb} we describe two other combinatorial objects determined by a balanced seed,  namely a decorated lattice polygon and a quiver with positive dimension vector. In Section \ref{sec_symmetric_form} we introduce a partially-defined mutation operation on balanced seeds, and a certain  mutation-invariant symmetric bilinear form, which is used in  Section \ref{bsd} to define balanced seeds of del Pezzo type. These objects in fact coincide with the seeds of $q$-Painlev{\'e} type studied by Mizuno \cite{
Mizuno}, who showed that they split into 10 equivalence classes under mutation and the natural action of $\GL_2(\bZ)$. 

\subsection{Balanced seeds}

The basic combinatorial object we will be dealing with is the following: 

\begin{definition}\label{bs} A \emph{balanced seed} $\bw=\{w_i:i\in I\}\subset \bZ^2$  is a finite,  unordered collection of not necessarily distinct nonzero elements $w_i\in \bZ^2$ satisfying the balancing condition $\sum_i w_i=0$.
\end{definition}

More precisely, the collection $\bw$ is a multiset of elements of $\bZ^2\setminus\{0\}$, that is, an equivalence class of maps $I\to \bZ^2\setminus\{0\}$ with $I$ a finite set, where two maps $I_1\to \bZ^2\setminus\{0\}$ and $I_2\to \bZ^2\setminus\{0\}$ are equivalent precisely if they differ by a bijection $I_1\to I_2$. In what follows we will always have a fixed representative in mind, and by abuse of notation we denote it by the same symbol $\bw\colon I\to \bZ^2\setminus\{0\}$, writing $w_i$ for the image of an element $i\in I$. We denote by
\begin{equation} \label{eq_group}
G_{\bw}:=\prod_{u}\mathfrak S_{\{i\in I\,:\,w_i=u\}}
\end{equation}
the group of permutations of the set $I$ preserving this map, that is, the permutations $\sigma$ satisfying $w_{\sigma(i)}=w_i$ for all $i\in I$. Here $\mathfrak S_J$ denotes the group of permutations of a set $J$, and the product is over the distinct elements $u$ of $\bw$. The group $G_\bw$ is trivial precisely if the elements of $\bw$ are pairwise distinct.

Given a balanced seed $\{w_i:i\in I\}$ we can uniquely decompose  $w_i=\ell_i\cdot v_i$ with $\ell_i\in \bN$ and $v_i\in \bZ^2$ primitive. We will do this very many times in what follows.%

One way to visually represent a balanced seed   is to  draw the vectors $w_i\in \bZ^2$, and label them  with the  corresponding multiplicities $m(w_i)=|\{j\in I:w_i=w_j\}|\in \bN$. We call these diagrams \emph{seed diagrams.}

\begin{example}
\label{egg}
Consider the balanced seed $\bw=\{(2,0), (0,2), (-1,-1)^2\}\subset \bZ^2$ where we use power notation to denote the multiplicities $m(w_i)\in \bN$. This is an unordered collection of 4 elements of $\bZ^2$. The corresponding seed diagram is shown in Figure \ref{seed_diagram0}.
\vspace{.2cm}

\begin{figure}[ht]
\centering
\begin{tikzpicture}[scale=1, >={Stealth[length=3mm,width=2.5mm]}]
\draw[dashed, gray, thick] (-1,-1) rectangle (2,2);
\draw[dashed, gray, thick] (0,-1) -- (0,2);
\draw[dashed, gray, thick] (1,-1) -- (1,2);
\draw[dashed, gray, thick] (-1,0) -- (2,0);
\draw[dashed, gray, thick] (-1,1) -- (2,1);
\fill (0,0) circle (2pt);
\draw[->, line width=1.4pt] (0,0) -- (2,0);
\draw[->, line width=1.4pt] (0,0) -- (0,2);
\draw[->, line width=1.4pt] (0,0) -- (-1,-1);
\node at (-1.25,-1.24) {$2$};
\end{tikzpicture}
    \caption{A seed diagram. The label 2 indicates that this vector appears twice. \label{seed_diagram0}}
\end{figure}
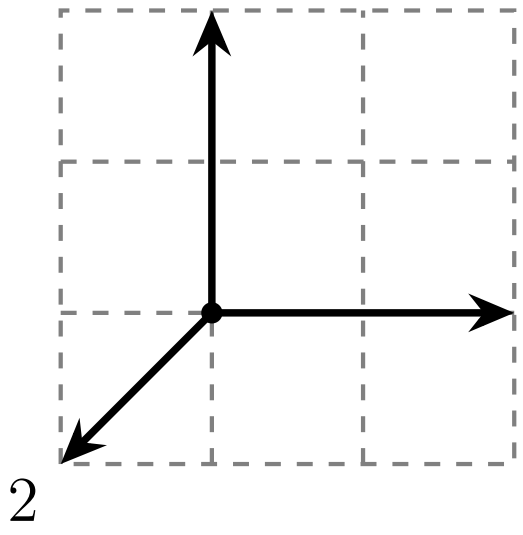
\end{example}

\begin{remark}Similar diagrams appear in the paper of Mizuno \cite{Mizuno}, although our conventions are slightly  different. Mizuno is interested in what we shall call balanced seeds of del Pezzo type. As explained just after Definition \ref{defn_dp} below, such balanced seeds are uniquely determined by the collection of primitive vectors $\{v_i:i\in I\}$. Mizuno draws these vectors $v_i\in \bZ^2$ and labels them with a number of stars giving their multiplicities. \end{remark}

\subsection{Decorated polygons}
\label{aa}

By a \emph{lattice polygon}  we mean a convex polygon $P\subset \bR^2$ whose vertices are elements of $\bZ^2$. 
We always consider lattice polygons up to translations. We denote the boundary of a lattice polygon by $\partial P\subset P$. By
a \emph{decoration} of  a lattice polygon $P$  we mean a map \[\kappa\colon \partial P\cap \bZ^2\to \{\pm 1\}\] such that if $p$ is a vertex of $P$ then $\kappa(p)=1$. 
We can  encode a decoration $\kappa$  geometrically by marking a point $p\in \partial P\cap \bZ^2$  black or white according to whether  $\kappa(p)=1$ or $-1$,  and we refer to elements of the subsets $\kappa^{-1}(1)$ and $ \kappa^{-1}(-1)$ as black and white dots respectively. By assumption, all vertices of $P$ are black dots. By a \emph{short-edge} of a decorated lattice polygon we mean a connected component of $\partial P\setminus \kappa^{-1}(1)$.

Let $\bw=\{w_i:i\in I\}\subset \bZ^2$ be a balanced seed. A \emph{cyclic ordering} of $\bw$ is an ordering $I=\{1,\ldots,n\}$ such that, after making the standard identification $\bR^2=\bC$, and choosing a branch of the argument function, we have
\[\arg(w_1)\leq \cdots \leq \arg(w_n)\leq \arg(w_1)+2\pi.\]
Choosing such an ordering we consider for each $1\leq i\leq n$ the oriented line segment $D_i\subset \bR^2$ connecting $0$ and  $\sqrt{-1}\cdot w_i$. This line segment contains $\ell_i-1$ internal lattice points which we label white, and two boundary lattice points which we label black.  We now translate the line segments $D_i$ and join them end to end in the given cyclic order. 
The balancing condition ensures that the result is a decorated lattice  polygon $(P,\kappa)$.

\begin{remark} 
Note that there is a certain ambiguity in the definition of $(P,\kappa)$: the order of the segments $D_i$ corresponding to elements $w_i$ of equal phase is not prescribed. Thus  $\bw$ defines a decorated lattice polygon up to the operation of  permuting the short-edges lying on any  given edge of the polygon.
\end{remark}

By construction, the elements $w_i$ of the balanced seed are in bijection with the short-edges of the decorated polygon $(P,\kappa)$. The element $\ell_i\in \bN$ is the lattice length of the corresponding short-edge, and $v_i\in \bZ^2$ is the primitive outward-pointing  normal vector.

 \begin{example}
The balanced seed $\bw$ of Example \ref{egg} gives rise to the decorated lattice polygon shown in Figure \ref{dec}. 
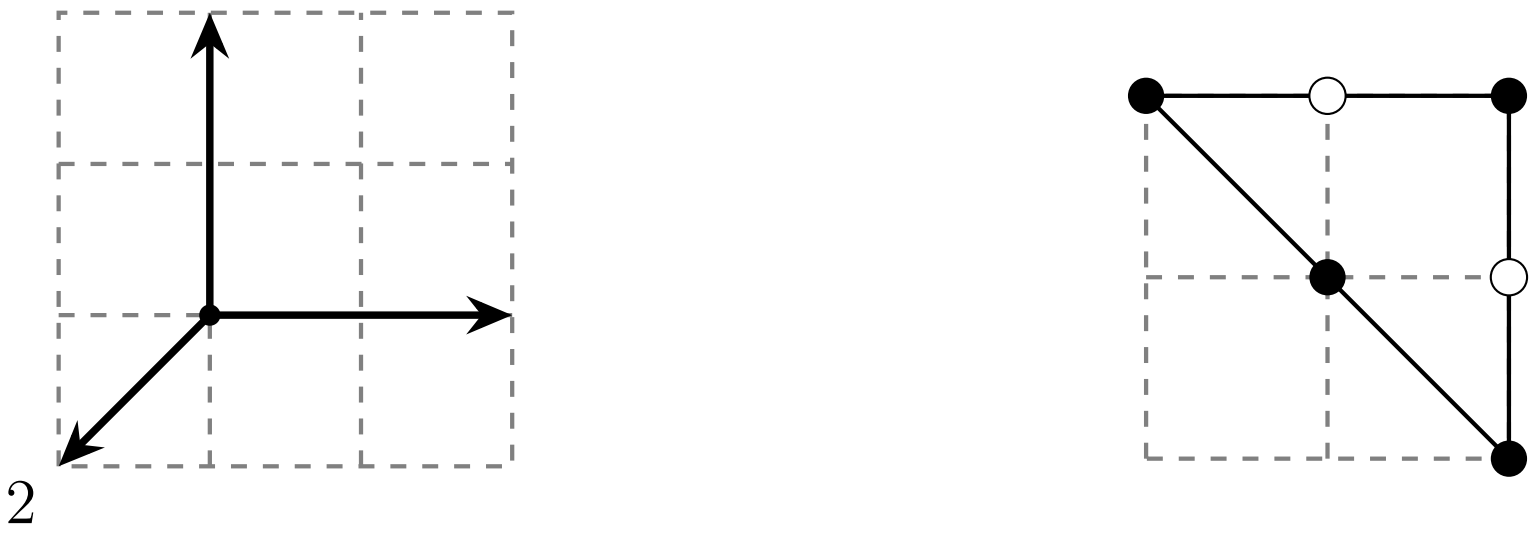
\begin{figure}[ht]
    \centering
\begin{minipage}{0.4\textwidth}
\centering
\begin{tikzpicture}[scale=1, >={Stealth[length=3mm,width=2.5mm]}]
\draw[dashed, gray, thick] (-1,-1) rectangle (2,2);
\draw[dashed, gray, thick] (0,-1) -- (0,2);
\draw[dashed, gray, thick] (1,-1) -- (1,2);
\draw[dashed, gray, thick] (-1,0) -- (2,0);
\draw[dashed, gray, thick] (-1,1) -- (2,1);
\fill (0,0) circle (2pt);
\draw[->, line width=1.4pt] (0,0) -- (2,0);
\draw[->, line width=1.4pt] (0,0) -- (0,2);
\draw[->, line width=1.4pt] (0,0) -- (-1,-1);
\node at (-1.25,-1.24) {$2$};
\end{tikzpicture}
\end{minipage}
\hspace{-.2cm}
\begin{minipage}{0.4\textwidth}
\centering
\begin{tikzpicture}[scale=1.2, >={Stealth[length=3mm,width=2.5mm]}]
\draw[dashed, gray, thick] (0,0) rectangle (2,2);
\draw[dashed, gray, thick] (1,0) -- (1,2);
\draw[dashed, gray, thick] (0,1) -- (2,1);
\draw[thick]
(0,2) -- (2,2) -- (2,0) -- cycle;
\fill (0,2) circle (0.10);
\fill[white](1,2) circle (0.10);
\draw(1,2) circle (0.10);
\fill (2,2) circle (0.10);
\fill[white](2,1) circle (0.10);
\draw(2,1) circle (0.10);
\fill (2,0) circle (0.10);
\fill (1,1) circle (0.10);
\end{tikzpicture}
\end{minipage}
    \caption{A seed diagram and the associated decorated lattice polygon.\label{dec}}
\end{figure}
\end{example}

\subsection{Quivers}
\label{bb}
Let us equip  $\bZ^2$  with the skew-symmetric form \[\<(a_1,b_1),(a_2,b_2)\>=a_1b_2-a_2b_1.\]
An unordered collection of nonzero elements $\bv=\{v_i:i\in I\}\subset \bZ^2$ determines a 2-acyclic quiver $Q$   whose set of vertices is $I$, and which has  
$\max(0,\<v_i,v_j\>)$
arrows from  vertex $i$ to vertex $j$. 

Given a balanced seed $\bw=\{w_i:i\in I\}$ we can write $w_i=\ell_i\cdot v_i$ with $\ell_i\in \bN$ and $v_i\in \bZ^2$ primitive, and apply the above construction to the vectors $\{v_i:i\in I\}$ to obtain a 2-acyclic quiver $Q$.  The collection $\bl=\{\ell_i:i\in I\}$
can then be naturally  interpreted as a  dimension vector for $Q$.

\begin{example}
The balanced seed $\bw$ of Example \ref{egg} gives rise to the quiver $Q$ shown on the right in Figure~\ref{seed_diagram}. The vertices $i\in I$ are labelled by the corresponding components $\ell_i\in \bN$ of the dimension vector $\bl$.
\begin{figure}[ht]
    \centering
\begin{minipage}{0.4\textwidth}
\centering
\begin{tikzpicture}[scale=1, >={Stealth[length=3mm,width=2.5mm]}]
\draw[dashed, gray, thick] (-1,-1) rectangle (2,2);
\draw[dashed, gray, thick] (0,-1) -- (0,2);
\draw[dashed, gray, thick] (1,-1) -- (1,2);
\draw[dashed, gray, thick] (-1,0) -- (2,0);
\draw[dashed, gray, thick] (-1,1) -- (2,1);
\fill (0,0) circle (2pt);
\draw[->, line width=1.4pt] (0,0) -- (2,0);
\draw[->, line width=1.4pt] (0,0) -- (0,2);
\draw[->, line width=1.4pt] (0,0) -- (-1,-1);
\node at (-1.25,-1.24) {$2$};
\end{tikzpicture}
\end{minipage}
\hspace{.3cm}
\begin{minipage}{0.4\textwidth}
\centering
 \begin{tikzpicture}[node distance=2.5cm,
    every node/.style={circle, draw, minimum size=1cm},
    arrow/.style={->, thick}]
\node (A) {$2$};
\node (B) [right of=A] {$2$};
\node (C) [below of=B] {$1$};
\node (D) [below of=A] {$1$};
\draw[arrow] (B) -- (A);
\draw[arrow] (C) -- (B);
\draw[arrow] (A) -- (C);
\draw[arrow] (A) -- (D);
\draw[arrow] (D) -- (B);
\end{tikzpicture}
\end{minipage}
    \caption{A seed diagram and the associated quiver. The vertices of the quiver are labelled by the  components of the dimension vector $\bl$.\label{seed_diagram}}
\end{figure}
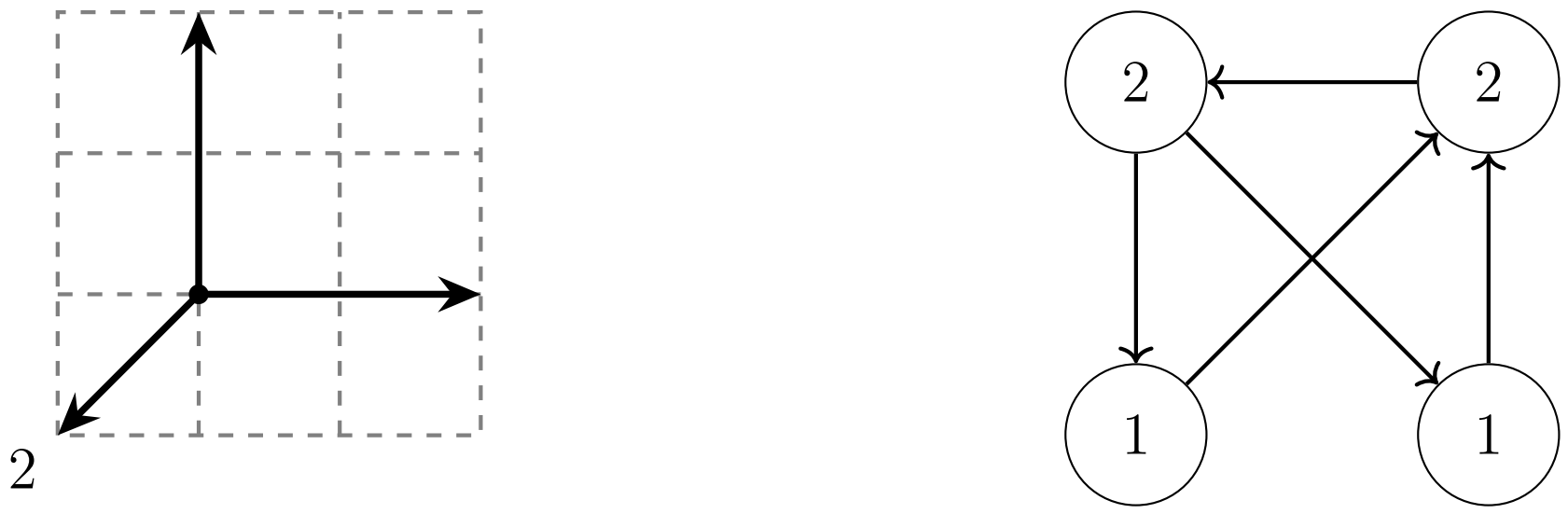
\end{example}

Given a balanced seed $\bw=\{w_i:i\in I\}\subset \bZ^2$  we consider the   free abelian group $\bZ^{I}=\bigoplus_{i\in I}\bZ e_i$, with basis elements $e_i$ indexed by the vertices $i\in I$, and the map
\[
    \rho\colon \bZ^I \rightarrow \bZ^2, \qquad 
   e_i\mapsto v_i\,.\]

 Note that the triple $(Q,\bl,\rho)$, considered up to the obvious notion of isomorphism, is  equivalent data to the balanced seed $\bw$, since  
 we can reconstruct $\bw$ by writing $w_i=\ell_i\cdot \rho(e_i)$. 

\begin{remark}There is an action of $\SL_2(\bZ)$ on balanced seeds obtained by acting on all elements $w_i\in \bZ^2$ simultaneously. Suppose we are only interested in a balanced seed $\bw$  up to this action. Under the additional assumption that the map $\rho$ is surjective this data is equivalent to the pair $(Q,\bl)$. But this statement may fail if the image of $\rho$ is a proper subgroup.
\end{remark}

\subsection{Symmetric form and mutations}
\label{sec_symmetric_form}

Suppose $\bv=\{v_i:i\in I\}$ is an unordered collection of nonzero elements of $\bZ^2$. We can define  a skew-symmetric form $\<-,-\>_{\bv}$ on the free abelian group $\bZ^I=\bigoplus_{i\in I} \bZ e_i$ by  setting  $\<e_i,e_j\>_{\bv}=\<v_i,v_j\>$.  
 If we also choose a cyclic ordering $I=\{1,\ldots,n\}$ as above we can  define a bilinear form $(-,-)_{\bv}$ on $\bZ^I$ by the formula
\begin{equation}
\label{eq_bilinear}
(e_i,e_j)_{\bv}=
\begin{cases}\<v_i,v_j\> & \text{ if }i>j,\\
1 & \text{ if }i=j,\\
0 & \text{ if }i<j.\end{cases}\end{equation}
Clearly the form $\<-,-\>_{\bv}$  is the skew-symmetrisation of $(-,-)_{\bv}$. In particular,  
  $(-,-)_\bv$ restricts to a symmetric form $[-,-]_{\bv}$ on the kernel $K_\bv\subset \bZ^I$ of $\<-,-\>_{\bv}$.

\begin{thm}
The symmetric form $[-,-]_{{\bv}}$ on the subgroup $K_\bv\subset \bZ^I$ depends only on the collection of vectors $\bv$, and not on the choice of cyclic ordering.
\end{thm}

\begin{proof}
See \cite[Theorem 7.1]{Fom} or \cite[Section 3]{Mizuno}.
\end{proof}

Take $k\in I$.
The mutation  of the collection $\bv=\{v_i:i\in I\}$ in the element $v_k$ is defined to be the collection $\bv'=\{v'_i:i\in I\}$, where
\[v'_i=\begin{cases}  v_i & \text{if }i\neq k \text{ and }\<v_i,v_k\><0,\\
v_i-\<v_k,v_i\> v_k&\text{if }i\neq k \text{ and }\<v_i,v_k\>\geq 0, \\
-v_k&\text{if }i=k.
\end{cases}\]
Note that $v'_i$ is indeed primitive because given an integer $p>1$, if $p$ divides $v'_i$, then  $p$ divides $\<v_k,v'_i\>=\<v_k,v_i\>$, and hence $p$ also divides  $v_i$, a contradiction.

The quivers $Q$, $Q'$ associated to the collections $\bv,\bv'$ are related by a mutation in the usual sense of cluster theory.

To compare the associated bilinear forms we introduce the automorphism $M$ of the group $\bZ^I$ defined by
\begin{equation}
\label{eq_M}
M(e_i)=\begin{cases} e_i+\max(0,\<v_i,v_k\>)\cdot e_k &\text{if }i\neq k,\\
-e_k&\text{if }i=k.\end{cases}\end{equation}
Let $\rho,\rho'\colon \bZ^I\to \bZ^2$ be the group homomorphisms sending $e_i$ to $v_i$ and $v'_i$ respectively. It follows immediately from the definition of the collection $\bv'$ that $\rho'\circ M=\rho$, and hence that  $\<M(x),M(y)\>_{\bv'}=\<x,y\>_{\bv}$ for all $x,y\in \bZ^I$. In particular, $M$ restricts to an isomorphism between the kernels $K_\bv$ and $K_{\bv'}$ of these forms.

The following non-trivial result shows that the  form $[-,-]_{\bv}$ is also a mutation invariant.

\begin{thm}
\label{thm_mut_inv}
The isomorphism $M\colon K_\bv\to K_{\bv'}$ identifies the symmetric forms $[-,-]_{\bv}$ and $[-,-]_{\bv'}$. That is, $[M(x),M(y)]_{\bv'}=[x,y]_{\bv}$ for all $x,y\in K_\bv$.
\end{thm}

\begin{proof}
See \cite[Theorem 7.1]{Fom} or \cite[Section 3]{Mizuno}.
\end{proof}

Let $\bw=\{w_i:i\in I\}\subset \bZ^2$ be a balanced seed,  and write $w_i=\ell_i\cdot v_i$ with $\ell_i\in \bN$ and $v_i\in \bZ^2$ primitive. Given $k\in I$ we can attempt to extend the above mutation rule by writing
\begin{equation}
\label{mutl}\ell'_i=\begin{cases} \ell_i & \text{if }i\neq k \\
-\ell_i+\sum_{j \in I} \ell_j\cdot \max(0,\<v_j,v_k\>)& \text{if }i=k.\end{cases}\end{equation}
In other words $\sum_i \ell'_i\cdot e_i=M(\sum_i \ell_i\cdot e_i)$, where $M$ is the automorphism \eqref{eq_M}. This preserves the balancing condition $\sum_i\ell_i\cdot v_i=0$, but the integer $\ell'_k$ need not be positive. We say that the  balanced seed $\bw$ is \emph{mutable} in the element $w_k$ if $\ell'_k>0$.

\begin{example}
    The balanced seed $\mathbf w =\{(0,-1)^2,(3,2), (-3,0)\}$ is not mutable in the element $(-3,0)$. Indeed $\ell'_4 = -1$, see Figure~\ref{non-mutable}.
\vspace{.3cm}
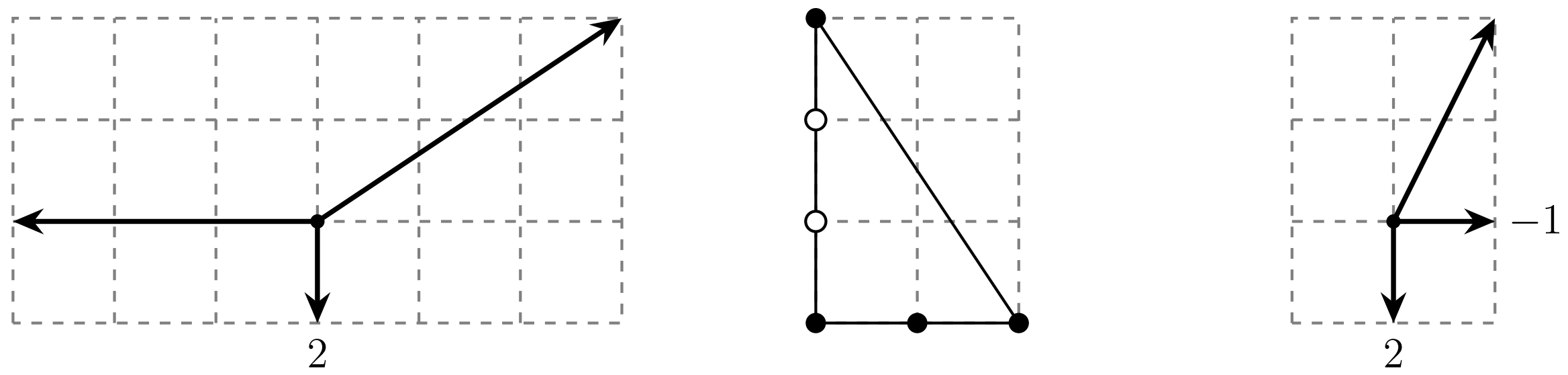
\begin{figure}[ht]
\centering
\hfill
\begin{minipage}{0.28\textwidth}
\centering
\begin{tikzpicture}[scale=1, transform shape, baseline={(current bounding box.south)},>={Stealth[length=3mm,width=2.5mm]}]
\path[use as bounding box] (-3,-1) rectangle (3,2);
\draw[dashed, gray, thick] (-3,-1) rectangle (3,2);
\draw[dashed, gray, thick] (-2,-1) -- (-2,2);
\draw[dashed, gray, thick] (-1,-1) -- (-1,2);
\draw[dashed, gray, thick] (0,-1) -- (0,2);
\draw[dashed, gray, thick] (1,-1) -- (1,2);
\draw[dashed, gray, thick] (2,-1) -- (2,2);
\draw[dashed, gray, thick] (-3,0) -- (3,0);
\draw[dashed, gray, thick] (-3,1) -- (3,1);
\fill (0,0) circle (2pt);
\draw[->, line width=1.4pt] (0,0) -- (3,2);
\draw[->, line width=1.4pt] (0,0) -- (0,-1);
\draw[->, line width=1.4pt] (0,0) -- (-3,0);
\node at (0, -1.3) {$2$};
\end{tikzpicture}
\end{minipage}
\hfill
\begin{minipage}{0.28\textwidth}
\centering
\begin{tikzpicture}[scale=1, baseline={(current bounding box.south)}]
\path[use as bounding box] (0,0) rectangle (2,3);
\draw[dashed, gray, thick] (0,0) rectangle (2,3);
\draw[dashed, gray, thick] (1,0) -- (1,3);
\draw[dashed, gray, thick] (0,1) -- (2,1);
\draw[dashed, gray, thick] (0,2) -- (2,2);
\draw[thick]
(0,0) -- (2,0) -- (0,3) -- cycle;
\fill (0,0) circle (0.10);
\fill (1,0) circle (0.10);
\fill (2,0) circle (0.10);
\fill (0,3) circle (0.10);
\fill[white] (0,1) circle (0.10);
\draw[thick] (0,1) circle (0.10);
\fill[white] (0,2) circle (0.10);
\draw[thick] (0,2) circle (0.10);
\end{tikzpicture}
\end{minipage}
\hspace{-0.03\textwidth}
\begin{minipage}{0.28\textwidth}
\centering
\begin{tikzpicture}[scale=1, baseline={(current bounding box.south)}, >={Stealth[length=3mm,width=2.5mm]}]
\path[use as bounding box] (-1,-1) rectangle (1,2);
\draw[dashed, gray, thick] (-1,-1) rectangle (1,2);
\draw[dashed, gray, thick] (0,-1) -- (0,2);
\draw[dashed, gray, thick] (-1,0) -- (1,0);
\draw[dashed, gray, thick] (-1,1) -- (1,1);
\fill (0,0) circle (2pt);
\draw[->, line width=1.4pt] (0,0) -- (1,2);
\draw[->, line width=1.4pt] (0,0) -- (0,-1);
\draw[->, line width=1.4pt] (0,0) -- (1,0);
\node at (0, -1.3) {$2$};
\node at (1.4, 0) {$-1$};
\end{tikzpicture}
\end{minipage}
\vspace{.3cm}
\caption{\label{non-mutable}A balanced seed $\mathbf w$ with associated decorated polygon. Mutation in the element $(-3,0)$ does not lead to a balanced seed. }
\end{figure}
\end{example}

In Section \ref{sec:mutations} below, we will lift this mutation operation to moduli spaces of boomerangs.

\subsection{Balanced seeds of del Pezzo type}
\label{bsd}
Let $\bw=\{w_i:i\in I\}\subset \bZ^2$ be a balanced seed, and write $w_i=\ell_i\cdot v_i$ with $\ell_i\in \bN$ and $v_i\in \bZ^2$ primitive. We can then define the form $[-,-]_{\bv}$ on the subgroup $K_\bv \subset \bZ^I$ as in the previous section.%

Observe that the balancing condition $\sum_i \ell_i v_i=0$ implies that the collection $\{\ell_i:i\in I\}$ defines an element $\bl=\sum_i \ell_i\cdot e_i\in \bZ^I$ which is contained in the  subgroup $K_{\bv}\subset \bZ^I$.

\begin{definition}
\label{defn_dp}
A balanced seed $\bw=\{w_i:i\in I\}\subset \bZ^2$ is \emph{of del Pezzo type} if
\begin{itemize}
\item[(i)] the form $[-,-]_{\bv}$ on $K_\bv\subset \bZ^I$ is positive semi-definite,
\item[(ii)] the vector $\bl\in K_\bv$ is primitive and generates the kernel of $[-,-]_{\bv}$.
\end{itemize}
\end{definition}

Note that a balanced seed of del Pezzo type is determined by the unordered collection of primitive vectors $\bv=\{v_i:i\in I\}$, since the elements $\ell_i\in \bN$ are   uniquely specified  by property (ii).

\begin{remark}
\label{thise}
By \cite[Lemma 2.4]{bousseau2026geometric}, the form $[-,-]_{\bv}$ defined above agrees with the negative of the intersection form introduced in \cite[Section 3.1]{Mizuno}. Combining this with \cite[Prop. 3.22]{Mizuno}, it follows 
that a balanced seed $\bw=\{w_i:i\in I\}\subset \bZ^2$ is of del Pezzo type if and only if the associated primitive elements $\bv=\{v_i:i\in I\}\subset \bZ^2$ form a seed of $q$-Painlevé type in the sense of Mizuno \cite[Def. 3.23]{Mizuno}.
\end{remark}

\begin{prop}
\label{prop_dp_mutable}
A balanced seed of del Pezzo type is mutable in any element and the result is again a balanced seed of  del Pezzo type.
\end{prop}

\begin{proof}
Let $\bw$ be a balanced seed of del Pezzo type, take $k\in I$, and define the collection $\bv'$ and the integers $\ell'_i$ as in Section \ref{sec_symmetric_form}. By \cite[Theorem 3.20]{Mizuno} together with \cite[Prop. 3.22\,(1)]{Mizuno}, the property of being of $q$-Painlevé type is invariant under mutation. In view of Remark \ref{thise}, it follows that $\bv'$ is the collection of primitive vectors associated to a balanced seed $\bw''$ of del Pezzo type. Let $\bl''\in K_{\bv'}$ be the corresponding vector: it has positive components, and is a primitive generator of the kernel of the form $[-,-]_{\bv'}$. By Theorem \ref{thm_mut_inv} the element $M(\bl)=\sum_i \ell'_i \cdot e_i$ is also a primitive generator of this kernel, and so $M(\bl)=\pm \bl''$. Since $\ell'_i=\ell_i>0$ for $i\neq k$ the sign must be positive. Thus $\ell'_k>0$, so that $\bw$ is mutable in the element $w_k$, and the mutated seed coincides with $\bw''$.
\end{proof}

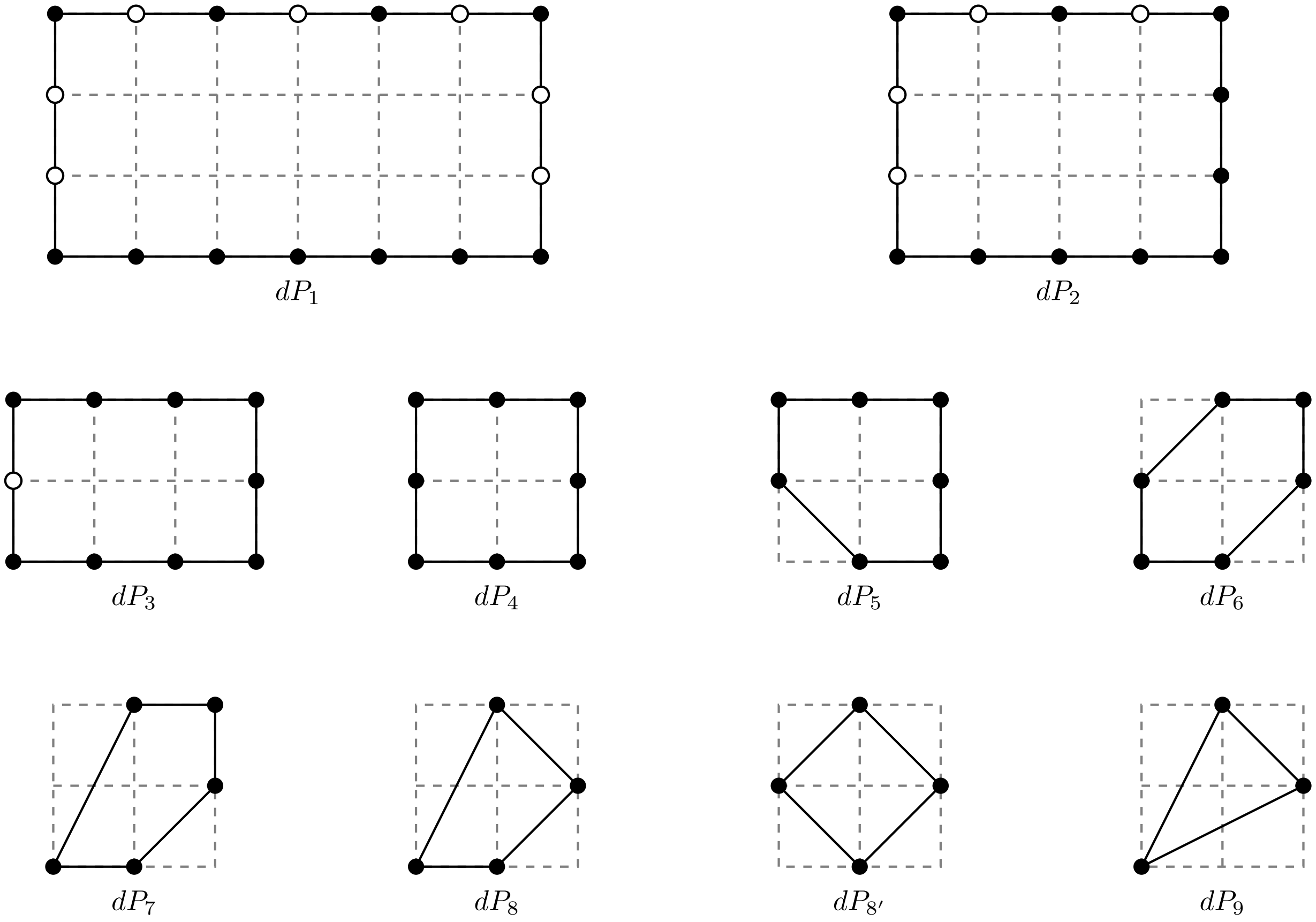
\begin{figure}[ht]
\captionsetup[subfigure]{labelformat=empty}
\centering
\subfloat[$dP_1$]{
\begin{minipage}{0.45\textwidth}
\centering
\begin{tikzpicture}[scale=1]
\draw[dashed, gray, thick] (0,0) rectangle (6,3);
\draw[dashed, gray, thick] (1,0) -- (1,3);
\draw[dashed, gray, thick] (2,0) -- (2,3);
\draw[dashed, gray, thick] (3,0) -- (3,3);
\draw[dashed, gray, thick] (4,0) -- (4,3);
\draw[dashed, gray, thick] (5,0) -- (5,3);
\draw[dashed, gray, thick] (0,1) -- (6,1);
\draw[dashed, gray, thick] (0,2) -- (6,2);
\draw[thick]
(0,0) -- (6,0) -- (6,3) -- (0,3) -- cycle;
\fill (0,0) circle (0.10);
\fill (1,0) circle (0.10);
\fill (2,0) circle (0.10);
\fill (3,0) circle (0.10);
\fill (4,0) circle (0.10);
\fill (5,0) circle (0.10);
\fill (6,0) circle (0.10);
\fill (0,3) circle (0.10);
\fill (2,3) circle (0.10);
\fill (4,3) circle (0.10);
\fill (6,3) circle (0.10);
\fill[white] (0,1) circle (0.10);
\fill[white] (0,2) circle (0.10);
\fill[white] (6,1) circle (0.10);
\fill[white] (6,2) circle (0.10);
\fill[white] (1,3) circle (0.10);
\fill[white] (3,3) circle (0.10);
\fill[white] (5,3) circle (0.10);
\draw[thick] (0,1) circle (0.10);
\draw[thick] (0,2) circle (0.10);
\draw[thick] (6,1) circle (0.10);
\draw[thick] (6,2) circle (0.10);
\draw[thick] (1,3) circle (0.10);
\draw[thick] (3,3) circle (0.10);
\draw[thick] (5,3) circle (0.10);
\end{tikzpicture}
\end{minipage}
}
\hfill
\subfloat[$dP_2$]{
\begin{minipage}{0.45\textwidth}
\centering
\begin{tikzpicture}[scale=1]
\draw[dashed, gray, thick] (0,0) rectangle (4,3);
\draw[dashed, gray, thick] (1,0) -- (1,3);
\draw[dashed, gray, thick] (2,0) -- (2,3);
\draw[dashed, gray, thick] (3,0) -- (3,3);
\draw[dashed, gray, thick] (0,1) -- (4,1);
\draw[dashed, gray, thick] (0,2) -- (4,2);
\draw[thick]
(0,0) -- (4,0) -- (4,3) -- (0,3) -- cycle;
\fill (0,0) circle (0.10);
\fill (1,0) circle (0.10);
\fill (2,0) circle (0.10);
\fill (3,0) circle (0.10);
\fill (4,0) circle (0.10);
\fill (0,3) circle (0.10);
\fill (2,3) circle (0.10);
\fill (4,3) circle (0.10);
\fill (4,1) circle (0.10);
\fill (4,2) circle (0.10);
\fill[white] (0,1) circle (0.10);
\fill[white] (0,2) circle (0.10);
\fill[white] (1,3) circle (0.10);
\fill[white] (3,3) circle (0.10);
\draw[thick] (0,1) circle (0.10);
\draw[thick] (0,2) circle (0.10);
\draw[thick] (1,3) circle (0.10);
\draw[thick] (3,3) circle (0.10);
\end{tikzpicture}
\end{minipage}
}
\par\vspace{1.5em}
\subfloat[$dP_3$]{
\begin{minipage}{0.22\textwidth}
\centering
\begin{tikzpicture}[scale=1]
\draw[dashed, gray, thick] (0,0) rectangle (3,2);
\draw[dashed, gray, thick] (1,0) -- (1,2);
\draw[dashed, gray, thick] (2,0) -- (2,2);
\draw[dashed, gray, thick] (0,1) -- (3,1);
\draw[thick]
(0,0) -- (3,0) -- (3,2) -- (0,2) -- cycle;
\fill (0,0) circle (0.10);
\fill (1,0) circle (0.10);
\fill (2,0) circle (0.10);
\fill (3,0) circle (0.10);
\fill (0,2) circle (0.10);
\fill (1,2) circle (0.10);
\fill (2,2) circle (0.10);
\fill (3,1) circle (0.10);
\fill (3,2) circle (0.10);
\fill[white] (0,1) circle (0.10);
\draw[thick] (0,1) circle (0.10);
\end{tikzpicture}
\end{minipage}
}
\hfill
\subfloat[$dP_4$]{
\begin{minipage}{0.22\textwidth}
\centering
\begin{tikzpicture}[scale=1]
\draw[dashed, gray, thick] (0,0) rectangle (2,2);
\draw[dashed, gray, thick] (1,0) -- (1,2);
\draw[dashed, gray, thick] (0,1) -- (2,1);
\draw[thick]
(0,0) -- (2,0) -- (2,2) -- (0,2) -- cycle;
\fill (0,0) circle (0.10);
\fill (1,0) circle (0.10);
\fill (2,0) circle (0.10);
\fill (2,1) circle (0.10);
\fill (2,2) circle (0.10);
\fill (1,2) circle (0.10);
\fill (0,2) circle (0.10);
\fill (0,1) circle (0.10);
\end{tikzpicture}
\end{minipage}
}
\hfill
\subfloat[$dP_5$]{
\begin{minipage}{0.22\textwidth}
\centering
\begin{tikzpicture}[scale=1]
\draw[dashed, gray, thick] (0,0) rectangle (2,2);
\draw[dashed, gray, thick] (1,0) -- (1,2);
\draw[dashed, gray, thick] (0,1) -- (2,1);
\draw[thick]
(1,0) -- (2,0) -- (2,2) -- (0,2) -- (0,1) -- cycle;
\fill (1,0) circle (0.10);
\fill (2,0) circle (0.10);
\fill (2,1) circle (0.10);
\fill (2,2) circle (0.10);
\fill (1,2) circle (0.10);
\fill (0,2) circle (0.10);
\fill (0,1) circle (0.10);
\end{tikzpicture}
\end{minipage}
}
\hfill
\subfloat[$dP_6$]{
\begin{minipage}{0.22\textwidth}
\centering
\begin{tikzpicture}[scale=1]
\draw[dashed, gray, thick] (0,0) rectangle (2,2);
\draw[dashed, gray, thick] (1,0) -- (1,2);
\draw[dashed, gray, thick] (0,1) -- (2,1);
\draw[thick]
(0,0) -- (1,0) -- (2,1) -- (2,2) -- (1,2) --(0,1) -- cycle;
\fill (0,0) circle (0.10);
\fill (1,0) circle (0.10);
\fill (2,1) circle (0.10);
\fill (2,2) circle (0.10);
\fill (1,2) circle (0.10);
\fill (0,1) circle (0.10);
\end{tikzpicture}
\end{minipage}
}
\hfill
\par\vspace{1.5em}
\subfloat[$dP_7$]{
\begin{minipage}{0.22\textwidth}
\centering
\begin{tikzpicture}[scale=1]
\draw[dashed, gray, thick] (0,0) rectangle (2,2);
\draw[dashed, gray, thick] (1,0) -- (1,2);
\draw[dashed, gray, thick] (0,1) -- (2,1);
\draw[thick]
(0,0) -- (1,0) -- (2,1) -- (2,2) -- (1,2) -- cycle;
\fill (0,0) circle (0.10);
\fill (1,0) circle (0.10);
\fill (2,1) circle (0.10);
\fill (2,2) circle (0.10);
\fill (1,2) circle (0.10);
\end{tikzpicture}
\end{minipage}
}
\hfill
\subfloat[$dP_8$]{
\begin{minipage}{0.22\textwidth}
\centering
\begin{tikzpicture}[scale=1]
\draw[dashed, gray, thick] (0,0) rectangle (2,2);
\draw[dashed, gray, thick] (1,0) -- (1,2);
\draw[dashed, gray, thick] (0,1) -- (2,1);
\draw[thick]
(0,0) -- (1,0) -- (2,1) -- (1,2) -- cycle;
\fill (0,0) circle (0.10);
\fill (1,0) circle (0.10);
\fill (2,1) circle (0.10);
\fill (1,2) circle (0.10);
\end{tikzpicture}
\end{minipage}
}
\hfill
\subfloat[$dP_{8'}$]{
\begin{minipage}{0.22\textwidth}
\centering
\begin{tikzpicture}[scale=1]
\draw[dashed, gray, thick] (0,0) rectangle (2,2);
\draw[dashed, gray, thick] (1,0) -- (1,2);
\draw[dashed, gray, thick] (0,1) -- (2,1);
\draw[thick]
(1,0) -- (2,1) -- (1,2) -- (0,1) -- cycle;
\fill (1,0) circle (0.10);
\fill (2,1) circle (0.10);
\fill (1,2) circle (0.10);
\fill (0,1) circle (0.10);
\end{tikzpicture}
\end{minipage}
}
\hfill
\subfloat[$dP_9$]{
\begin{minipage}{0.22\textwidth}
\centering
\begin{tikzpicture}[scale=1]
\draw[dashed, gray, thick] (0,0) rectangle (2,2);
\draw[dashed, gray, thick] (1,0) -- (1,2);
\draw[dashed, gray, thick] (0,1) -- (2,1);
\draw[thick]
(0,0) -- (2,1) -- (1,2) -- cycle;
\fill (0,0) circle (0.10);
\fill (2,1) circle (0.10);
\fill (1,2) circle (0.10);
\end{tikzpicture}
\end{minipage}
}
\caption{\label{fig}Decorated polygons corresponding to the 10 mutation-equivalence classes of balanced seeds of del Pezzo type. We label them by the corresponding deformation class of del Pezzo surface, see Theorem \ref{thm_bijection} below.  For $1\leq k\leq 9$ we denote by  $dP_k$ the  family of del Pezzo surfaces that   are blow-ups  of $\bP^2$  at $9-k$ points, and we write $dP_{8'}$ for $\bP^1\times \bP^1$. In particular, the index $k$ is the degree $K_Z^2$ of the surface.}
\end{figure}

\begin{thm} \label{thm_del_pezzo}
Consider the 10 balanced seeds determined by the decorated lattice polygons pictured in Figure \ref{fig}. Then
\begin{itemize}
\item[(i)] each of these  balanced seeds is of del Pezzo type,
\item[(ii)] every balanced seed of del Pezzo type is related by mutations and the action of $\GL_2(\bZ)$ to exactly one of these 10 balanced seeds.
\end{itemize}
\end{thm}

\begin{proof}
Given Remark \ref{thise}, this follows from \cite[Theorem 3.32]{Mizuno}
by comparing Figure \ref{fig} 
with \cite[Figure 4]{Mizuno}. Note that the proof of 
\cite[Theorem 3.32]{Mizuno} relies on the classification of $T$-polygons proved combinatorially in \cite[Theorem 6]{KNP} and geometrically in \cite[Theorem 4.16]{lutz}.
\end{proof}

\begin{remark}
    It follows from \cite[Theorem 2.18]{bousseau2026geometric} that one could replace $\GL_2(\bZ)$ by $\SL_2(\bZ)$ in Theorem \ref{thm_del_pezzo}(ii).
\end{remark}

In Section \ref{sec:bdp} below we will show that, up to the action of $\GL_2(\bZ)$, all balanced seeds of del Pezzo type arise naturally from exceptional collections on del Pezzo surfaces, and that the 10 mutation-equivalence classes of Theorem \ref{thm_del_pezzo} are in natural bijection with the 10 deformation types of del Pezzo surfaces.

\section{Very flat families of sheaves}
\label{vf}

 Let $C$ be a smooth projective  curve of genus 1. In this section we introduce the notion of a very flat family of semistable sheaves on $C$. This is a family in which the rank of the endomorphism group is locally constant. Replacing flat families by very flat families in the definition of the moduli stack of semistable sheaves has the effect of breaking it up into a disjoint union of locally-closed substacks. We describe the  connected components of the very flat moduli stack and show that the substack of polystable sheaves is open. As well as being of independent interest, the  material developed here is essential for a clean treatment of moduli stacks of boomerangs in $\D(C)$.

\subsection{Definition}
\label{sec:defn_vf}

We fix a smooth projective curve $C$, which for now can be of arbitrary genus. 
Let $S$ be a scheme of finite type. We denote by
\[S\lLa{\pi_S} S\times C\lRa{\pi_C} C,\]
the projection maps. A family of coherent sheaves on $C$ over $S$ is a   coherent sheaf $\cE$ on $S\times C$ which is flat over $S$. By a point $s\in S$ we mean a $\bC$-valued point $i_s\colon \Spec(\bC)\to S$. We then  write \[\cE_s=(i_s\times \id_C)^*(\cE)\in \Coh(C)\] for the corresponding sheaf on $C$. Let us introduce the object
\begin{equation} \label{eq_J_E}
\cJ(\cE)=\bbR\pi_{S,*}\, \bbR\lHom_{\O_{S\times C}}(\cE,\cE)\in \D(S),\end{equation}
where $\D(S)$ denotes the bounded derived category of coherent sheaves on $S$.

\begin{defn}
The family $\cE$ on $S\times C$ is \emph{very flat} if 
$H^1(\cJ(\cE))\in \Coh(S)$ is locally-free.\footnote{We warn the reader that this notion is unrelated to the very flat modules, and very flat morphisms of schemes, introduced by Positselski.}
\end{defn}

The following result shows that formation of the sheaf $H^1(\cJ(\cE))$ commutes with base-change.

\begin{lemma}
\label{lem_base_change}
Let $f\colon S_1\to S_2$ be a morphism of schemes of finite type, and $\cE_2$  a coherent sheaf on $S_2\times C$, flat over $S_2$. Let  $\cE_1=(f\times \id_C)^*(\cE_2)$.  Then $H^1(\cJ(\cE_1))=f^*(H^1(\cJ(\cE_2)))$. 
\end{lemma}

\begin{proof}
The proper base-change theorem gives an isomorphism $\cJ(\cE_1)\isom \mathbf{L} f^*(\cJ(\cE_2))$. 
Since $C$ has dimension 1, for any $E,F\in \Coh(C)$ the groups $\Ext^q_C(E,F)$ vanish unless  $q\in \{0,1\}$. Applying base-change to all points $s_i\in S_i$ it follows that   the objects $\cJ(\cE_i)$ are concentrated in cohomological degrees $\{0,1\}$.  There is then a spectral sequence
\[H^p(\mathbf{L} f^*(H^q(\cJ(\cE_2))))\implies H^{p+q} (\cJ(\cE_1)),\]
which is concentrated in degrees $p\leq 0$ and $q\in \{0,1\}$. Taking $p=0$ and $q=1$  gives the claim.
\end{proof}

Lemma \ref{lem_base_change} implies that  for every point $s\in S$ 
\[i_s^*(H^1(\cJ(\cE)))\isom \Ext^1_C(\cE_s,\cE_s)\,.\]
On the other hand, $\chi(\cE_s, \cE_s)=\dim \Hom_C(\cE_s, \cE_s) - \dim \Ext^1_C(\cE_s, \cE_s)$ is locally constant since $\cE$ is flat over $S$.
Thus when $S$ is reduced, a family of sheaves $\cE$ is very flat precisely if the dimension of the endomorphism spaces $\Hom_C(\cE_s,\cE_s)$ is locally constant.

\begin{example}
\label{egg2}
\begin{itemize}
\item[(i)] Fix $d\in \bN$ and consider the $\bC[x,s]$-module $\bC[x,s]/(x^d-s)$. This is flat over $\bC[s]$ and hence defines a flat family of coherent sheaves on $\bA^1=\Spec \bC[x]$ over $S=\Spec \bC[s]$. We can push it forward via an open embedding $\bA^1\subset \bP^1$ to get a flat family $\cE$ of sheaves on $C=\bP^1$. For $s\neq 0$ the sheaf $\cE_s$ is a direct sum $\O_{x_1}\oplus \cdots\oplus \O_{x_d}$ of $d$ distinct skyscrapers, whereas for $s=0$ it is a length $d$ subscheme $\O_{dx}$. Since all endomorphism groups have dimension $d$ this is a very flat family.

\item[(ii)] Take a smooth projective curve $C$ and a point $x\in C$. Note that $\Ext^1_C(\O_x,\O_x)=\bC$. Taking the universal extension gives a flat family of coherent sheaves $\cE$ on $C$ over $S=\bA^1$. For $s\neq 0$ the sheaf $\cE_s$ is the length 2 subscheme $\O_{2x}$ whereas for $s=0$ it is the direct sum $\O_{x}^{\oplus 2}$. This is not a very flat family since $\dim_{\bC} \Hom_C(\cE_s,\cE_s)$ jumps from $2$ when $s\neq 0$ to $4$ when $s=0$.
\end{itemize}
\end{example}

\begin{prop}
\label{obv}
Let $S$ be a scheme of finite type and $\cE$ a family of coherent sheaves on $C$ over $S$. Then there is a finite union of locally closed subschemes \[g\colon S'=\bigsqcup_{j\in J} S'_j\into S\] such that a map  $f\colon T\to S$ factors through $g$ precisely if $(f\times \id_C)^*(\cE)$ is very flat.
\end{prop}

\begin{proof}
This follows immediately from Lemma \ref{lem_base_change} and the  existence of flattening stratifications applied to the sheaf $H^1(\cJ(\cE))$.
\end{proof}

We can form a stack $\Coh^{\vf}(C)$ whose $S$-valued points are very flat families of coherent sheaves on $C$ over $S$. It follows from Prop. \ref{obv}  that this is an algebraic stack, and that the obvious  map \[\alpha\colon \Coh^{\vf}(C)\to \Coh(C)\]is  a locally-finite union of locally-closed embeddings. 
Note that $\alpha$ induces an equivalence on $\bC$-valued points.

\begin{remark}
The notion of a very flat family extends to the setting in which $C$ is replaced by a smooth projective variety of higher dimension, using the stratification by cohomological jump loci of the complex $\cJ(\cE)$, in the sense of 
\cite[Section 2]{coh_jump_loci}. In this paper, however, we will only need the case where $C$ is a smooth projective curve.
\end{remark}

\subsection{Very flat stack of torsion sheaves}

Let $C$ be a smooth projective curve. 
Our next task is to understand the connected components of the open and closed substack \[\Coh_0^{\vf}(C)\subset \Coh^{\vf}(C)\]
whose objects are very flat families of torsion sheaves on $C$. These  turn out to be indexed by a certain partition associated to a torsion sheaf, which we call the height partition, and which is in general different from the more usual support partition.

  We can write a general torsion sheaf on $C$  in the form
\begin{equation}
\label{t}T=\bigoplus_{j\in J} \bigoplus_{k\in N_j} \O_{kx_j}^{\oplus m_{j,k}}\end{equation}
where $\{x_j:j\in J\}\subset C$ is a collection of distinct points of $C$, each $N_j$ is a subset of $\bN$, and   $m_{j,k}\in \bN$ are positive integers. This representation is unique up to trivial relabelling. 

By a partition $\bl$ we mean  an unordered collection of positive integers \[\bl=\{\ell_i:i\in I\}\subset \bN.\] There are two  ways to associate a partition to a torsion sheaf $T$ that will be relevant in what follows. The first, the \emph{support partition}, is  the collection of lengths $\dim_{\bC} (T_{x})$ as $x\in C$ varies over the support of $T$.
In terms of  the representation \eqref{t} this is the collection of positive integers \[\dim_{\bC} (T_{x_j})=\sum_{k\in N_j} k m_{j,k}\] indexed by $j\in J$.
It is a partition of the total length 
\[ \mathrm{length}(T):=\sum_{j \in J} \dim_\bC (T_{x_j})=\sum_{j \in J} \sum_{k \in N_j} k m_{j,k} \,.\]
The second, the \emph{height partition},
$h(T)$
is the collection of positive integers 
\[ h_{j,a}:= \sum_{k \geq a} m_{j,k}\]
indexed by $j \in J$ and $1 \leq a \leq \max(N_j):=\max\{ k\,|\, k \in N_j\}$. It is also a partition of $\mathrm{length}(T)$
since 
\[\sum_{j,a} h_{j,a} = \sum_{j \in J} \sum_{1 \leq a \leq \max(N_j)} \sum_{k \geq a} m_{j,k} =\sum_{j \in J} \sum_{k \in N_j} k m_{j,k} \,.\]

\begin{remark} \label{remark_height}
    The height partition can be understood as follows. For every $j \in J$, the stalk $T_{x_j}$ is a finite-dimensional vector space endowed with a nilpotent endomorphism. The corresponding partition $\lambda_j$ of $\dim_\bC(T_{x_j})$ given by the lengths of the Jordan blocks is $((k)^{m_{j,k}})$, where the exponent means that we take $m_{j,k}$ copies of the integer $k$. Then the partition $h_j:=(h_{j,a})_{a}$ is the conjugate partition of $\lambda_j$: if $\lambda_j$ is represented by a Young diagram, then $h_j$ is represented by the transpose Young diagram. In other words, $h_{j,a}$ are the heights of the columns of the Young diagram representing the partition $\lambda_j$.
\end{remark}

\begin{example}
\begin{itemize}
\item[(i)] The sheaf $\O_{dx}$ has support partition $(d)$ and height partition $(1)^d$.
\item[(ii)] The sheaf $\O_x^{\oplus d}$ has support partition $(d)$ and height partition $(d)$.
\item[(iii)] The sheaf $\O_{2x} \oplus \O_x$ has support partition $(3)$ and height partition $(2,1)$.
\item[(iv)] For $x \neq y$, the sheaf 
$\O_x^{\oplus 2} \oplus \O_y$ has support partition $(2,1)$ and height partition $(2,1)$.
\end{itemize}
\end{example}

Note that the support and height partitions of a torsion sheaf \eqref{t}  coincide only if $N_j=\{1\}\subset \bN$ for all $j\in J$.  This is the case precisely if $T$ is semisimple. 

The following result describes very flat families of torsion sheaves in a neighbourhood of a semisimple sheaf. Given a morphism $y\colon S\to C$, we denote by $\gamma_y=(\id_S,y)\colon S\to S\times C$ the associated closed embedding, whose image is the graph of $y$.

\begin{lemma}
\label{lem_local_structure}
\begin{itemize}
\item[(i)] Let $y_i\colon S\to C$ be a collection of morphisms, indexed by a finite set $I$, whose graphs are pairwise disjoint, and for each $i\in I$ let $V_i$ be a vector bundle on $S$. Then $\bigoplus_{i\in I} \gamma_{y_i,*}(V_i)$ is a very flat family of semisimple torsion sheaves on $C$ over $S$.

\item[(ii)] Conversely, let $\cT$ be a very flat family of torsion sheaves on $C$ over $S$, and suppose that $s_0\in S$ is a point such that the sheaf $\cT_{s_0}$ is semisimple. Write $\cT_{s_0}\isom \bigoplus_{i\in I}\O_{x_i}^{\oplus \ell_i}$ with the points $x_i\in C$ distinct. Then there is an {\'e}tale neighbourhood $(S',s_0')\to (S,s_0)$ such that the pullback of $\cT$ to $S'\times C$ is of the form appearing in part (i), with $y_i(s'_0)=x_i$ and $\rk(V_i)=\ell_i$ for all $i\in I$.
\end{itemize}
\end{lemma}

\begin{proof}
For part (i), set $\cT_i=\gamma_{y_i,*}(V_i)$. When $i\neq j$ the object $\bbR\pi_{S,*}\,\bbR\lHom_{\O_{S\times C}}(\cT_i,\cT_j)$ vanishes, since the supports of $\cT_i$ and $\cT_j$ are disjoint. On the other hand, since $\gamma_{y_i}$ is a section of the smooth morphism $\pi_S$, the object $\bbL\gamma_{y_i}^*\,\gamma_{y_i,*}(V_i)$ has cohomology sheaves $V_i$ in degree $0$ and $V_i\tensor y_i^*(\omega_C)$ in degree $-1$, and it follows by adjunction that $H^1(\cJ(\cT_i))\isom \lEnd_{\O_S}(V_i)\tensor y_i^*(\omega_C^{-1})$. Thus the sheaf $H^1(\cJ(\bigoplus_i \cT_i))$ is locally-free.

For part (ii), let $Z\subset S\times C$ be the scheme-theoretic support of $\cT$, which is finite over $S$. By the structure theory of finite morphisms, after replacing $S$ by an {\'e}tale neighbourhood of $s_0$, we can assume that $Z$ is a disjoint union of closed subschemes $Z_i$, each of which contains exactly one point lying over $s_0$, namely the point $(s_0,x_i)$. Note that the pullback of $\cT$ is still very flat by Lemma \ref{lem_base_change}. Then $\cT=\bigoplus_{i\in I}\cT_i$, with $\cT_i$ supported on $Z_i$, and each family $\cT_i$ is again very flat, because $H^1(\cJ(\cT_i))$ is a direct summand of $H^1(\cJ(\cT))$. We can therefore assume that $\cT_{s_0}\isom \O_x^{\oplus \ell}$ for a single point $x\in C$.

The sheaf $V=\pi_{S,*}(\cT)$ is locally-free of rank $\ell$, and the sheaf of $\O_S$-algebras $R=\pi_{S,*}(\O_Z)$ acts faithfully on it. The subalgebra $\lEnd_R(V)\subset \lEnd_{\O_S}(V)$ consisting of endomorphisms commuting with the action of $R$ can be identified with $\pi_{S,*}\lHom_{\O_{S\times C}}(\cT,\cT)=H^0(\cJ(\cT))$. Now $\cJ(\cT)$ is a perfect object of $\D(S)$ whose derived restriction to any point of $S$ has cohomology only in degrees $0$ and $1$, and it is therefore locally represented by a two-term complex of vector bundles in degrees $0$ and $1$. Since the cokernel $H^1(\cJ(\cT))$ of this complex is locally-free, the same is true of the kernel $H^0(\cJ(\cT))$, and the formation of this kernel commutes with base-change. It follows that $\lEnd_R(V)$ is locally-free, and that the map induced by the inclusion $\lEnd_R(V)\subset \lEnd_{\O_S}(V)$ on the fibres over the point $s_0$ is the natural map from $\End_C(\cT_{s_0})$ to the space of endomorphisms of the vector space $H^0(C,\cT_{s_0})$. Since $\cT_{s_0}\isom \O_x^{\oplus \ell}$, this map is an isomorphism. Thus the inclusion $\lEnd_R(V)\subset \lEnd_{\O_S}(V)$ is a map of vector bundles which is an isomorphism on the fibres over $s_0$, and shrinking $S$ we can assume that it is an isomorphism. But then $R$ is contained in the centre of $\lEnd_{\O_S}(V)$, and it follows that $R=\O_S$. Thus the projection $Z\to S$ is an isomorphism, so that $Z$ is the graph of a morphism $y\colon S\to C$, and $\cT=\gamma_{y,*}(V)$.
\end{proof}

\begin{prop}
\label{dos}
There is a dense open substack \[\Coh_0^{\vf}(C)^{\ps}\subset \Coh_0^{\vf}(C)\] whose $\bC$-valued points are semisimple torsion sheaves.
\end{prop}

\begin{proof}
The fact that this substack is open follows from Lemma \ref{lem_local_structure}\,(ii). Indeed, if $\cT$ is a very flat family of torsion sheaves over $S$ whose fibre over a point $s_0$ is semisimple, then so are the fibres over all points in the image of the {\'e}tale neighbourhood $S'\to S$ appearing there, and this image is open in $S$. To prove that it is dense we begin by observing that if $x_1,x_2\in C$ and $k_1,k_2\in \bN$ then
\begin{equation}
\label{sun2}\dim_{\bC} \Hom_C(\O_{k_1x_1},\O_{k_2x_2})=\begin{cases}\min(k_1,k_2) &\text{ if }x_1=x_2,\\ 0 &\text{ otherwise.}\end{cases}\end{equation}

Define the \emph{fatness} of a torsion sheaf $T$ of the form \eqref{t} to be the largest integer $k$ such that $T$ has a direct summand of the form $\O_{kx}$ for some point $x\in C$. Thus $T$ is semisimple precisely if it has fatness 1. We must show that an arbitrary torsion sheaf $T$ lies in the closure of the locus of semisimple sheaves in $\Coh_0^{\vf}(C)$. We prove this by induction on the fatness of $T$, and for sheaves of a fixed fatness $k+1$, by induction on the number of direct summands of the form $\O_{(k+1)x}$ appearing in the decomposition \eqref{t}. We can assume that $k\geq 1$. Take a point $x\in C$ such that $\O_{(k+1)x}$ is a summand of $T$, and write
\[T=\O_{(k+1)x}^{\oplus m}\oplus T'\oplus T'', \qquad T'=\bigoplus_{1\leq p\leq k} \O_{px}^{\oplus n_p},\]
with $m\geq 1$, and with $T''$ supported away from the point $x$. Let $U\subset C$ be the complement of the support of $T''$. The divisors $kx+y$ with $y\in U$ form a flat family of subschemes of $C$ over $U$. Taking the direct sum of $m$ copies of the structure sheaves of these subschemes, together with the constant family with fibre $T'\oplus T''$, gives a flat family of torsion sheaves on $C$ over $U$. The fibre of this family over the point $y=x$ is the sheaf $T$, whereas the fibre over a point $y\neq x$ is the sheaf
\[\O_{kx}^{\oplus m}\oplus \O_{y}^{\oplus m}\oplus T'\oplus T''.\]
Using \eqref{sun2} we find that in both cases the endomorphism algebra has dimension
\[m^2(k+1)+2m\sum_{1\leq p\leq k} p\, n_p +\dim_{\bC}\End_C(T')+\dim_{\bC}\End_C(T''),\]
and since $U$ is reduced it follows that the family is very flat. By the inductive hypothesis the fibres over the points $y\neq x$ lie in the closure of the semisimple locus, and hence so too does the sheaf $T$.
\end{proof}

\begin{remark}
\label{rem_smooth}
The stack $\Coh_0^{\vf}(C)^{\ps}$ of Prop. \ref{dos} is smooth, and in particular reduced. To see this, let $I$ be a finite set and take positive integers $\ell_i$ for $i\in I$. The data appearing in Lemma \ref{lem_local_structure}\,(i), with $\rk(V_i)=\ell_i$ for all $i\in I$, are the $S$-valued points of a smooth stack, namely the product of the classifying stacks $B{\GL}_{\ell_i}$ with the open subset of $C^I$ consisting of collections of distinct points. By Lemma \ref{lem_local_structure}\,(ii), any very flat family of semisimple torsion sheaves is, {\'e}tale locally on the base, pulled back from the universal family over a stack of this form, and the claim follows from the infinitesimal lifting criterion for smoothness. Applying auto-equivalences of $\D(C)$, the same is true of the stacks $\cM_{\ps}^{\vf}(C,\phi)_{\bl}$ of Prop. \ref{later2} below.
\end{remark}

Next, we study the stratification of $\Coh_0^{\vf}(C)$ defined by the height partition. We first show that the height partition determines the dimension of the endomorphism algebra.

\begin{lemma} \label{lem_end_dim}
Let $T$ be a torsion sheaf on $C$, with height partition $h(T)=(h_{j,a})$. Then, 
\[ \dim_\bC   \End_C (T) = \sum_{j,a} h_{j,a}^2 \,.\]
\end{lemma}

\begin{proof}
Write $T$ as in \eqref{t}. Using \eqref{sun2} and the definition of $h_{j,a}$, we obtain
\[ \dim_{\bC}\End_C(T)=\sum_j\sum_{k,l}m_{j,k}m_{j,l}\min(k,l)=\sum_j\sum_{a\geq1}
\left(\sum_{k\geq a}m_{j,k}\right)^2=\sum_{j,a}h_{j,a}^2\,.\]
\end{proof}

The following elementary result in linear algebra will be used in the proof of Prop. \ref{later1}
to establish a semi-continuity property of the height partition.

\begin{lemma} \label{lem_p_ineq}
Let $A$ be an endomorphism of a finite-dimensional vector space $V$ over an algebraically closed field $F$. Let $h_1\geq h_2\geq\cdots$ be the heights of the columns of all the Young diagrams associated to the partitions defined by the lengths of the Jordan blocks of $A$. Then, for every positive integer $r$, we have
\begin{equation} \label{eq_max}
\max_{\substack{0\neq p\in F[z]\\ \deg p\leq r}}
\dim \ker p(A)
=
\sum_{i=1}^r h_i.
\end{equation}
\end{lemma}

\begin{proof}
Let $\Lambda\subset F$ be the set of eigenvalues, $V=\oplus_{\lambda \in \Lambda} V_\lambda$ the decomposition into generalised eigenspaces, and $N_\lambda:=(A-\lambda \mathrm{Id})|_{V_\lambda}$. Let $h_{\lambda, 1} \geq h_{\lambda,2} \geq \dots$ be the column heights of the Young diagram associated to the partition defined by the lengths of the Jordan blocks of $N_\lambda$. By the Jordan normal form, for every $r \geq 1$, we have 
$\dim \mathrm{ker}N_\lambda^r= \sum_{i=1}^r h_{\lambda,i}$. Let $p\in F[z]$ with $\deg(p)\leq r$. Write $p(z)=\prod_{\lambda \in \Lambda}(z-\lambda)^{m_\lambda} q(z)$ with $q$ non-vanishing on $\Lambda$. Then, $\dim \mathrm{ker} \,p(A)|_{V_\lambda}= \dim \mathrm{ker}N_\lambda^{m_\lambda}=\sum_{i=1}^{m_\lambda} h_{\lambda, i}$, so 
\begin{equation} \label{eq_dim}
\dim \mathrm{ker} \,p(A) = \sum_{\lambda \in \Lambda} \sum_{i=1}^{m_\lambda} h_{\lambda, i} \,. \end{equation}
This sum contains at most $\sum_{\lambda \in \Lambda} m_\lambda \leq r$ terms, and so is at most $\sum_{i=1}^r h_i$. This shows that the left-hand side of \eqref{eq_max} is at most the right-hand side. To prove equality,  choose the $r$ largest column heights among all the sequences $(h_{\lambda,i})_{i\ge1}$, so that whenever $h_{\lambda,i}$ is chosen, all preceding heights $h_{\lambda,j}$, $j<i$, are also chosen. Let $m_\lambda$ be the number of chosen heights belonging to the sequence indexed by $\lambda$. Then, taking $p(z)=\prod_{\lambda \in \Lambda}(z-\lambda)^{m_\lambda}$, we have $\deg p=\sum_{\lambda \in \Lambda} m_\lambda \leq r$, and by \eqref{eq_dim}, $\dim \mathrm{ker}\, p(A)=\sum_{i=1}^r
h_i$. This concludes the proof.
\end{proof}

\begin{prop}
\label{later1}
\begin{itemize}
\item[(i)]
For each partition $\bl$ there is a connected component \[\Coh_0^{\vf}(C)_{\bl}\subset \Coh_0^{\vf}(C)\] whose $\bC$-valued points are  the torsion sheaves with height partition $\bl$. 

\item[(ii)]There is a dense open substack  \begin{equation}
\label{derr}\Coh^{\vf}_0(C)^{\ps}_\bl\subset \Coh^{\vf}_0(C)_\bl\end{equation} whose $\bC$-valued points are the semisimple  sheaves on $C$ with height partition $\bl$. 
\end{itemize}
\end{prop}

\begin{proof}
First, note that given a flat family $\mathcal{T}$ of torsion sheaves parameterised by a scheme $S$, the height partition $h(\mathcal{T}_s)$ can be defined for every scheme-theoretic point $s\in S$. Namely, we apply the definition above after replacing $\mathbb{C}$ by the algebraic closure of the residue field of $s$.

We show that this height partition is locally constant in a very flat family. Since the stack $\Coh_0^{\vf}(C)$ is locally noetherian, any set of its points which is stable under specialization and generization is open and closed. Thus it suffices to consider a specialization over a discrete valuation ring $R$, with generic and special points $\eta$ and $s$. Let $\mathcal T$ be a very flat family of torsion sheaves on $C$ over $\Spec(R)$. Extending $R$ if necessary, we can assume that its residue field is algebraically closed, and that the points of the support of $\mathcal{T}_\eta$ are defined over its field of fractions.
The question is local near the support of $\mathcal T$, which is finite over $R$. Since $C$ is smooth, we may choose a function $z$, defined on an open neighbourhood of this support in $C\times \Spec(R)$, which is {\'e}tale at each point of the support, and which takes distinct values at the distinct points of the support of $\mathcal{T}_s$. Since the diagonal of an {\'e}tale morphism is an open embedding, the function $z$ then also takes distinct values at the distinct geometric points of the support of $\mathcal{T}_\eta$. Then $\mathcal{T}$ gives a finite-dimensional free $R$-module $V$, equipped with an endomorphism $A$ induced by multiplication by $z$. The eigenvalues of $A$ correspond to the support points, and its Jordan blocks record the summands appearing in \eqref{t}.
Write the height partitions of the generic and special fibres in decreasing order:
\[
h(\mathcal T_\eta)=(a_1\geq a_2\geq\cdots),
\qquad
h(\mathcal T_s)=(b_1\geq b_2\geq\cdots).
\]
Since the rank of a matrix cannot increase under specialization,
$\dim\ker \bar{p}(A_s)\geq\dim\ker p(A_\eta)$ for every monic polynomial $p\in R[z]$, where $\bar{p}$ denotes the reduction of $p$. Since the eigenvalues of $A_\eta$ lie in $R$, the maximum in \eqref{eq_max} for the endomorphism $A_\eta$ is achieved by a polynomial of this form. Thus, 
Lemma \ref{lem_p_ineq} implies
\begin{equation} \label{eq_inequality}
\sum_{i=1}^r b_i\geq\sum_{i=1}^r a_i
\qquad\text{for every }r\geq1.
\end{equation}
On the other hand, since $\mathcal T$ is very flat, we have $\dim \End(\mathcal T_\eta)=\dim \End (\mathcal T_s)$, and therefore, by Lemma \ref{lem_end_dim}, 
\begin{equation} \label{eq_squares}
\sum_i a_i^2=\sum_i b_i^2.
\end{equation}
Inequality \eqref{eq_inequality} together with \eqref{eq_squares}
imply $a_i=b_i$ for all $i$.
Indeed, using summation by parts, we have
\begin{align*} 0 &=\sum_i (b_i^2-a_i^2)=\sum_i(b_i-a_i)^2 + 2 \sum_i a_i(b_i-a_i) \\
&= \sum_i (b_i-a_i)^2+ 2 \sum_{r\geq 1}(a_r-a_{r+1}) \left(\sum_{i=1}^r b_i -\sum_{i=1}^r a_i\right) \geq  \sum_i (b_i-a_i)^2 \,.\end{align*}
Hence $h(\mathcal T_\eta)=h(\mathcal T_s)$. 
Thus the height partition defines a locally constant function on $\Coh_0^{\vf}(C)$, and for each partition $\bl$ the substack
$\Coh_0^{\vf}(C)_\bl
=
\{T:h(T)=\bl\}$
is open and closed.

By Prop. \ref{dos}, the semisimple locus is open and dense. Its intersection
$\Coh^{\vf}_0(C)^{\ps}_\bl$ with $\operatorname{Coh}^{\mathrm{vf}}_0(C)_\bl$ is therefore open and dense. 
Finally, writing $\bl=\{\ell_i:i\in J\}$, the semisimple sheaves of height partition $\bl$ are precisely
\[
T=\bigoplus_{i\in J}\mathcal O_{x_i}^{\oplus\ell_i},
\qquad x_i\neq x_j\text{      for     }i\neq j\,.
\]
The moduli stack of such sheaves is connected, since the configuration space of \(|J|\) distinct points of \(C\) is connected. Therefore, $\Coh^{\vf}_0(C)^{\ps}_\bl$ and its closure $\operatorname{Coh}^{\mathrm{vf}}_0(C)_\bl$ are connected, and this concludes the proof.
\end{proof}

\begin{remark}
As reviewed in Remark \ref{remark_height}, one can associate to a torsion sheaf \(T\) a collection of partitions \(\lambda_j\), with the height partition \(h(T)\) given by the heights of the columns in the Young diagrams of the \(\lambda_j\). A semisimple very flat deformation of \(T\) effectively separates these columns, producing a collection of Young diagrams, each consisting of a single column. Since the heights of the columns remain unchanged under this process, the height partition is preserved.
\end{remark}

\subsection{Very flat stack of semistables}

Assume now that our smooth projective curve  $C$ has genus 1. We equip $\D(C)$ with  the stability condition $\sigma=(Z,\cP)$  defined in Section \ref{stab}. We can use auto-equivalences of $\D(C)$ to relate semistable sheaves to torsion sheaves, and so obtain a  version of Prop. \ref{later1} for the stack of very flat families of semistable sheaves.

Let $S$ be a base scheme, always taken to be of finite type. We denote by $\D(S\times C)$ the bounded derived category of coherent sheaves on $S\times C$.  Given a perfect object $\cE\in \D(S\times C)$ and a point $s\in S$ we set \[\cE_s:=\bbL (i_s\times \id_C)^*(\cE)\in \D(C).\]  Exactly as in Section \ref{sec:defn_vf} we can also introduce the object
\[\cJ(\cE)=\bbR\pi_{S,*}\, \bbR\lHom_{\O_{S\times C}}(\cE,\cE)\in \D(S).\]

\begin{definition}
\begin{itemize}
\item[(i)]
A \emph{family of semistable objects} in $\D(C)$ over $S$ is a perfect object $\cE\in \D(S\times C)$  such that $\cE_s\in \D(C)$ is semistable
for all $s\in S$. 

\item[(ii)]
Such a  family $\cE$  is called \emph{very flat} if  $H^1(\cJ(\cE))\in \Coh(S)$  is locally-free.
\end{itemize}
\end{definition}

Given a family of semistable objects $\cE\in \D(S\times C)$ the phase $\phi(\cE_s)$ is locally constant, and if this always lies in $(-\half,\half]$ so that the objects $\cE_s$ are all sheaves, then $\cE$ is necessarily a coherent sheaf on $S\times C$, flat over $S$. The general case is related to this by applying shifts, so when $S$ is connected $\cE$ is necessarily a shift of an $S$-flat coherent sheaf.

Let us fix $\phi\in \bR$. We denote by $\cM_{\ss}^{\vf}(C,\phi)$ the stack whose $S$-valued points are the very flat families of semistable objects of phase $\phi$ in $\D(C)$ over $S$. By the description \eqref{ses} of the auto-equivalence group of $\D(C)$ we can  find  $\Phi\in \Aut \D(C)$ which induces an equivalence with the category $\Coh_0(C)$ of torsion sheaves on $C$:
\begin{equation}
\label{bl}\Phi\colon \cP(\phi)\to \cP(\half)=\Coh_0(C).\end{equation}
Note that this restricts to an equivalence between simple (resp. semisimple) objects, and that by definition simple (resp. semisimple) objects of $\cP(\phi)$ are stable (resp.  polystable). As we explain in the proof of Prop. \ref{later2} below, the functor $\Phi$ takes very flat families to very flat families, and hence identifies the stack $\cM_{\ss}^{\vf}(C,\phi)$ with $\Coh_0^{\vf}(C)$.

Given a stable object $S\in \cP(\phi)$ and $k\in \bN$ we write $S\<k\>$ for the unique indecomposable  object of length $k$ in $\cP(\phi)$ whose Jordan-H{\"o}lder factors are all isomorphic to $S$. Under the equivalence \eqref{bl} it is mapped to a torsion sheaf of the form $\O_{kx}$. 
An object $E\in \cP(\phi)$ has a unique decomposition
\begin{equation}
\label{e}E=\bigoplus_{j\in J} \bigoplus_{k\in N_j} S_j\<k\>^{\oplus m_{j,k}}\end{equation}
where $\{S_j:j\in J\}$ is a collection of pairwise non-isomorphic stable objects of phase $\phi$, each $N_j$ is a subset of $\bN$, and the $m_{j,k}\in \bN$ are positive integers.  
We define the height partition $h(E)$ of $E$ as before: it is the unordered collection of positive integers 
\[ h_{j,a}:= \sum_{k \geq a} m_{j,k}\]
indexed by $j \in J$ and $1 \leq a \leq \max(N_j):=\max\{ k\,|\, k \in N_j\}$.

\begin{prop}
\label{later2}
\begin{itemize}
\item[(i)]For each  partition $\bl$ there is a connected component \[\cM_{\ss}^{\vf}(C,\phi)_{\bl}\subset \cM_{\ss}^{\vf}(C,\phi)\] whose $\bC$-valued points are  semistable objects of phase $\phi$ and height partition $\bl$. 
\item[(ii)]There is a dense open substack 
\[\cM_{\ps}^{\vf}(C,\phi)_{\bl}\subset \cM_{\ss}^{\vf}(C,\phi)_\bl\]
whose $\bC$-valued points are polystable objects of phase $\phi$ and height partition $\bl$.
\end{itemize}
\end{prop}

\begin{proof}
 The result follows from Prop. \ref{later1} by applying the functor $\Phi$. Note that since $\Phi$ is a Fourier-Mukai functor it preserves flat families of sheaves. Moreover, for every perfect object $\cE$ in $D(S \times C)$, and every $G \in D(S)$, we have:
 \begin{align*}
     \Hom_S(G, \cJ(\cE)) &=\Hom_S (G, \bbR\pi_{S,*}\, \bbR\lHom_{\O_{S\times C}}(\cE,\cE)) \\
     &= \Hom_{S \times C} (\bbL \pi_S^* G,  \bbR\lHom_{\O_{S\times C}}(\cE,\cE)) \\ 
     &= \Hom_{S \times C} (\cE  \otimes^{\bbL} \bbL \pi_S^* G,\cE) \\
     &= \Hom_{S \times C} (\Phi(\cE  \otimes^{\bbL} \bbL \pi_S^* G),  \Phi(\cE)) \\
     &= \Hom_{S \times C} (\Phi(\cE)  \otimes^{\bbL} \bbL \pi_S^* G,  \Phi(\cE)) \\
     &= \Hom_{S \times C} (\bbL \pi_S^* G, \bbR\lHom_{\O_{S\times C}}(\Phi(\cE), \Phi(\cE)))  \\ 
     &=\Hom_S (G, \bbR\pi_{S,*}\, \bbR\lHom_{\O_{S\times C}}(\Phi(\cE),\Phi(\cE))) \\
     &= \Hom_S (G, \cJ(\Phi(\cE))) \,,
          \end{align*}
where we used the definition \eqref{eq_J_E} of  $\cJ(\cE)$, standard adjunctions, and the fact that $\Phi$ is an $S$-linear equivalence. Hence, by Yoneda's lemma for $D(S)$, we have $\cJ(\cE) \isom \cJ(\Phi(\cE))$. In particular, $H^1(\cJ(\cE)) \isom H^1(\cJ(\Phi(\cE)))$, and so $\Phi$ preserves very flat families.
\end{proof}

\subsection{$K$-type and $N$-type}

Let $C$ be a smooth projective curve of genus 1. In this section we introduce the  $K$-type and $N$-type of a semistable object of $\D(C)$. These notions  will immediately give rise to the definitions of the $K$-type and $N$-type of a boomerang in Section \ref{sec:moduli} below.

The $N$-type is a trivial repackaging of the height partition $\bl$ considered above.   We prove a non-trivial result which shows that sending a polystable object to its $K$-type defines a morphism of stacks. This will be used to construct the  map  $\pi$ of  Theorem \ref{routine}.

Recall from Section \ref{stab} the Chern character map
\[\ch=(r,d)\colon K(C)\to \bZ^2,\]
and the fact that $\ch^{-1}(0)\isom \Pic^0(C)$ is an abelian variety.

Let $E\in \D(C)$ be a semistable object of phase $\phi\in \bR$, and write $E$ in the form
\eqref{e}. We define $v\in \bZ^2\subset \bR^2=\bC$ to be the unique primitive vector such that $\pi \phi=\arg(v)$.

\begin{definition}
 The \emph{$K$-type} of $E$ is  the unordered collection of elements
\[\left\{([S_j],h_{j,a}):j\in J, 1 \leq a \leq \max(N_j)\right\}\subset K(C)\times \bN,\]
where $h(E)=(h_{j,a})$ is the height partition of $E$. 
The \emph{$N$-type}  is the unordered collection of elements
\[\left\{(v,h_{j,a}):j\in J, 1 \leq a \leq \max(N_j)\right\}\subset \bZ^2\times \bN.\]
\end{definition}

Applying the map $\ch$ takes the $K$-type to the $N$-type. Indeed, each stable object $S_j$ appearing in \eqref{e} satisfies $\ch(S_j)=v$. On the other hand, the $N$-type is clearly equivalent data to the height partition. In particular the $N$-type is constant on each connected component of $\cM_{\ss}^{\vf}(C,\phi)$.

\begin{remark}
\label{stan}
\begin{itemize}
\item[(i)] Suppose that $E$ is polystable, and therefore of the form
$E=\bigoplus_{i\in I} S_i^{\oplus \ell_i}$, with the $S_i$ pairwise non-isomorphic stable objects. The $K$-type is simply the unordered collection of elements $\left\{([S_i],\ell_i):i\in I\right\}\subset K(C)\times \bN$, and similarly for the $N$-type.
\item[(ii)]
Suppose $\left\{(s_i,\ell_i):i\in I\right\}\subset K(C)\times \bN$ is the $K$-type of a semistable object $E\in \cP(\phi)$. Then $E$ is polystable precisely if the classes $s_i\in K(C)$ are all distinct.
\end{itemize}
\end{remark}

Consider a partition $\bl=\{\ell_i:i\in I\}$ and the associated $N$-type $\bn=\{(v,\ell_i):i\in I\}\subset \bZ^2\times \bN$. 
As with balanced seeds, we fix a representative $I\to \bN$ of the partition, and denote it by the same symbol $\bl$, writing $\ell_i$ for the image of an element $i\in I$.
An ordered $K$-lift of $\bn$ is a map $I\to \ch^{-1}(v)\subset K(C)$, that is,  a collection of elements $(s_i,\ell_i) \in K(C)\times \bN$ indexed  by $I$ such that $\ch(s_i)=v$ for all $i\in I$.
We denote by  $\ch^{-1}(\bn)$ the set of  ordered $K$-lifts of $\bn$. By the isomorphism \eqref{ch0} this set is a torsor for $\Pic^0(C)^I$ and hence the set of points of an algebraic variety. Let \(G_{\bl}\subset\mathfrak S_I\) be the subgroup of permutations preserving the map $\bl\colon I\to \bN$, as in \eqref{eq_group}. The space of unordered $K$-lifts of $\bn$ is the quotient $\ch^{-1}(\bn)/G_{\bl}$.

\begin{prop}
\label{sunn}
Sending a polystable sheaf to its $K$-type defines a morphism
\begin{equation}
\label{themap}\cM_{\ps}^{\vf}(C,\phi)_{\bl}\to \ch^{-1}(\bn)/G_{\bl}.\end{equation}
\end{prop}

\begin{proof}
Using auto-equivalences of $\D(C)$ it is enough to consider the case $\phi=\half$ so that $v=(0,1)$ and  $\cP(\phi)=\Coh_0(C)$ is the category of torsion sheaves. Note that there is an isomorphism of varieties
\[k\colon C^I\to \ch^{-1}(\bn), \qquad  (x_i)_{i\in I}\mapsto  \left(([\O_{x_i}],\ell_i)\right)_{i\in I}.\]
Let $\cT$ be a very flat family of semisimple torsion sheaves on $C$ with height partition $\bl$ over a scheme $S$. By Lemma \ref{lem_local_structure}\,(ii) there is an {\'e}tale cover $S'\to S$ such that the pullback of $\cT$ to $S'\times C$ takes the form $\bigoplus_{i\in I} \gamma_{y_i,*}(V_i)$, for morphisms $y_i\colon S'\to C$ with pairwise disjoint graphs, and vector bundles $V_i$ on $S'$. The assumption on the height partition means that we can choose the indexing so that $\rk(V_i)=\ell_i$ for all $i\in I$. Over each connected component of $S'$, the graphs of the morphisms $y_i$ are precisely the connected components of the support of the pulled-back family, so this decomposition is unique up to permuting the index set $I$ by a locally-constant function $S'\to G_{\bl}$. It follows that the composite of the morphism $k\circ (y_i)_{i\in I}\colon S'\to \ch^{-1}(\bn)$ with the quotient map $\ch^{-1}(\bn)\to \ch^{-1}(\bn)/G_{\bl}$ is independent of the choices made, and therefore descends to a morphism $S\to \ch^{-1}(\bn)/G_{\bl}$. This construction is compatible with base-change, and hence defines a morphism of stacks. By construction, it sends a sheaf $T=\bigoplus_{i\in I}\O_{x_i}^{\oplus \ell_i}$, with the points $x_i\in C$ distinct, to its $K$-type $\{([\O_{x_i}],\ell_i):i\in I\}$.
\end{proof}

We shall also need the following consequence of Lemma \ref{lem_local_structure}, which shows that a very flat family of polystable objects whose $K$-type has been ordered decomposes canonically into isotypic pieces. Let $\ch^{-1}(\bn)^0\subset \ch^{-1}(\bn)$ denote the open subset consisting of ordered $K$-lifts $\{(s_i,\ell_i):i\in I\}$ for which the classes $s_i\in K(C)$ are pairwise distinct. The group $G_{\bl}$ acts freely on this subset, and by Remark \ref{stan}\,(ii) the morphism \eqref{themap} takes values in the quotient $\ch^{-1}(\bn)^0/G_{\bl}$.

Note that a family of stable objects of phase $\half$ over a scheme $S$ is the same thing as an $S$-flat family of skyscraper sheaves on $C$, and is therefore of the form $\gamma_{y,*}(L)$ for some morphism $y\colon S\to C$ and some line bundle $L$ on $S$ (to see this one can argue as in the proof of Lemma \ref{lem_local_structure}, noting that the algebra $\lEnd_{\O_S}(V)$ is commutative when $V$ has rank one). In particular, any such family is very flat by Lemma \ref{lem_local_structure}\,(i). Applying auto-equivalences of $\D(C)$, it follows that any family of stable objects of phase $\phi\in \bR$ over $S$ is very flat. Taking $\bl=\{1\}$ in Prop. \ref{sunn} we can therefore associate to such a family a morphism $S\to \ch^{-1}(v)$, which we call its \emph{classifying map}.

\begin{lemma}
\label{lem_isotypic}
Let $\cE$ be a very flat family of polystable objects of phase $\phi$ and height partition $\bl$ over a scheme $S$, and suppose given a morphism $\kappa=(\kappa_i)_{i\in I}\colon S\to \ch^{-1}(\bn)^0$ lifting the morphism $S\to \ch^{-1}(\bn)^0/G_{\bl}$ defined by the $K$-type of $\cE$.
\begin{itemize}
\item[(i)] There is a unique direct sum decomposition $\cE=\bigoplus_{i\in I}\cE_i$ such that, for each point $s\in S$ and each $i\in I$, the object $(\cE_i)_s$ is a direct sum of $\ell_i$ copies of the stable object of phase $\phi$ with class $\kappa_i(s)$.

\item[(ii)] Suppose that $\cS_i$ is a family of stable objects of phase $\phi$ over $S$ whose classifying map is $\kappa_i$. Then $V_i=H^0\big(\bbR\pi_{S,*}\,\bbR\lHom_{\O_{S\times C}}(\cS_i,\cE_i)\big)$ is a vector bundle of rank $\ell_i$ on $S$, and the natural map $\pi_S^*(V_i)\tensor \cS_i\to \cE_i$ is an isomorphism.
\end{itemize}
\end{lemma}

\begin{proof}
Applying an auto-equivalence of $\D(C)$ as before, we can assume that $\phi=\half$, so that $\cE$ is a very flat family of semisimple torsion sheaves. Using the isomorphism $k$ from the proof of Prop. \ref{sunn} we can write $\kappa=k\circ (y_i)_{i\in I}$ for uniquely-defined morphisms $y_i\colon S\to C$, whose graphs are pairwise disjoint. Take an {\'e}tale cover $S'\to S$, and a decomposition of the pullback of $\cE$ to $S'\times C$, as in the proof of Prop. \ref{sunn}. Since the quotient map $\ch^{-1}(\bn)^0\to \ch^{-1}(\bn)^0/G_{\bl}$ is a $G_{\bl}$-torsor, any two lifts of a given morphism $S'\to \ch^{-1}(\bn)^0/G_{\bl}$ differ by the action of a locally-constant function $S'\to G_{\bl}$. Relabelling the summands, we can therefore assume that the morphisms $S'\to C$ appearing in the decomposition are the pullbacks of the morphisms $y_i$. The summands are then uniquely determined, since they are the restrictions of the pullback of $\cE$ to the pullbacks of the graphs of the morphisms $y_i$, and it follows that they descend to give the decomposition of part (i). Moreover $\cE_i=\gamma_{y_i,*}(W_i)$, where $W_i=\pi_{S,*}(\cE_i)$ is a vector bundle of rank $\ell_i$ on $S$.

For part (ii), note that, as explained above, we have $\cS_i=\gamma_{y,*}(L_i)$ for some morphism $y\colon S\to C$ and some line bundle $L_i$ on $S$, and the assumption on the classifying map of $\cS_i$ gives $y=y_i$. Then $V_i=\lHom_{\O_S}(L_i,W_i)$, and the claim is clear.
\end{proof}

\begin{remark}
\label{rem2}
Sending a semistable sheaf to its $K$-type gives a set-theoretic  extension of the map  \eqref{themap} to $\cM_{\ss}^{\vf}(C,\phi)_{\bl}$. Whether this extension is induced by a morphism of stacks is more delicate however.
\end{remark}


\section{Moduli stacks of boomerangs}
\label{sec:moduli}

Let $C$ be a smooth projective curve of genus 1, and fix a balanced seed $\bw$. The aim of this section is to construct the moduli stack  $\Boom_\bw(C)$  parameterising boomerangs of  $N$-type $\bw$ in the category $\D(C)$, and to prove Theorem \ref{routine} from the introduction.

\subsection{$K$-type and $N$-type}

Recall the definition of a boomerang \[0=R_0\lRa{f_1} R_1 \lRa{f_2}\cdots\lRa{f_{h-1}} R_{h-1}\lRa{f_h} R_h=0\]in $\D(C)$ from Section \ref{fi}. 
We define the $K$-type of such a boomerang to be the union of the $K$-types of the semistable factors $T_i=\Cone(f_i)$, and similarly for the $N$-type. Note that rotation-equivalent boomerangs have the same $K$-type and $N$-type.

Let us spell this out in the case when the boomerang is polystable, so that we can write
\[\bigoplus_{j=1}^h T_j=\bigoplus_{i\in I} S_i^{\oplus \ell_i},\]
 with  the $S_i$ pairwise non-isomorphic stable objects, and $\ell_i\in \bN$. The 
\emph{$K$-type} of the boomerang is then  the unordered collection of elements
\[\left\{(s_i,\ell_i):i\in I\right\}\subset K(C)\times \bN,\]
where $s_i=[S_i]\in K(C)$, and  
the \emph{$N$-type}  is the unordered collection of elements
\[\left\{(v_i,\ell_i):i\in I\right\}\subset \bZ^2\times \bN,\]
where $v_i=\ch(S_i)\in \bZ^2$.

We can equivalently encode the $N$-type as the unordered collection of elements \[\bw=\{w_i:i\in I\}\subset \bZ^2,\]
 where $w_i=\ell_i\cdot v_i$. Indeed, by Lemma \ref{inde}\,(ii), the classes $v_i\in \bZ^2$ are primitive, so given $w_i\in \bZ^2$ we can uniquely reconstruct $(v_i,\ell_i)$ by writing $w_i=\ell_i\cdot v_i$ with $\ell_i\in \bN$ and $v_i\in \bZ^2$ primitive.

The fact that the boomerang is a filtration of the zero object gives relations
\[\sum_{i\in I} \ell_i\cdot s_i =0\in K(C), \qquad \sum_{i\in I} w_i = \sum_{i \in I} \ell_i\cdot v_i=0 \in \bZ^2.\]
Thus $\bw$ is a balanced seed  in the sense of Definition \ref{bs}.

\subsection{Families of boomerangs}

We can now define family versions of the objects of Section \ref{fi}.

\begin{definition}
\label{def_family_boom}
A \emph{family of boomerangs} in $\D(C)$ over $S$ of period $h$ is a collection of morphisms
\[0=\cR_0\lRa{f_1} \cR_1 \lRa{f_2}\cdots\lRa{f_{h-1}} \cR_{h-1}\lRa{f_h} \cR_h=0,\]
in $\D(S\times C)$ such that
\begin{itemize}
\item[(i)]for every point $s\in S$ the restriction $\bbL (i_s\times \id_C)^*(\cR_\blob)$ is a boomerang in $\D(C)$,
\item[(ii)]each object $T_i=\Cone(f_i)$ is a very flat family of semistable objects.
\end{itemize}
\end{definition}

For part (ii) note that by part (i), $T_i$ is automatically a family of semistable objects; the extra condition is that this family is very flat. 

\begin{definition}
A \emph{family of double ascending filtrations} on $C$ over $S$ of lengths $p,q$ is a sheaf $\cE\in \Coh(S\times C)$, flat over $S$, together with filtrations by $S$-flat subsheaves
\[0=\cP_0\subset \cP_1\subset \cdots \subset \cP_p=\cE, \qquad 0=\cQ_0\subset \cQ_1\subset \cdots \subset \cQ_q=\cE,\]
such that
\begin{itemize}
\item[(i)] for every point $s\in S$, applying $\bbL (i_s\times \id_C)^*$ gives a double ascending filtration in $\Coh(C)$,
\item[(ii)] the factors
$\cU_i=\cP_i/\cP_{i-1}$ and $\cV_i=\cQ_i/\cQ_{i-1}$ are very flat families of sheaves.
\end{itemize}
\end{definition}

To define families of enhanced boomerangs we need to introduce enhancements $\bcD(S\times C)$ of the bounded derived categories $\D(S\times C)$, and lift the functors $\bbL (f\times \id_C)^*$ to these enhancements.  Note that by \cite{CS} such enhancements are unique up to quasi-equivalence. 

\begin{definition}
A \emph{family of enhanced boomerangs} in $\D(C)$ over $S$ of period $h$ is a quasi-functor $\boldsymbol{F}\colon \bcC_h\to \bcD(S\times C)$ such that
\begin{itemize}
\item[(i)]for each $s\in S$ the composition $\bbL (i_s\times \id_C)^*\circ \boldsymbol{F}\colon \bcC_h\to \bcD(C)$ is an enhanced boomerang,
\item[(ii)]setting $F=H^0(\boldsymbol{F})$, each object $T_i=F(W_i)$ is a very flat family of semistable objects.
\end{itemize}
\end{definition}

We can define isomorphisms of families of  boomerangs, double filtrations and enhanced boomerangs in the obvious way.

\subsection{Stacks of boomerangs}
Let us set  $\phi=-\half$ so that $\cP((\phi,\phi+1])=\Coh(C)\subset \D(C)$. 
Using the notions of families defined above we obtain categories fibered in groupoids
\begin{itemize}
\item[(i)] $\Boom_h^\phi(C)$ of boomerangs in $\D(C)$ of period $h$ with phase-range  in $(\phi,\phi+2]$, 
\item[(ii)] $\DFilt_h^\phi(C)$ of  double filtrations in the category $\cP((\phi,\phi+1])=\Coh(C)$ of total length $h$,
\item[(iii)]$\Boom_h^{\circlearrowright}(C)$ of rotation-equivalence classes of boomerangs in $\D(C)$ of period $h$.
\end{itemize}

The results of Section \ref{fi} then extend without serious effort to the case of families and therefore define
equivalences
\[\Boom_h^\phi(C)\isom \DFilt_h^\phi(C)\isom \Boom_h^{\circlearrowright}(C).\]

Let us briefly indicate why. Given a family of boomerangs over $S$ with phase range contained in $(\phi,\phi+2]$, the argument of Prop. \ref{lem_doubly_filtered} applies to its restriction to each point $s\in S$, and shows in particular that the derived restrictions of the objects $\cR_i$ to the fibres $\{s\}\times C$ are all sheaves. It follows that the objects $\cR_i$ are $S$-flat coherent sheaves on $S\times C$. Moreover, if $p$ denotes the locally-constant function on $S$ defined as in the proof of Prop. \ref{lem_doubly_filtered}, the maps $f_i$ are injective with $S$-flat cokernels for $i\leq p$, and surjective for $i>p$. The construction of Prop. \ref{lem_doubly_filtered} then gives a family of double ascending filtrations, and the inverse construction also works in families. For the second equivalence one first extends Prop. \ref{monday} to families: the proof of that result only involves the full subcategory of the enhancement $\bcD(S\times C)$ whose objects are the sheaves $\cR_i$, and since there are no negative Ext groups between such objects, Lemma \ref{dg} applies as before. This leads to a rotation operation on families of boomerangs which is compatible with base-change. Since the phases of the factors of a family of boomerangs are locally-constant on $S$, one can then argue exactly as in Lemma \ref{bij}.

\begin{remark} There are similar equivalences for  arbitrary $\phi\in \bR$. One way to establish them  is to use auto-equivalences of $\D(C)$ to reduce to the case $\phi=-\half$. Since we will not need this generalisation we omit the details.
\end{remark}

Prop. \ref{later2} ensures that the $N$-type of a family of boomerangs is locally-constant. We denote by $\Boom_\bw(C)$ the category fibered in groupoids whose objects are boomerangs in $\D(C)$ of $N$-type $\bw$. We can view its objects via any of the three realisations (i)-(iii) above. Note also that  the $N$-type determines the period $h$, and also the lengths $p,q\in \bN$ of the associated double ascending filtration in $\Coh(C)$.

\begin{prop}
The fibered category $\Boom_\bw(C)$ is an algebraic stack of finite type. The subcategory of polystable boomerangs $\Boom^0_\bw(C)$ is an open substack.
\end{prop}

\begin{proof}
Let $\Coh(C)$ be the algebraic stack of coherent sheaves on $C$, and $\Filt^r(C)$ the algebraic stack of coherent sheaves equipped with length $r$ filtrations.
Consider the fibre product \[\begin{tikzcd} \cX\ar[r]\ar[d] & \Filt^p(C)\ar[d,"b\;"']\\
\Filt^q(C)\ar[r,"b"] &\Coh(C).\end{tikzcd}\]
  where the maps $b$  send a filtered sheaf to the underlying sheaf.

  The stack $\cX$ has $h=p+q$ morphisms to $\Coh(C)$ taking the factors of the filtrations.  Asking that the factors are semistable with prescribed phases is an open condition, and by Prop. \ref{obv},  insisting that  the resulting families of semistables are very flat is a locally-closed condition.  Fixing the  $N$-type $\bw$ is then an open and closed   condition by Prop. \ref{later2}\,(i).
  
  Imposing all these conditions defines a locally-closed substack  $\cX^0\subset \cX$ which is isomorphic to the stack of double filtrations in $\Coh(C)$ with $N$-type $\bw$. Note that the underlying sheaf $E$ of any such filtration lies in a finite type substack of $\Coh(C)$, since the Harder-Narasimhan factors of $E$ have phases bounded by the phases of the semistable factors $T_i$. Since the maps $b$ are of finite type, it follows that $\cX^0$ is also. 
Finally,   polystability is an  open condition by Prop. \ref{later2}\,(ii).
\end{proof}

\subsection{Factor projection}
\label{sec_factor}

Let $\bw=\{w_i:i\in I\}\subset \bZ^2$ be a balanced seed  and write $w_i=\ell_i\cdot v_i$ with $\ell_i\in \bN$ and $v_i\in \bZ^2$ primitive in the usual way.  

 \begin{definition} \label{def_K_lift} 
  \begin{itemize}
  \item[(i)]A \emph{balanced $K$-lift} of $\bw$ is a collection of  elements \[\bs=\{s_i:i\in I\}\subset K(C)\] such that $\ch(s_i)=v_i$ for all $i\in I$, and 
$\sum_{i\in I} \ell_i\cdot s_i=0.$

\item[(ii)]A balanced $K$-lift  is \emph{non-degenerate} if $i\neq j \implies s_i\neq s_j$.
\end{itemize}
\end{definition}

As with the balanced seed $\bw$ itself, the collection $\bs$ is unordered. More precisely, a balanced $K$-lift of $\bw$ is a multiset of elements $(s_i,\ell_i)\in K(C)\times \bN$ satisfying the balancing condition, with each $\ch(s_i)$ primitive, whose image under the map $(s,\ell)\mapsto \ell\cdot \ch(s)$ is the multiset $\bw$. When the elements of $\bw$ are all primitive, this is the same thing as a multiset of elements of $K(C)$ which sum to zero, and whose image under the map $\ch$ is $\bw$.

It will sometimes be necessary to keep track of the indexing. We then fix a representative $\bw\colon I\to \bZ^2\setminus\{0\}$ of the balanced seed $\bw$, as in the discussion following Definition \ref{bs}, and define an \emph{ordered balanced $K$-lift} of $\bw$ to be a map $I\to K(C)$, written $i\mapsto s_i$, satisfying the two conditions of Definition \ref{def_K_lift}\,(i). The group $G_\bw$ of permutations of $I$ preserving the map $\bw$ acts on the set of ordered balanced $K$-lifts of $\bw$ by permuting the indices, and a balanced $K$-lift of $\bw$ is the same thing as an orbit of this action. The action is free on the subset of non-degenerate lifts.

 We write $\Base^{\ord}_{\bw}(C)$ for the set of ordered balanced $K$-lifts of $\bw$. It is a torsor for the algebraic group
 \[A=\big\{(a_i)_{i\in I}\in \left(\ch^{-1}(0)\right)^I: \sum_{i \in I} \ell_i \cdot a_i=0\big\}.\]
Via the isomorphism \eqref{ch0} it is therefore  a finite union of algebraic varieties. 

\begin{lemma} \label{lem_base_connected_components}
The scheme $\Base^{\ord}_{\bw}(C)$ has $g^2$ connected components, where $g=\gcd(\{\ell_i:i\in I\})$. Each component is a torsor for an abelian variety.
\end{lemma}

\begin{proof}
Let $\mathbf{d}=(d_i)_{i=1}^n$ be a sequence of integers. Consider the map \[\mu_{\bf d}\colon (\Pic^0(C))^n \to \Pic^0(C), \qquad (x_i)_{i=1}^n 
\mapsto \sum_{i=1}^n d_ix_i.\] We claim that the kernel $K$ of $\mu_{\bf d}$
has $g^2$ components, where $g=\gcd\left(\{d_i\}_{i=1}^n\right)$. Let us write $d_i=gd_i'$. Then $\mu_{\bf d}$  factors as \[(\Pic^0(C))^n \xrightarrow{\mu_{\bf d}'} \Pic^0(C) \xrightarrow{g\cdot\_}
\Pic^0(C).\] Thus $K$ surjects onto $g^{-1}(0)$ and is the union of $g^2$ torsors for the group $\ker(\mu_{\bf d'})$.

We are left to prove the claim for $g=1$. In this case, there exists $A \in GL_n(\bZ)$ sending ${\bf d}=(d_1, \dots, d_n)$ to $(1,0, \dots, 0)$. Moreover, $A$ naturally defines an automorphism of $(\Pic^0(C))^n$. After conjugation by this automorphism, the map $\mu_{\bf d}$ becomes the map  
\[(\Pic^0(C))^{n}\to \Pic^0(C), \qquad (x_i)_{i=1}^{n} \mapsto x_1,\] and so $K \isom (\Pic^0(C))^{n-1}$ is indeed connected.
\end{proof}

We write $\Base_\bw(C)$ for the set of balanced $K$-lifts of $\bw$. By the above it is the quotient
\[\Base_\bw(C)=\Base^{\ord}_\bw(C)/G_\bw.\]

\begin{lemma}
\label{lem_base_smooth}
The scheme $\Base_\bw(C)$ is smooth and projective.
\end{lemma}

\begin{proof}
For each of the distinct elements $u$ of $\bw$ set $I_u=\{i\in I:w_i=u\}$, and write $u=\ell(u)\cdot v(u)$ with $\ell(u)\in \bN$ and $v(u)\in \bZ^2$ primitive. By \eqref{eq_group} the group $G_\bw$ is the product of the symmetric groups of the sets $I_u$, so the quotient by $G_\bw$ of the product of the varieties $\ch^{-1}(v_i)$ is the variety
\[X=\prod_u \Sym^{|I_u|}\big(\ch^{-1}(v(u))\big).\]
By the isomorphism \eqref{ch0}, each of the varieties $\ch^{-1}(v(u))$ is a torsor for the abelian variety $\Pic^0(C)$, and is therefore a smooth projective curve. Since symmetric products of smooth projective curves are smooth and projective, so is $X$. The sum appearing in the balancing condition defines a $G_\bw$-invariant morphism from the product of the varieties $\ch^{-1}(v_i)$ to $\ch^{-1}(0)$, whose fibre over $0$ is $\Base^{\ord}_\bw(C)$. It descends to a morphism $q\colon X\to \ch^{-1}(0)$, and since we work in characteristic zero, the quotient $\Base_\bw(C)$ is the fibre of $q$ over $0$. It therefore remains to show that the morphism $q$ is smooth. Fix one of the elements $u$. The abelian variety $\ch^{-1}(0)$ acts on $X$ by translating the points of the corresponding factor, and this action satisfies $q(a\cdot x)=q(x)+|I_u|\cdot \ell(u)\cdot a$. Since multiplication by a nonzero integer is an {\'e}tale endomorphism of $\ch^{-1}(0)$, it follows that the derivative of $q$ is surjective at every point of $X$.
\end{proof}

The non-degenerate ordered balanced $K$-lifts of $\bw$ define a $G_\bw$-invariant open subset \[\Base^{\ord,0}_{\bw}(C)\subset \Base^{\ord}_{\bw}(C),\]
on which the group $G_\bw$ acts freely. Its quotient is the open subset $\Base^0_{\bw}(C)\subset \Base_{\bw}(C)$ of non-degenerate balanced $K$-lifts.
The $K$-type of a boomerang of $N$-type $\bw$ is an unordered collection of elements of $K(C)\times \bN$, and is a balanced $K$-lift of $\bw$ in the above sense. In other words, it defines a point of $\Base_\bw(C)$. This point lies in the open subset $\Base^0_\bw(C)$ precisely if the boomerang is polystable: this follows from Remark \ref{stan}\,(ii), together with the observation that stable summands of distinct factors of a boomerang have distinct classes in $K(C)$, because their phases are distinct and differ by less than 2.

\begin{prop}Sending a polystable boomerang to its $K$-type defines a morphism
\begin{equation}\label{pi}\pi\colon \Boom^0_\bw(C)\to \Base^0_\bw(C).\end{equation}
\end{prop}

\begin{proof}
By definition, the $K$-type of a boomerang is the union of the $K$-types of its factors $T_i$. There are well-defined maps $t_i\colon \Boom^0_\bw(C)\to \cM_{\ps}^{\vf}(C,\phi_i)_{\bl_i}$ sending a boomerang to the corresponding factor.  Composing these with the maps $\cM_{\ps}^{\vf}(C,\phi_i)_{\bl_i}\to \ch^{-1}(\bn_i)/G_{\bl_i}$ of Prop. \ref{sunn} gives a morphism from $\Boom^0_\bw(C)$ to the product of the spaces $\ch^{-1}(\bn_i)/G_{\bl_i}$, which is the quotient of the product of the spaces $\ch^{-1}(\bn_i)$ by the group $G_\bw$. The balancing condition defines a closed subscheme $\Base_\bw(C)$ of this quotient, and the morphism we have constructed factors through it. Indeed, sending a collection of objects to the tensor product of their determinants defines a morphism from the product of the stacks $\cM_{\ps}^{\vf}(C,\phi_i)_{\bl_i}$ to $\Pic^0(C)$. Under the identification of $K(C)$ with $\bZ\oplus \Pic(C)$ given by the rank and the determinant, it agrees on points with the morphism defined by the sum appearing in the balancing condition, and since these stacks are reduced by Remark \ref{rem_smooth}, the two morphisms coincide. For a family of boomerangs over $S$ the tensor product of the determinants of the factors $T_i$ is the trivial line bundle on $S\times C$, because the determinant is multiplicative in triangles. Finally, as explained above, the resulting $K$-lifts are non-degenerate.
\end{proof}

\begin{remark}
It would be possible to instead define a $K$-lift as a collection of elements $\{t_i:i\in I\}\subset K(C)$ such that $\ch(t_i)=w_i$ and $\sum_i t_i=0$. This would not give the same result as Definition \ref{def_K_lift} due to torsion in $\Pic^0(C)$. 
The reason we prefer Definition \ref{def_K_lift}  is that in some examples, see for example Theorem \ref{hilb},  it results in the fibres of the map $\pi$ being connected, and the space $\Base_\bw(C)$ being disconnected, rather than the other way around.
\end{remark}

It follows from Lemma \ref{do} that there is an action of $\Aut \D(C)$ on the stack of all boomerangs, which is obtained by viewing it as parameterising rotation equivalence classes. Note that the even shifts in $\Aut \D(C)$ act trivially because they are part of the rotation action. The action on numerical types is via the map $\Aut \D(C)\to \SL_2(\bZ)$ appearing in \eqref{ses}. In particular, the subgroup $\Aut^0 \D(C)$ acts on each stack $\Boom_\bw(C)$. It also acts on the space $\Base_\bw(C)$, via its action on the group $K(C)$, and the map $\pi$ of \eqref{pi} intertwines these actions. 

\begin{prop} \label{lem_GL2}
If two balanced seeds  $\bw_1$ and $\bw_2$
differ by the action of $\GL_2(\bZ)$,  there are isomorphisms
\[\begin{tikzcd}
 \Boom^0_{\bw_1}(C) \arrow["\pi"',d]\arrow[r,"\isom"] &\Boom^0_{\bw_2}(C)\arrow[d,"\pi"] \\
  \Base_{\bw_1}(C) \arrow[r,"\isom"] &\Base_{\bw_2}(C)
\end{tikzcd}\]
These isomorphisms intertwine the actions of the group $\Aut^0 \D(C)$, up to an automorphism of this group.
\end{prop}

\begin{proof}
Replacing $\GL_2(\bZ)$ by $\SL_2(\bZ)$, this follows from the action of $\Aut \D(C)$. To get the full result we can further consider the duality functor $\bbR\lHom_{\O_C}(-,\O_C)$. The induced action on $\bZ^2$ is $(r,d)\mapsto (r,-d)$, and since the factors of the dual of a boomerang are the shifts by $[1]$ of the duals of the factors, the induced action on $N$-types is $(r,d)\mapsto (-r,d)$. Although this functor is contravariant it still induces a map on boomerangs, since it also reverses the orientation of the phases $\phi_i$. For the last statement, note that by \eqref{ses} the subgroup $\Aut^0\D(C)\times \bZ$ is normal in $\Aut \D(C)$. It is also preserved by conjugation by the duality functor, and the even shifts act trivially on all the spaces in the diagram.
\end{proof}


\section{Boomerangs from del Pezzo surfaces}
\label{sec:bdp}

This section contains the key ideas for the proof of Theorem \ref{preview}. 
Let $Z$ be a del Pezzo surface with a smooth anti-canonical divisor $C\subset Z$. Given a very strong exceptional collection  of bundles $\bE$ on $Z$ we define a balanced seed $\bw$ of del Pezzo type, 
and a natural balanced $K$-lift  of $\bw$,
and hence a point in $\Base_\bw(C)$.  When $\bE$ is also well-cut (see Definition \ref{good}) we then show that the fibre of the map \eqref{pi}  over this point can be identified with the moduli space of skyscraper sheaves on   $Z\setminus C$.

\subsection{Balanced seeds from exceptional collections}
We refer to Section \ref{ec} for basic properties of  exceptional collections, and use the notation introduced there. In particular, given a del Pezzo surface $Z$, the degree of an object $E\in \D(Z)$ is  defined to be $d(E)=c_1(E)\cdot (-K_Z)\in \bZ$. 

 Let $\bE=(E_1,\ldots,E_n)$ be a very strong exceptional collection of bundles on a del Pezzo surface $Z$. Let $\bF=(F^n,\ldots, F^1)$ be the dual  collection to $\bE$. Set  $I=\{1,\ldots,n\}$ and for each $i\in I$ define
\begin{equation}
\label{seedy}\ell_i=r(E_i)\in \bN,  \qquad v_i=(r(F^i),d(F^i))\in \bZ^2, \qquad w_i=\ell_i\cdot v_i\in \bZ^2.\end{equation}
By Lemma \ref{inde}(ii) and Prop. \ref{pop}, the vectors $v_i \in \bZ^2$ are primitive.
We denote by $\bw(\bE)$ the collection of vectors $\{w_i:i\in I\}\subset \bZ^2$.
Recall from Section~\ref{bsd} the notion of a balanced seed of del Pezzo type.

\begin{lemma}
\label{isnice}
The collection $\bw(\bE)$ is a balanced seed of del Pezzo type in $\bZ^2$. 
\end{lemma}

\begin{proof}
We first show that $\bw(\bE)$ is a balanced seed in $\bZ^2$. We must just check the balancing condition $\sum_{i} w_i=0$. Recall from Section \ref{ec} the abelian category $\cB\subset \D(Z)$ associated to $\bE$. 
Since 
$\cB$  has finite length, with simple objects $F^i$, the existence of Jordan-H{\"o}lder filtrations implies that for any $G\in \cB$
\begin{equation}\label{eq}[G]=\sum_{i\in I} \dim_{\bC}\Hom_Z(E_i,G)\cdot [F^i]\in K(Z).\end{equation}
Take a point $x\in Z$ and set $G=\O_x$.  After applying the map $(r,d)\colon K(Z)\to \bZ^2$ the right-hand side becomes $\sum_{i}w_i$, whereas the left-hand side gives 0. This establishes that $\bw(\bE)$ is a balanced seed. Furthermore, $\bw(\bE)$ is
of del Pezzo type by \cite[Theorem 5.6, Lemma 5.7]{bousseau2026geometric}.
\end{proof}

\begin{thm}
\label{thm_bijection}
The map
$(Z,\bE)\mapsto \bw(\bE)$
induces a bijection between the 10 deformation classes of del Pezzo surfaces and the 10 equivalence classes of balanced seeds of del Pezzo type, under mutations and the action of $\GL_2(\bZ)$.
\end{thm}

\begin{proof}
By Lemma \ref{isnice}, if $\bE$ is a very strong exceptional collection of bundles on a del Pezzo surface $Z$, then $\bw(\bE)$ is a balanced seed of del Pezzo type.
We first show that the equivalence class of $\bw(\bE)$ determines the deformation type of $Z$. The number of elements of $\bw(\bE)$ is equal to $\rk K(Z)$, and is invariant under mutations and the action of $\GL_2(\bZ)$. This determines the deformation type of $Z$ except when $\rk K(Z)=4$, in which case the two possibilities are $\bP^1\times\bP^1$ and the one-point blow-up of $\bP^2$.
To distinguish these two cases, given a balanced seed $\bw=\{w_i: i\in I\}$ with $w_i=\ell_i v_i$ with $v_i$ primitive, set
\[
\Lambda_{\bw}:=\sum_i\bZ v_i\subset\bZ^2.
\]
The index of $\Lambda_{\bw}$ in $\bZ^2$ is invariant under mutations and the action of $\GL_2(\bZ)$. Indeed, the mutation formulas express the $v_i'$ as integral linear combinations of the $v_i$, and the reverse inclusion follows by applying the inverse mutation.
For $\bw=\bw(\bE)$, the classes of the objects in the dual exceptional collection form a basis of $K(Z)$, and hence
$\Lambda_{\bw(\bE)}
=\operatorname{im}\bigl((r,d)\colon K(Z)\to\bZ^2\bigr)$.
For $Z=\bP^1\times\bP^1$, every divisor has even anti-canonical degree, and therefore
$\Lambda_{\bw(\bE)}=\bZ\times 2\bZ$, which has index $2$ in $\bZ^2$.
For the one-point blow-up of $\bP^2$, the classes of $\O_Z$ and of the structure sheaf of the exceptional curve have images $(1,0)$ and $(0,1)$, respectively, and hence
$\Lambda_{\bw(\bE)}=\bZ^2$.

Thus the deformation type of $Z$ depends only on the equivalence class of $\bw(\bE)$. We therefore obtain a well-defined map
\[
\left\{
\begin{array}{c}
\text{equivalence classes of seeds $\bw(\bE)$ arising}\\
\text{from very strong exceptional collections}
\end{array}
\right\}
\longrightarrow
\left\{
\begin{array}{c}
\text{deformation classes}\\
\text{of del Pezzo surfaces}
\end{array}
\right\}.
\]
This map is surjective, since every del Pezzo surface admits a very strong exceptional collection of bundles by \cite[Prop. 4.8]{bousseau2026geometric}. Moreover, there are $10$ deformation classes of del Pezzo surfaces, whereas, by Theorem \ref{thm_del_pezzo}, there are exactly $10$ equivalence classes of balanced seeds of del Pezzo type. It follows that the above map is a bijection and, moreover, that every equivalence class of balanced seeds of del Pezzo type is represented by a seed of the form $\bw(\bE)$. This proves the result.
\end{proof}

Recall from Definition~\ref{good} the notion of a well-cut very strong exceptional collection.

\begin{cor}
\label{cor_del_pezzo_type}
Let $\bw$ be a seed of del Pezzo type, and $Z$ be a del Pezzo surface in the corresponding deformation class given by Theorem \ref{thm_bijection}.
Then, there exist $g\in \GL_2(\bZ)$ and a well-cut very strong exceptional collection of bundles $\bE$ on $Z$ such that $\bw=g(\bw(\bE))$.
\end{cor}

\begin{proof}
Choose a very strong exceptional collection of bundles $\bE_0$ on $Z$, which exists by \cite[Prop. 4.8]{bousseau2026geometric}. By Theorem \ref{thm_bijection}, the seeds $\bw$ and $\bw(\bE_0)$ are equivalent under mutations and the action of $\GL_2(\bZ)$. By the compatibility between mutations of balanced seeds and tilting of very strong exceptional collections \cite[Prop. 5.10]{bousseau2026geometric}, there exist a very strong exceptional collection of bundles $\bE_1$ on $Z$ and $g\in\GL_2(\bZ)$ such that
$\bw=g(\bw(\bE_1))$.
Finally, by Lemma \ref{lem_well_cut}, the helix generated by $\bE_1$ contains a well-cut thread $\bE$. By \cite[Lemma 4.15]{bousseau2026geometric}, there exists $h\in\GL_2(\bZ)$ such that
$\bw(\bE_1)=h(\bw(\bE))$,
and so $\bw=(g\circ h)(\bw(\bE))$, with $g \circ h \in GL_2(\bZ)$.
\end{proof}

\subsection{From skyscrapers to boomerangs}
\label{sec_sky_boom}

Let us consider a well-cut very strong exceptional collection of bundles $\bE=(E_1,\ldots,E_n)$ on a del Pezzo surface $Z$ with dual collection $\bF=(F^n,\ldots, F^1)$.
Let us now also choose a smooth projective curve $C$ of genus 1 with a  closed embedding $s\colon C\into Z$ whose image is an anti-canonical divisor.

Recall from Prop. \ref{pop} that the objects  $S_i=\mathbf{L} s^*(F^i)\in \D(C)$ are stable.

\begin{prop}
\label{inc_phase}
There are phase inequalities
\[\phi(S_1)\leq \cdots \leq \phi(S_n)< \phi(S_1)+2\,.\]
\end{prop}

\begin{proof}
Since $\bE$ is a very strong exceptional collection, it follows from \cite[Prop. 4.9(ii)]{bousseau2026geometric} that 
\[\phi(S_1)\leq \cdots \leq \phi(S_n)\leq \phi(S_1)+2.\]
The strict inequality $\phi(S_n)< \phi(S_1)+2$ follows from the well-cut condition. Indeed, by \cite[Cor. 2.10]{BS}, we have $F^1=E_1$ and $F^n=E_n \otimes \omega_Z[2]$. Thus $S_1$ and $S_n[-2]$ are the restrictions to $C$ of the bundles $E_1$ and $E_n\otimes \omega_Z$, which have slopes $\mu(E_1)$ and $\mu(E_n)-K_Z^2$ respectively. The well-cut condition $\mu(E_n)<\mu(E_1)+K_Z^2$ is therefore equivalent to the inequality $\phi(S_n[-2])< \phi(S_1)$, that is, to $\phi(S_n)< \phi(S_1)+2$.
\end{proof}

\begin{lemma}
\label{diff}
For $1\leq i\neq j\leq n$ and $k\in \bZ$ we have $S_i\ncong S_j[2k]$.
\end{lemma}

\begin{proof}
 
 For any objects $A,B\in \D(Z)$ there  is a triangle in $\D(Z)$
\[\bbR\lHom_{\O_Z}(A,B)\tensor \omega_Z\to \bbR\lHom_{\O_Z}(A,B)\to \bbR s_* (\bbL s^*(\bbR\lHom_{\O_Z}(A,B))).\]
Taking global sections gives a triangle in the derived category of vector spaces
\begin{equation}
\label{useful}\Hom^\blob_Z(A,B\tensor\omega_Z)\lra \Hom_Z^\blob(A,B)\lra \Hom_C^\blob(\bbL s^*(A),\bbL s^*(B)).\end{equation}

Suppose now that $S_i\isom S_j[2k]$ for some $i\neq j$ and $k\in \bZ$. Reordering if necessary we can assume that $i<j$. Note that $F^i$ and $F^j$ then have the same rank and degree. We apply \eqref{useful} with $A=F^i$ and $B=F^j$. Since $i<j$, the fact that $\bF=(F^n,\ldots,F^1)$ is an exceptional collection implies that the middle term vanishes. By Serre duality, the left term is dual to $\Hom^\blob_Z(F^j,F^i)$, up to shift. Since $(F^j,F^i)$ is an exceptional pair, whose objects are shifts of sheaves with the same slope,   Prop. \ref{any}  implies that this term also vanishes. Thus $\Hom_C^\blob(S_i,S_j)=0$, which contradicts the assumption that $S_i\isom S_j[2k]$.
\end{proof}

Set $I=\{1,\ldots,n\}$ and define the balanced seed $\bw(\bE)$ by the relations \eqref{seedy} as before.  For each $i\in I$ set $s_i=[S_i]\in K(C)$, and define $\bs(\bE)=\{s_i:i\in I\}$.

\begin{lemma}
\label{nondeg}
The set $\bs(\bE)$ is a non-degenerate balanced $K$-lift of $\bw(\bE)$.
\end{lemma}

\begin{proof}
First we show that $\bs=\bs(\bE)$ defines a balanced $K$-lift of $\bw=\bw(\bE)$. By definition we have $\ch(s_i)=v_i$. The balancing condition $\sum_{i\in I}\ell_i\cdot s_i=0$ follows as in the proof of Lemma \ref{isnice}. Namely, consider the relation \eqref{eq} where $G=\O_x$ with $x\in Z\setminus C$. Then apply $s^*\colon K(Z)\to K(C)$ and note that the left-hand side becomes zero.

Let us now check the non-degeneracy condition. Suppose for a contradiction that there exist $i\neq j\in I$ such that $s_i=s_j\in K(C)$. By Lemma \ref{inde}(iii) this implies $S_i\isom S_j[2k]$ for some $k\in \bZ$ which contradicts Lemma \ref{diff}.
\end{proof}

Let us now explain how a point $x\in Z\setminus C$ determines a  boomerang on $C$. Since $\bF=(F^n, \dots, F^1)$ is a full exceptional collection, it defines a semi-orthogonal decomposition 
\[D(Z) = \langle \langle F^n \rangle, \dots, \langle F^1 \rangle \rangle \,.\]
Successive projections onto the semi-orthogonal factors define for every object $R\in D(Z)$ a sequence of triangles
\begin{equation}
\begin{tikzcd}[column sep=small]\label{prime}
0 = R'_0 \arrow[rr, "f'_1"] && R'_1 \arrow[rr, "f'_2"] \arrow[dl]  && \cdots \arrow[rr, "f'_{n-1}"] && R'_{n-1} \arrow[rr, "f'_n"]  && R'_n = R \arrow[dl] \\
& T'_1 \arrow[ul, dashed]  &&& &  && T'_n \arrow[ul, dashed]
\end{tikzcd}
\end{equation}
with each $T'_{j} \in \langle F^j \rangle$. Moreover, such a sequence is unique up to a unique isomorphism (see, e.g. \cite[Prop. 4.4]{BK}). By the duality between $\bE$ and $\bF$
\[ T_j' \isom  \Hom^{\blob}_Z(E_j, R) \otimes_{\bC} F^j \,.\]
When  $R=\O_x$ for some $x \in Z$, we have $\Hom_Z(E_j, \O_x) = E_{j,x}^\vee$, and so 
\[ T_j' \isom E_{j,x}^\vee \otimes_{\bC} F^j \isom (F^j)^{\oplus \ell_j} \,.\]

Now assume that $x\in Z\setminus C$ and apply the functor $\mathbf{L} s^*$ to the diagram \eqref{prime}. Set $R_i=\bbL s^*(R'_i)$ and $T_i=\bbL s^*(T'_i)$, etc.  Since $\bbL s^*(\O_x)=0$ we  get a filtration of  $0\in \D(C)$ with polystable factors $S_j^{\oplus \ell_j}$.  Grouping terms with the same phase, and using the ordering of the phases given by Prop. \ref{inc_phase}, we get a polystable boomerang. Indeed, by Lemma \ref{diff} the objects $S_j$ are pairwise non-isomorphic, so there are no extensions between those of the same phase, and the factors of the boomerang are direct sums of the objects $S_j^{\oplus \ell_j}$. It follows that the $N$-type of the boomerang is $\bw(\bE)$ and that the $K$-type is $\bs(\bE)$. 

\subsection{From boomerangs to skyscrapers}
\label{sec_from_boom}

Let $\bE=(E_1,\ldots,E_n)$ be a well-cut, very strong  exceptional collection of bundles on $Z$,  with dual collection $\bF=(F^n,\ldots,F^1)$. Consider a polystable boomerang on $C$ whose $N$-type is $\bw=\bw(\bE)$ and $K$-type is $\bs=\bs(\bE)$. We will now explain how to determine a point $x\in Z\setminus C$.

The $K$-type determines the stable summands of the factors of the boomerang only up to even shifts, but comparing phases using Prop. \ref{inc_phase} one sees that there is a unique rotation of the boomerang whose factors are direct sums of the objects $S_j^{\oplus \ell_j}$ themselves. Replacing the boomerang by this rotation, we can refine it to a diagram
\begin{equation}
\begin{tikzcd}[column sep=small]\label{second}
0 = R_0 \arrow[rr, "f_1"] && R_1 \arrow[rr, "f_2"] \arrow[dl]  && \cdots \arrow[rr, "f_{n-1}"] && R_{n-1} \arrow[rr, "f_n"]  && R_n = 0 \arrow[dl] \\
& T_1 \arrow[ul, dashed]  &&& & && T_n \arrow[ul, dashed]
\end{tikzcd}
\end{equation}
where $T_j=\mathbf{L} s^*(T'_j)$ with $T'_j=(F^j)^{\oplus \ell_j}$.
The first step is to find a diagram \eqref{prime} in $\D(Z)$ which, on applying $\bbL s^*$, becomes isomorphic to \eqref{second}.
Suppose we have lifted the first $i$ triangles of the diagram. We must show that the map $T_{i+1}\to R_{i}[1]$ lifts to a unique map $T'_{i+1}\to R'_{i}[1]$.

Note that since $R'_{i}$ is made from extensions and shifts of $F^1, \ldots, F^{i}$, the exceptional collection property implies that $\Hom_Z^*(R'_{i},T'_{i+1})=0$. Serre duality then gives
\[\Hom^{\blob}_Z(T'_{i+1},R'_i\tensor \omega_Z)=\Hom^{\blob}_Z(R'_i,T'_{i+1})^{\vee}=0.\]
Applying  \eqref{useful} with $A=T'_{i+1}$ and $B=R'_i$ then shows that the map $T_{i+1}\to R_{i}[1]$ indeed has a unique lift to a map $T'_{i+1}\to R'_{i}[1]$.

Proceeding by induction we can lift the whole diagram \eqref{second} to a diagram \eqref{prime}, except that the object $R=R'_n$ is not yet determined. Our aim is to show that $R=\O_x$ for some $x\in Z\setminus C$.

By construction $\mathbf{L} s^*(R)=0$. Since the support of $R$ is closed, and $C\subset Z$ is an ample divisor, it follows that the support of $R$ is zero-dimensional.
We claim that for all $x\in Z$ we have
\begin{equation} \label{eq_hom_zero}
\Hom^k_Z(R,\O_x)=0\text{ unless }k\in\{0,1,2\}\,.\end{equation}

Since $R$ is an extension of the $T'_i$, to check this it is enough to check the same claim  with $R$ replaced by $F^i$ for all $1\leq i\leq n$. Write $F^i=G^i[d_i]$ with $G^i\in \Coh(Z)$ and $d_i\in \bZ$.  Since there is a nonzero map $E_i\to F^i$ and $E_i\in \Coh(Z)$, it follows that $d_i\in \{0,1,2\}$.  When $G^i$ is a bundle the claim then follows immediately. By Prop. \ref{pop}, the other possibility is that $G^i$ is the push-forward of a line bundle from an exceptional curve. But then, since $E_i$ is a bundle,  the nonzero map $E_i\to F^i$ implies that $d_i\in \{0,1\}$. The claim then follows because $\Ext^p_Z(G^i,\O_x)$ is non-vanishing only when $p\in \{0,1\}$. 

Now we consider the spectral sequence (see e.g. \cite[Ex. 2.70, Eq. (2.8)]{huyb})
\[E^{p,q}_2=\Hom^{p}_Z(H^{-q}(R),\O_x)\implies \Hom_Z^{p+q}(R,\O_x)\,,\]
with differentials $d_r^{p,q}: E_r^{p,q} \rightarrow E_r^{p+r, q-r+1}$. Since $H^{-q}(R)$ and $\cO_x$ are sheaves and $\dim Z=2$, we have $E_2^{p,q}=0$ if $p \notin \{0, 1, 2\}$. Hence  $d_r^{p,q}=0$ for $r \geq 3$, and the only potentially non-zero differentials $d_2^{p,q}$ are  
\[ d_2^{0,q}: E_2^{0,q} \rightarrow E_2^{2, q-1}\,.\] 
Thus the spectral sequence degenerates at the $E_3$ page and we obtain a (non-canonical) decomposition
\begin{equation} \label{eq_hom}
\Hom_Z^k(R, \cO_x) \isom
\bigoplus_{p+q=k} E_3^{p,q}
=\ker (d_2^{0,k}) \oplus E_2^{1, k-1} \oplus \coker (d_2^{0,k-1}) \,.\end{equation}
In particular, \eqref{eq_hom_zero} implies that $E_2^{1,k-1}=0$ unless $k \in \{0,1,2\}$, that is, 
\begin{equation} \label{eq_E_2}
E_2^{1,q}=0\text{ unless }q\in\{-1,0,1\}\,.\end{equation}

We will repeatedly use  the following fact: if $T\in \Coh(Z)$ has zero-dimensional support, and $x\in \supp(T)$ and $k\in \{0,1,2\}$, then \begin{equation} 
\label{eq_nonzero_hom}
\Hom^k_Z(T,\O_x)\neq 0 \,.
\end{equation}
Indeed, the stalk $T_x$  is a nonzero module of finite length over the two-dimensional regular local ring $\O_{Z,x}$. It surjects onto the residue field, which gives the case $k=0$, and has projective dimension $2$, which gives the case $k=2$. The case $k=1$ then follows because $\sum_k (-1)^k \dim_{\bC} \Hom^k_Z(T,\O_x)=0$ by the Riemann-Roch theorem.

Suppose $H^{-q}(R)\neq 0$. Then if $x\in \supp(H^{-q}(R))$ we get from \eqref{eq_nonzero_hom} with $k=1$ that $E_2^{1, q} \neq 0$, and so $q\in \{-1,0,1\}$ by \eqref{eq_E_2}. 

If $H^{1}(R)\neq 0$ then for $x\in \supp(H^{1}(R))$ we get from \eqref{eq_nonzero_hom} with $k=0$ that  $E^{0,-1}_2 \neq 0$. The target of $d_2^{0,-1}: E_2^{0,-1} \rightarrow E_2^{2, -2}$ is $E_2^{2,-2}=\Hom_Z^2(H^2(R), \cO_x)=0$, since we established that $H^2(R)=0$. Thus $\ker (d_2^{0,-1})=E_2^{0,-1} \neq 0$, and so $\Hom^{-1}_Z(R, \cO_x) \neq 0$ by \eqref{eq_hom}. This contradicts \eqref{eq_hom_zero}, and so proves that $H^1(R)=0$.

Similarly, if $H^{-1}(R)\neq 0$ then for $x\in \supp(H^{-1}(R))$ we get from \eqref{eq_nonzero_hom} with $k=2$ that $E^{2,1}_2 \neq 0$. The domain of $d_2^{0,2}:E_2^{0,2} \rightarrow E_2^{2,1}$
is $E_2^{0,2}=\Hom_Z^0(H^{-2}(R), \cO_x)=0$, since we established that $H^{-2}(R)=0$. Thus $\coker (d_2^{0,2}) = E_2^{2,1} \neq 0$, and so $\Hom_Z^3(R, \cO_x) \neq 0$ by \eqref{eq_hom}. 
This contradicts \eqref{eq_hom_zero}, and so proves that $H^{-1}(R)=0$.
Thus $H^q(R)=0$ unless $q=0$, and so $R$ is a sheaf.

For any $1\leq i \leq n$ we have $\chi(E_i,R)=\ell_i\cdot \chi(E_i,F^i)=\ell_i$ and the assumption that the boomerang has  $N$-type $\bw$ implies that $\ell_i=r(E_i)$. It follows that $R$ has length one, and hence $R=\O_x$ for some $x\in Z\setminus C$.

The sequence of triangles \eqref{prime} we have constructed is necessarily the sequence \eqref{prime}
for $\O_x$, since such sequences are unique. So the two constructions we have defined are inverse to each other.

To obtain results about moduli stacks of boomerangs we will of course have to generalise the above arguments to include families over a base scheme $S$.  We postpone the details of this  to Section \ref{proof}. Once this is done we will have proved

\begin{thm}
\label{theorem1}
Let $\bE$ be a well-cut very strong exceptional collection of bundles on a del Pezzo surface $Z$, and let $C\into Z$ be an embedding of $C$ as an anti-canonical divisor. Set $\bw=\bw(\bE)$ and $\bs=\bs(\bE)$. Then the fibre of $\pi\colon \Boom^0_\bw(C)\to \Base^0_\bw(C)$ over the point $\bs\in \Base^0_\bw(C)$ is isomorphic to the moduli stack of skyscraper sheaves in $Z\setminus C$.
\end{thm}

There is also a generalisation of this result proved in exactly the same way. Fix $k\in \bN$ and consider the balanced seed  $k\bw=\{kw_i:i\in I\}\subset \bZ^2$. 
The collection $\bs=\{s_i:i\in I\}$ also defines a non-degenerate balanced $K$-lift of $k\bw$.

\begin{thm}
\label{hilb}
In the situation of Theorem \ref{theorem1}, the fibre of $\pi\colon \Boom^0_{k\bw}(C)\to \Base^0_{k\bw}(C)$ over the point $\bs\in \Base^0_{k\bw}(C)$ is isomorphic to the moduli stack of length $k$ zero-dimensional sheaves on $Z\setminus C$.
\end{thm}
 

\section{Moduli of del Pezzo pairs}
\label{mdpp}
 
In this section we consider moduli spaces of  del Pezzo surfaces $Z$ equipped with smooth anti-canonical divisors $D\subset Z$ isomorphic to a fixed elliptic curve $C$. Enhancing this data with suitable framings we prove a Torelli-type theorem and use it to identify the moduli space with an open subset of the space $\Base^{\ord}_\bw(C)$ of ordered balanced $K$-lifts, where $\bw$ is a balanced seed of del Pezzo type.

\subsection{Torelli for del Pezzo pairs}\label{sec_torelli}
Torelli theorems for del Pezzo pairs have their origins in the work of Looijenga \cite{Nar_loo} and Mérindol \cite{Mer}. We formulate and prove below the precise version needed for our purposes.
Fix a reference del Pezzo surface  $Z_0$ and let $1\leq \rho(Z_0)\leq 9$ denote the  rank of the group $\NS(Z_0)=\Pic(Z_0)=H^2(Z_0,\bZ)$.  

\begin{defn}An  $\NS$-framing of a del Pezzo surface $Z$ is an isometry $\lambda\colon \NS(Z_0)\to \NS(Z)$ such that $\lambda(K_{Z_0})=K_Z$.
\end{defn}

Note that since the intersection form on $H^2(Z_0,\bZ)$ is unimodular, the condition $\lambda(K_{Z_0})=K_Z$ is equivalent to the statement that $\lambda$ preserves degree, i.e. that the following diagram commutes:
\[\begin{tikzcd}[column sep=small]\NS(Z_0)\arrow{dr}[swap]{d}\arrow[rr,"\lambda"] &&\NS(Z)\arrow{dl}{d} \\& \bZ
\end{tikzcd}\]

The existence of an $\NS$-framing of $Z$ implies that $Z$ has the same deformation type as $Z_0$, and we assume this from now on.
The set of $\NS$-framings of $Z$
is then a torsor for the group of degree-preserving isometries of $\NS(Z_0)$. By \cite[Prop. 3.5]{bousseau2026geometric}, this group is the Weyl group $W(Z_0)$, that is, the finite group generated by the reflections with respect to the classes $D \in \NS(Z_0)$
such that $d(D)=0$ and $D^2=-2$.

Now fix also a smooth projective  curve $C$ of genus 1.

\begin{defn}
The space $\cM(Z_0, C)$ consists of triples $(Z,D, \lambda)$, where
\begin{itemize}
\item[(i)] $Z$ is a del Pezzo surface of the same deformation type as $Z_0$,
\item[(ii)] $D\subset Z$ is an anti-canonical divisor such that there exists an isomorphism $D \isom C$,
\item[(iii)]  $\lambda\colon \NS(Z_0)\to \NS(Z)$ is an $\NS$-framing of $Z$,
\end{itemize}
and where two such triples $(Z_i,D_i,\lambda_i)$ are isomorphic if there is an isomorphism $f\colon Z_1\to Z_2$ such that $f(D_1)=D_2$ and $\lambda_2=f_*\circ\lambda_1$.
\end{defn}

\begin{defn}
The  space $\widetilde{\cM}(Z_0,C)$ consists of triples $(Z,s, \lambda)$, where 
\begin{itemize}
\item[(i)] $Z$ is a del Pezzo surface of the same deformation type as $Z_0$,
\item[(ii)] $s\colon C\into Z$ is a closed embedding whose image is an anti-canonical divisor,
\item[(iii)]  $\lambda\colon \NS(Z_0)\to \NS(Z)$ is an $\NS$-framing of $Z$,
\end{itemize}
and where two such triples $(Z_i,s_i,\lambda_i)$ are isomorphic if there is an isomorphism $f\colon Z_1 \to Z_2$ such that $s_2=f\circ s_1$ and $\lambda_2=f_*\circ \lambda_1$.
\end{defn}

The data of an embedding $s: C \hookrightarrow Z$ whose image is an anti-canonical divisor is equivalent to the data of an anti-canonical divisor $D \subset Z$ and  an isomorphism $D \isom C$. 
Forgetting the isomorphism $D \isom C$ defines a map
$ \widetilde{\cM}(Z_0,C) \to \cM(Z_0,C)$
inducing an identification 
\begin{equation}\label{eq_quotient}
\cM(Z_0,C) = \widetilde{\cM}(Z_0,C)/\mathrm{Aut}(C)\,,\end{equation}
where $\varphi \in \mathrm{Aut}(C)$ acts by 
$(Z,s,\lambda) \mapsto (Z, s \circ \varphi^{-1}, \lambda)$.

The group 
$\mathrm{Aut}(C)$ fits into a short exact sequence
\[ 0 \lra \Pic^0(C) \lra \Aut(C) \lra \Aut(\Pic^0(C)) \lra 0,\]
where $\Pic^0(C)$ acts on $C$ by translation, and 
$\Aut(\Pic^0(C))$ is the finite group of automorphisms of the abelian variety $\Pic^0(C)$. In particular,
$\Aut(C)$ has dimension 1, and so 
\[ \dim_\bC \cM(Z_0, C) 
=\dim_\bC \widetilde{\cM}(Z_0,C)-1\,.\]

Triples \((Z,s,\lambda)\in \widetilde{\cM}(Z_0, C)\) admit no nontrivial automorphisms. Indeed, $Z$ is either $\bP^1 \times \bP^1$ or a blow-up of $\bP^2$, and an automorphism preserving the NS-framing fixes the class of each exceptional divisor.
Since each exceptional class contains a unique effective curve, it preserves each exceptional curve, and hence descends through their simultaneous contraction to an automorphism of either $\mathbb{P}^2$ or $\mathbb{P}^1 \times \mathbb{P}^1$. However, neither $\mathbb{P}^2$ nor $\mathbb{P}^1 \times \mathbb{P}^1$ admits a nontrivial automorphism fixing a smooth anti-canonical divisor pointwise, and so every such automorphism is trivial. We show in Prop. \ref{tor} below that $\widetilde{\cM}(Z_0,C)$ is represented by a quasi-projective variety.

By contrast, triples $(Z,D, \lambda)\in \mathcal{M}(Z_0,C)$ can have finite nontrivial groups of automorphisms: the groups of automorphisms of $\mathbb{P}^2$ or $\mathbb{P}^1 \times \mathbb{P}^1$ preserving a smooth anti-canonical divisor are finite. In fact  $\cM(Z_0,C)$ is a smooth Deligne--Mumford stack, and \eqref{eq_quotient} gives a presentation  as a quotient stack. 

\begin{defn}
An $\NS$-period is a homomorphism $\varpi\colon \NS(Z_0)\to \Pic(C)$ which preserves degree, i.e. such that the following diagram commutes:
\[\begin{tikzcd}[column sep=small]\NS(Z_0)\arrow{dr}[swap]{d}\arrow[rr,"\varpi"] &&\Pic(C)\arrow{dl}{d} \\& \bZ
\end{tikzcd}\]
\end{defn}

The set $\widetilde{\cP}(Z_0,C)$ of $\NS$-periods is a torsor for the group of homomorphisms $\NS(Z_0)\to \Pic^0(C)$, which is an abelian variety of dimension $\rho(Z_0)=\rk \NS(Z_0)$. Thus $\widetilde{\cP}(Z_0,C)$ has the structure of a  smooth projective variety of dimension $\rho(Z_0)$. 

Let $\widetilde{\Delta} \subset \widetilde{\cP}(Z_0,C)$  be the locus of $\NS$-periods $\varpi \colon \NS(Z_0)\to \Pic(C)$ for which there exists $D \in \ker(\varpi)$  such that  $D^2=-2$. Since the lattice $K_{Z_0}^\perp\subset \NS(Z_0)$ is negative-definite by the Hodge index theorem, there are only finitely many classes $D \in K_{Z_0}^\perp$ such that $D^2=-2$.
Thus $\widetilde{\Delta}$ is a divisor in $\widetilde{\cP}(Z_0,C)$, which we call the \emph{discriminant divisor}.

\begin{prop}
\label{tor}
Sending a triple $(Z,s,\lambda)$ 
to the  $\NS$-period $\varpi=s^*\circ\lambda$ defines an isomorphism
\begin{equation}
\label{fn}\widetilde{\per}\colon \widetilde{\cM}(Z_0,C)\xrightarrow{\isom} \widetilde{\cP}(Z_0,C)\setminus \widetilde{\Delta}\,.\end{equation}
In particular 
$\dim_\bC \widetilde{\cM}(Z_0,C)=\rho(Z_0)$ and 
$\dim_\bC \cM(Z_0,C)=\rho(Z_0)-1$.
\end{prop}

\begin{proof}
First note that since $\Pic(Z)=\NS(Z)$ the composition $s^*\circ\lambda$   defines a homomorphism $\varpi\colon \NS(Z_0)\to \Pic(C)$, and this is easily seen to be an $\NS$-period.
Let us simplify notation and write $\widetilde{\per}\colon \widetilde{\cM}\to \widetilde{\cP}\setminus \widetilde{\Delta}$. 
Next note that the period map indeed takes values in the complement of the discriminant divisor $\widetilde{\Delta}$. Indeed, if 
$\widetilde{\per}(Z,s,\lambda) \in \widetilde{\Delta}$, then there exists a divisor $D\in \NS(Z)$ with $D^2=-2$ and whose restriction to $C$ is trivial. By the argument in the proof of \cite[Lemma 3.3]{GHK}, this implies that $Z$ contains a $(-2)$-curve, which contradicts the del
Pezzo condition on $Z$. Although \cite[Lemma 3.3]{GHK} is stated for a Looijenga pair, the same proof applies to $(Z,C)$ since it only uses the conditions $K_Z+C=0$ and $\chi(\O_Z)=1$.

To show that the map $\widetilde{\per}$ is an isomorphism, we construct an inverse morphism by producing a universal family over $\widetilde{\cP}\setminus \widetilde{\Delta}$. To do this we follow \cite[Section 2.3]{Mer}. 
We first treat the case when $Z_0$ is a  blow-up of $\bP^2$ at $b$ points, for some $0 \leq b \leq 8$.
Fix a presentation of $Z_0$ as such a blow-up.
This determines a basis $h, e_1, \dots,e_{b}$ of $\NS(Z_0)$, where $h$ is the pullback of the class of a line in $\bP^2$, and $e_1, \dots, e_{b}$ are the classes of the exceptional curves. In particular, we have $d(h) =3$ and $d(e_i)=1$ for all $1 \leq i \leq b$, and hence we obtain an isomorphism
\[ \widetilde{\cP} \isom \Pic^3(C) \times C^{b} \,.\]
Fix a Poincar\'e line bundle $\cL$ on $C \times \Pic^3(C)$, and let $r: C \times \Pic^3(C) \rightarrow \Pic^3(C)$ denote the projection onto the second factor.
Then $r_* \cL$ is a rank 3 bundle on $\Pic^3(C)$. Let $\cH$ be the rank 3 vector bundle on $\widetilde{\cP}$ obtained as the pullback of  $r_* \cL$ by the projection $\widetilde{\cP} \rightarrow \Pic^3(C)$. The projectivization $\bP(\cH^\vee)$ is a bundle of projective planes over $\widetilde{\cP}$. We have a natural embedding $C \times \widetilde{\cP} \hookrightarrow \bP(\cH^\vee)$. Finally, the factor $C^{b}$ in $\widetilde{\cP}$ naturally defines $b$ tautological sections
$(s_1, \dots, s_{b})$ of $\bP(\cH^\vee) \rightarrow \widetilde{\cP}$ with image in $C \times \widetilde{\cP}$. Over 
$\widetilde{\cP} \setminus \widetilde{\Delta}$ these sections are pairwise disjoint. 
Indeed, for any $1 \leq i \neq j \leq b$, the class $D=e_i-e_j$ satisfies $D^2=-2$. Hence  $\varpi \in \widetilde{\cP} \setminus \widetilde{\Delta}$ implies $\varpi(D) \neq 0$, that is $s_i(\varpi)-s_j(\varpi)= \varpi(e_i)-\varpi(e_j) \neq 0$.

Let $\widetilde{\cZ}$ be the blow-up of $\bP(\cH^\vee)|_{\widetilde{\cP} \setminus \widetilde{\Delta}}$ along the images of $s_1, \dots, s_{b}$. Then 
\[ \widetilde{\cZ} \longrightarrow \widetilde{\cP}\setminus \widetilde{\Delta}\]
is a family of surfaces with smooth anti-canonical curves canonically identified with $C$. For every $\varpi \in \widetilde{\cP} \setminus \widetilde{\Delta}$, the fibre $Z_\varpi$ over $\varpi$ is a blow-up of $\bP^2 \isom \bP(\cH^\vee)|_{\varpi}$ at $b$ distinct points. Moreover, \(Z_\varpi\) contains no \((-2)\)-curves. Indeed, suppose that \(D \subset Z_\varpi\) were a \((-2)\)-curve. A defining section of \(\O_Z(D)\) trivializes this line bundle on the complement of \(D\). Since $D$ does not intersect $C$, the canonical section of $\cO_Z(D)$ is nowhere vanishing on $C$. 
Thus the restriction
$s^* \O_Z(D)$
is trivial, and hence $D \in \ker(\varpi)$. This contradicts the assumption that $\varpi \notin \widetilde{\Delta}$. Since the anti-canonical class of $Z_\varpi$ is represented by the strict transform of $C$, an irreducible curve with self-intersection $9-b>0$, it is nef and big, and the absence of $(-2)$-curves then implies that it is ample. Thus all fibres $Z_\varpi$ of $\widetilde{\cZ} \to \widetilde{\cP}\setminus \widetilde{\Delta}$ are del Pezzo surfaces.
Furthermore, the presentation of these del Pezzo surfaces as blow-ups of $\bP^2$ induces natural isometries between their N\'eron-Severi groups and $\NS(Z_0)$. By construction, the period of the fibre over any $\varpi \in \widetilde{\cP} \setminus \widetilde{\Delta}$ is exactly $\varpi$.

Finally, when $Z_0\isom \bP^1 \times \bP^1$, fixing an isomorphism determines a basis $e_1$, $e_2$ of $\NS(Z_0)$, where $e_1$, $e_2$ are the classes of 
the first and second $\bP^1$-factors. Hence  we obtain an isomorphism 
\[\widetilde{\cP} \isom \Pic^2(C) \times \Pic^2(C)\,.\]
Fix a Poincar\'e line bundle $\cL$ on $C \times \Pic^2(C)$, and let $r: C \times \Pic^2(C) \rightarrow \Pic^2(C)$ denote the projection on the second factor.
Then $r_* \cL$ is a rank 2 vector bundle on $\Pic^2(C)$. Let $\cH_1$ and $\cH_2$ be the 
rank 2 vector bundles on $\widetilde{\cP}$ obtained by pullback of $r_* \cL$ by the two projections $\widetilde{\cP} \rightarrow \Pic^2(C)$. 
The two relative complete linear systems define a morphism
\[
C\times\widetilde{\cP}\longrightarrow
\mathbb P(\cH_1^\vee)\times_{\widetilde \cP}\mathbb P(\cH_2^\vee)\,.
\]
For each $\varpi\in\widetilde \cP$, this is the product of the two degree-two maps $C\to\mathbb P^1$ associated to the line bundles $\varpi(e_1)$ and $\varpi(e_2)$. This product is a closed embedding precisely when the two line bundles are non-isomorphic. Indeed, two distinct points $x,y\in C$ have the same image under the map associated to a degree-two line bundle $L$ precisely when $L\isom \mathcal O_C(x+y)$, and the differential vanishes at $x$ precisely when $L\isom \mathcal O_C(2x)$. Since $(e_1-e_2)^2=-2$, 
the required condition holds on $\widetilde \cP\setminus\widetilde\Delta$. The image is then a smooth divisor of bidegree $(2,2)$, hence anti-canonical, and the natural NS-framing gives the required universal family over $\widetilde{\cP} \setminus \widetilde{\Delta}$, whose period map is the identity.

It remains to show that an arbitrary triple $(Z,s,\lambda)$ with $\NS$-period $\varpi$ is isomorphic to the fibre of the family constructed above over the point $\varpi$. Note that such an isomorphism is necessarily unique, since triples have no non-trivial automorphisms. Consider first the case when $Z_0$ is a blow-up of $\bP^2$. Each of the classes $\lambda(e_i)\in \NS(Z)$ has self-intersection $-1$ and degree $1$, and is therefore the class of a unique irreducible curve $D_i\subset Z$, which is an exceptional curve. Since $\lambda(e_i)\cdot\lambda(e_j)=0$ for $i\neq j$, these curves are pairwise disjoint. Contracting them gives a morphism $\beta\colon Z\to \bar{Z}$ to a del Pezzo surface of degree 9, so that $\bar{Z}\isom \bP^2$, and the class $\lambda(h)$ is the pullback of the class of a line. The composite $\beta\circ s$ is then an embedding of $C$ as a cubic curve in $\bP^2$ such that the pullback of the hyperplane bundle is $\varpi(h)$, and each curve $D_i$ is contracted to the image of the unique point $x_i\in C$ satisfying $\O_C(x_i)\isom \varpi(e_i)$. Since the embedding $\beta\circ s$ is necessarily given by the complete linear system of the line bundle $\varpi(h)$, this identifies $(Z,s,\lambda)$ with the fibre of our family over the point $\varpi$. The case $Z_0=\bP^1\times \bP^1$ is similar: the classes $\lambda(e_1)$ and $\lambda(e_2)$ define the two projections $Z\to \bP^1$, and composing with $s$ gives the maps $C\to \bP^1$ defined by the complete linear systems of the line bundles $\varpi(e_1)$ and $\varpi(e_2)$. Finally, the same arguments apply to families of triples over an arbitrary base scheme, because exceptional curves on del Pezzo surfaces deform uniquely in families, and can be contracted in families. Thus the family constructed above is a universal family, and this completes the proof.
\end{proof}

\subsection{Lift of Torelli}
\label{sec_lift_torelli}

We now define a lift of the period isomorphism of Prop. \ref{tor} which essentially takes the product with $\Pic^0(C)$. This is more directly related to moduli spaces of boomerangs.

\begin{definition}
Given a del Pezzo surface $Z$, a \emph{restriction functor} is a functor $\Psi\colon \D(Z)\to \D(C)$ of the form  
$\Psi= \Phi\circ \bbL s^*$, where $\Phi\in \Aut^0 \D(C)=\Aut(C)\ltimes \Pic^0(C)$, and $s\colon C\into Z$ is  an embedding as an anti-canonical divisor.
\end{definition}

To give a restriction functor $\Psi\colon \D(Z)\to \D(C)$ is the  same  as to give an embedding $s\colon C\into Z$ whose image is an anti-canonical divisor, together with the element $\Psi(\O_Z)\in \Pic^0(C)$. Thus there
is a free action of $\Pic^0(C)$ on the set of restriction functors and the quotient is the set of  embeddings $s\colon C\into Z$ whose images are anti-canonical divisors.

\begin{defn}
The space $\widehat{\cM}(Z_0,C)$ consists of triples $(Z,\Psi,\lambda)$, where
\begin{itemize}
\item[(i)] $Z$ is a del Pezzo surface of the same deformation type as $Z_0$,
\item[(ii)] $\Psi\colon \D(Z)\to \D(C)$ is a restriction functor,
\item[(iii)]  $\lambda\colon \NS(Z_0)\to \NS(Z)$ is an $\NS$-framing of $Z$,
\end{itemize}
and where two such triples $(Z_i,\Psi_i,\lambda_i)$ are isomorphic if there is an isomorphism $f\colon Z_1 \isom Z_2$ such that $\Psi_1\isom \Psi_2\circ f_*$ and $\lambda_2=f_*\circ \lambda_1$.
\end{defn}

The free action of $\Pic^0(C)$ on the set of restriction functors induces a free action of $\Pic^0(C)$ on $\widehat{\cM}(Z_0,C)$. Moreover, the inclusion 
\[\widetilde{\cM}(Z_0,C) \hookrightarrow  \widehat{\cM}(Z_0,C), \qquad
    (Z,s, \lambda) \mapsto (Z, \bbL s^*, \lambda)\]
    defines a section of this action, and so a natural isomorphism 
\begin{equation}
\label{eq_MK}
\widetilde{\cM}(Z_0,C)\times\Pic^0(C)\isom \widehat {\cM}(Z_0,C)\,.\end{equation}
In particular, 
$\dim_\bC \widehat{\cM}(Z_0,C)=\rho(Z_0)+1$.

There is a class $\delta_{Z_0}\in K(Z_0)$ such that $\delta_{Z_0}=[\O_x]$ for all $x\in Z_0$, and we introduce the quotient \[K_{>0}(Z_0):=  K(Z_0)/\bZ \delta_{Z_0}.\]
The rank and first Chern class then descend to an isomorphism
\begin{equation}
\label{claude}(r,c_1)\colon K_{>0}(Z_0)\lra \bZ\oplus \NS(Z_0).\end{equation}

\begin{defn}
A \emph{$K$-period} is a homomorphism $\rho\colon K_{>0}(Z_0)\to K(C)$ which preserves rank and degree, i.e. such that the following diagram commutes:
\[\begin{tikzcd}K_{>0}(Z_0)\arrow{dr}[swap]{(r,d)}\arrow[rr,"\rho"] &&K(C)\arrow{dl}{(r,d)} \\& \bZ^2
\end{tikzcd}\]
\end{defn}

The set $\widehat{\cP}(Z_0,C)$ of $K$-periods is 
 a torsor for the group of homomorphisms \[K_{>0}(Z_0)\to \ch^{-1}(0) \isom \Pic^0(C) \subset K(C)\] which is an abelian variety of dimension $\rk K(Z_0)-1= \rho(Z_0)+1$. In particular, $\widehat{\cP}(Z_0,C)$ is a smooth projective variety of dimension 
$\rho(Z_0)+1$.  

There is a free action of $\Pic^0(C)$ on $\widehat{\cP}(Z_0,C)$ by tensor product. The decomposition \eqref{claude} leads to a section of this action, consisting of maps $\rho$ satisfying $\rho([\O_{Z_0}])=[\O_C]$, and so a natural isomorphism 
\begin{equation}
\label{eq_PK}
\widehat{\cP}(Z_0,C)\isom \widetilde{\cP}(Z_0,C)\times\Pic^0(C) \,.\end{equation}
The discriminant locus $\widehat{\Delta} \subset \widehat{\cP}(Z_0,C)$ consists of $K$-periods $\rho\colon K_{>0}(Z_0)\to K(C)$  for which there exists $x \in \ker(\rho)$  such that $r(x)=d(x)=0$ and $\chi(x,x)=2$. It is invariant under the action of $\Pic^0(C)$ and corresponds to $\widetilde{\Delta}\times \Pic^0(C)$ under the above identification.

A triple $(Z,\Psi,\lambda)$ in $\widehat{\cM}(Z_0,C)$ has an associated $K$-period $\rho:= \Psi_K \circ \lambda_{K_{>0}}$, where:
\begin{itemize}
    \item[(i)] the isomorphism $\lambda_{K_{>0}}: K_{>0}(Z_0) \rightarrow K_{>0}(Z)$ is defined by the diagram
    \[\begin{tikzcd} K_{>0}(Z_0)\ar[rr,"\lambda_{K_{>0}}"]\ar[d,"{(r,c_1)}"'] && K_{>0}(Z)\ar[d,"{(r,c_1)}"]\\\bZ\oplus \NS(Z_0)\ar[rr,"{(\id,\lambda)}"] &&\bZ\oplus \NS(Z).\end{tikzcd}\] 
    \item[(ii)] $\Psi_K: K_{>0}(Z)\to  K(C)$ is  induced by the restriction functor $\Psi: D(Z) \rightarrow D(C)$. 
\end{itemize} 

Note that the map $\Psi_K$ is well-defined since, for every  embedding $s: C \hookrightarrow Z$ whose image is an anti-canonical divisor, we have $s^* (\delta_Z)=0\in K(C)$. 
\begin{prop}
\label{prop_period}
Sending a triple $(Z,\Psi,\lambda)$
in $\widehat{\cM}(Z_0,C)$
to its $K$-period defines an isomorphism
\[\widehat{\per}\colon \widehat{\cM}(Z_0,C)\xrightarrow{\isom} \widehat{\cP}(Z_0,C)\setminus \widehat{\Delta} \,.\]
\end{prop}

\begin{proof}
This follows immediately from Prop. \ref{tor} and the identifications \eqref{eq_MK}-\eqref{eq_PK} by multiplication with $\Pic^0(C)$.
\end{proof}

\subsection{From periods to $K$-lifts}
\label{sec_periods_K_lifts}
Let $C$ be a smooth projective curve of genus $1$. Fix a balanced seed of del Pezzo type $\bw=\{w_i:i\in I\}\subset \bZ^2$, and write $w_i=\ell_i\cdot v_i$ in the usual way. Recall the subgroup $K_\bv\subset \bZ^I$ 
and the symmetric bilinear form $[-,-]_\bv$  on $K_\bv$ from Section \ref{sec_symmetric_form}. 

Let $\Base^{\ord}_\bw(C)$ be the space of ordered balanced $K$-lifts of $\bw$, and
\[\Base^{\ord,0}_\bw(C) \subset \Base^{\ord}_\bw(C)\]
the subspace of non-degenerate $K$-lifts, as in Section \ref{sec_factor}.  
Let $\Delta_\bw \subset \Base^{\ord}_\bw(C)$ be the locus of ordered balanced $K$-lifts $\{s_i:i\in I\}$ of $\bw$ for which there exists $x=\sum_{i}a_i e_i \in K_\bv$ with $\sum_{i}a_i s_i=0$ in $K(C)$ and 
$[x,x]_\bv=2$. The set of \emph{generic} ordered $K$-lifts of $\bw$ is defined as the complement
\[ \Base_\bw^{\ord,*}(C):= \Base^{\ord}_\bw(C) \setminus \Delta_\bw\,.\]
Note that the subset $\Delta_\bw$ is preserved by the action of the group $G_\bw$, since the form $[-,-]_\bv$ does not depend on the choice of cyclic ordering. We say that a balanced $K$-lift of $\bw$ is generic if the corresponding ordered balanced $K$-lifts are generic, and we denote by
\[\Base^*_\bw(C)=\Base^{\ord,*}_\bw(C)/G_\bw\subset \Base_\bw(C)\]
the subset of generic balanced $K$-lifts.

\begin{lemma}
\label{lem_generic_nondeg}
Generic $K$-lifts of $\bw$ are non-degenerate, that is $\Base_\bw^{\ord,*}(C) \subset \Base^{\ord,0}_\bw(C)$, and hence also $\Base_\bw^*(C) \subset \Base^0_\bw(C)$.
\end{lemma}

\begin{proof}
If $\bs=\{s_i:i\in I\}$ is degenerate, then, by definition, there exist $i\neq j$ such that $s_i=s_j$. Then $x=e_i-e_j$ is an element of $K_\bv$ with $s_i-s_j=0$, and since $v_i=v_j$ we have $[x,x]_\bv=2$ by \eqref{eq_bilinear}. Hence  $s \in \Delta_\bw$ is not generic.
\end{proof}

Up to acting on $\bw$ with $\GL_2(\bZ)$, which does not change $\Base_\bw(C)$, or its quotient by the group $\Aut^0\D(C)$, by Prop. \ref{lem_GL2}, there exists by Corollary \ref{cor_del_pezzo_type} a del Pezzo surface $Z_0$ and a well-cut very strong exceptional collection 
$\bE_0=(E_{1,0}, \dots, E_{n,0})$ such that $\bw=\bw(\bE_0)$, and in particular $I=\{1,\dots,n\}$.
Let $\bF_0=(F^n_0, \dots, F^1_0)$ be the exceptional collection dual to $\bE_0$.
Define 
\begin{equation}\label{chat}\iota_{\bE_0}: \widehat{\cP}(Z_0, C) \to \Base^{\ord}_\bw(C)\end{equation}
by sending a $K$-period $\rho: K_{>0}(Z_0) \rightarrow K(C)$
to $\iota_{\bE_0}(\rho):=\{\rho([F^i_0]):i\in I\}\subset K(C)$. Note that
$\iota_{\bE_0}(\rho)$ is indeed an ordered balanced $K$-lift since $\sum_i \ell_i \rho([F^i_0])=\rho(\sum_{i} \ell_i[F^i_0])=\rho(\delta_{Z_0})=0$, as in the proof of
Lemma \ref{isnice}.

\begin{prop}
\label{prop_iota}
    The map \eqref{chat} is an isomorphism.
Moreover, we have 
$\iota_{\bE_0}(\widehat{\Delta}) = \Delta_\bw$. 
In particular, $\Delta_\bw\subset \Base^{\ord}_\bw(C)$ is a divisor, and 
$\Base_\bw^{\ord,*}(C)\subset \Base^{\ord}_\bw(C)$ is a dense open subset.
\end{prop}

\begin{proof}
The inverse map $\iota_{\bE_0}^{-1}$ sends an ordered balanced $K$-lift $\{s_i:i\in I\}$ to  $\rho$ defined by $\rho([F^i_0])=s_i$ for all $i\in I$. The balancing condition $\sum_{i} \ell_i s_i=0$ guarantees that $\rho(\delta_{Z_0})=0$, so that $\rho$ is indeed a $K$-period $K_{>0}(Z_0) \rightarrow K(C)$. This proves that $\iota_{\bE_0}$ is an isomorphism.

The equality $ \iota_{\bE_0}(\widehat{\Delta}) = \Delta_\bw$ is a consequence of \cite[Lemma 5.4]{bousseau2026geometric}, which shows that under the isomorphism 
$\theta\colon \bZ^I  \to K(Z_0)$ defined by 
 $\theta(e_i)=  [F^i_0]$, 
the bilinear form $(-,-)_\bv$ defined in \eqref{eq_bilinear} (taken with respect to the ordering $I=\{1,\ldots,n\}$, which is a cyclic ordering by Prop. \ref{inc_phase}) is identified with the Euler form $\chi(-,-)$ on $K(Z_0)$.
\end{proof}

The group $\Aut^0 \D(C)=\Aut(C)\ltimes \Pic^0(C)$ naturally acts on $K(C)$ and so on $\Base_\bw^{\ord,*}(C)$.

\begin{cor} \label{cor_isom_base_star}
\begin{itemize}
\item[(i)]
The composition $\widehat{p}_{\bE_0}:=\iota_{\bE_0} \circ \widehat{\mathrm{per}}$ is an isomorphism 
\[ \widehat{p}_{\bE_0} : 
\widehat{\cM}(Z_0,C) \xrightarrow{\isom} \Base_\bw^{\ord,*}(C) \,.\]
\item[(ii)]
Quotienting by $\Aut^0 \D(C)=\Aut(C)\ltimes \Pic^0(C)$ 
induces an isomorphism 
\[ p_{\bE_0}: \cM(Z_0, C) \xrightarrow{\isom} \Base_\bw^{\ord,*}(C)/\Aut^0 \D(C) \,.\]
\end{itemize}
\end{cor}

\begin{proof}
Part (i) holds since $\widehat{\mathrm{per}}$ and $\iota_{\bE_0}$ are isomorphisms by Prop. \ref{prop_period} and   Prop. \ref{prop_iota} respectively.
Part (ii) follows since   $\widetilde{\cM}(Z_0,C) = \widehat{\cM}(Z_0,C)/\Pic^0(C)$ by \eqref{eq_MK}, and  $\cM(Z_0,C) = \widetilde{\cM}(Z_0,C)/\Aut(C)$ by \eqref{eq_quotient}.
\end{proof}

Theorem \ref{thm_open_intro} follows from part (ii). Indeed, the group $G_\bw$ acts freely on $\Base^{\ord,*}_\bw(C)$, and this action commutes with that of $\Aut^0\D(C)$, so the quotient map
\[\Base^{\ord,*}_\bw(C)/\Aut^0\D(C)\lra \Base^*_\bw(C)/\Aut^0\D(C)\]
is a $G_\bw$-torsor, where the quotients are taken in the sense of stacks, and $\Base^*_\bw(C)$ is a dense open subset of $\Base_\bw(C)$ by Prop. \ref{prop_iota}.


\section{Proof of the main result}
\label{proof}
In this section we prove our main result, Theorem \ref{b}. Given a balanced seed $\bw$ of del Pezzo type it identifies the moduli space $\Boom_\bw(C)$ with a universal family  of skyscraper sheaves in the complements $Z\setminus C$. The main task in this section is to construct a family-friendly version of the material from Section \ref{sec:bdp}. 
 
\subsection{Relative exceptional collections}

We introduce the relative counterparts of the standard notions in the theory of exceptional collections following \cite[Section 3.3]{BMMNPS}. 
Throughout we consider a scheme  $S$  of finite type and a smooth proper morphism $\pi: X \rightarrow S$. By a point $s\in S$ we mean a $\bC$-valued point $i_s\colon \Spec(\bC)\to S$, and we denote by $X_s:=X\times_S \Spec(\bC)$ the corresponding fibre of $\pi$. 

We set $\D(X):=\D^b\Coh(X)$, and given perfect objects $E_1,E_2\in \D(X)$ we introduce the notation
\[\bbR\lHom_{\O_S}(E_1,E_2):=\bbR\pi_*\, \bbR\lHom_{\O_X}(E_1,E_2).\]
Given a perfect object $E\in \D(X)$ we set $E_s:=\bbL i_s^*(E)\in \D(X_s)$. 

\begin{defn}\begin{itemize}
\item[(i)]A \emph{$\pi$-relative exceptional object} $E$ is a perfect object in $\D(X)$ such that the canonical map $
\O_S \rightarrow \bbR \lHom_{\O_S}(E,E)$ is an isomorphism.

\item[(ii)]A \emph{$\pi$-relative exceptional collection} is a sequence $(E_1, \dots, E_n)$ of $\pi$-relative exceptional objects such that  $\bbR \lHom_{\O_S}(E_j,E_i)=0$ for $1\leq i<j\leq n$.
\end{itemize}
\end{defn}
These conditions can be checked on $\bC$-valued points $s\in S$. Namely, a perfect object $E\in \D(X)$ is $\pi$-exceptional precisely if for each point $s\in S$ the object $E_s\in \D(X_s)$ is exceptional, and   a sequence of perfect objects $(E_1,\dots,E_n)$ in $\D(X)$ is a   $\pi$-relative exceptional collection precisely if for each point $s\in S$  the restriction $(E_{1,s}, \dots, E_{n,s})$ is an exceptional collection in $\D(X_s)$.

If $E\in \D(X)$ is $\pi$-exceptional  the functor \[\bbL\pi^*(-)\Ltensor E\colon \Perf(S) \rightarrow \Perf(X)\]
 is fully faithful. A $\pi$-relative exceptional collection $(E_1, \dots, E_n)$ gives rise to a semi-orthogonal decomposition of the perfect derived category $\Perf(X)\subset \D(X)$ of the form
\[ \Perf(X)=\left\langle\cD,
\bbL \pi^* \Perf(S) \Ltensor E_1 , \dots, \bbL \pi^* \Perf(S) \Ltensor E_n \right\rangle \,.\] 
The collection $(E_1, \dots, E_n)$ is called \emph{full} if $\cD=0$. Note that this is equivalent to the restricted collection $(E_{1,s}, \dots, E_{n,s})$ being full for all $s\in S$. Indeed, by \cite[Prop. 5.1]{kuzn2011}, for every $s\in S$, base change gives a semi-orthogonal decomposition
\[ D(X_s)=
\langle\mathcal D_s,E_{1,s},\ldots,E_{n,s}\rangle \,,\]
where $\mathcal D_s$ is the triangulated subcategory generated by the restrictions of objects of $\mathcal D$. Thus $\mathcal D_s=0$ precisely when the restricted exceptional collection is full. On the other hand, it follows from Nakayama's lemma that $\mathcal D=0$ if and only if $\mathcal D_s=0$ for every $s \in S$. 

The usual mutation operations exist in the relative setting and commute with restriction to fibres. It follows that any full  $\pi$-relative exceptional collection $(E_1,\dots,E_n)$ has a dual $\pi$-relative collection $(F^n,\dots, F^1)$ such that
\[\bbR \lHom_{\O_S}(E_i,F^j)=\begin{cases} \O_S &\text{if $i=j$}.\\
0&\text{ otherwise.}\end{cases}\]

We say that a full $\pi$-relative exceptional collection $(E_1, \dots, E_n)$  is \emph{very strong} if for each point $s\in S$ the restricted collection $(E_{1,s}, \dots, E_{n,s})$ is very strong. By the proper base change theorem, this is equivalent to the condition that for all $1 \leq i,j \leq n$ and $k \geq 0$, the object
\[\bbR \lHom_{\O_S}(E_i,E_j \otimes \omega^{-k}_{X/S}) \]
is concentrated in degree 0 and locally-free. %

\subsection{Exceptional collections on the universal family}

We now explain how to construct relative exceptional collections on universal families of $\NS$-framed del Pezzo surfaces. 

As reviewed in \cite[Section 3.1, Eq. (14)]{bousseau2026geometric}, for any del Pezzo surface $Z$ there is an isomorphism
\[v\colon K(Z)\lRa{\isom} \bZ  \oplus \NS(Z) \oplus \bZ ,\]
\[v([E])=(r(E), c_1(E), \chi(E)-r(E))=\left(r(E), c_1(E), \mathrm{ch}_2(E)+\half d(E) \right) .\]
Given  a reference del Pezzo surface $Z_0$ and an $\NS$-framing $\lambda: \NS(Z_0) \to \NS(Z)$ we can define an isomorphism $\lambda_K\colon K(Z_0)\to K(Z)$ via the diagram
\[\begin{tikzcd} K(Z_0)\ar[rr,"\lambda_K"]\ar[d,"v"'] && K(Z)\ar[d,"v"]\\
\bZ\oplus \NS(Z_0)\oplus \bZ\ar[rr,"{(\id,\lambda,\id)}"] &&\bZ\oplus \NS(Z)\oplus \bZ.\end{tikzcd}\]
Note  that $\lambda_K(\delta_{Z_0})=\delta_Z$ and that the induced map  $\lambda_{K_{>0}}\colon K_{>0}(Z_0) \rightarrow K_{>0}(Z)$ coincides with the one introduced in Section \ref{sec_lift_torelli}.
There is clearly  a commutative diagram
\[\begin{tikzcd}K(Z_0)\arrow{dr}[swap]{(r,d)}\arrow[rr,"\lambda_K"] &&K(Z)\arrow{dl}{(r,d)} \\& \bZ^2
\end{tikzcd}\]
Moreover it follows from \cite[Lemma 3.1]{bousseau2026geometric} that $\lambda_K$ is an isometry with respect to the Euler forms. 

Let us now fix a del Pezzo surface $Z_0$ and a smooth projective curve $C$ of genus 1.
We denote by
\[ \pi_K: \widehat{\cZ} \longrightarrow \widehat{\cM}(Z_0,C) \]
the universal family of del Pezzo surfaces. By this we mean the pullback of the universal family $\widetilde{\cZ}\to \widetilde{\cM}(Z_0,C)$ constructed in the proof of Prop. \ref{tor} via the projection $\widehat{\cM}(Z_0,C)\to \widetilde{\cM}(Z_0,C)$ induced by the isomorphism \eqref{eq_MK}. It contains a universal anti-canonical divisor, which is the image of a closed embedding $\widehat{s}\colon \widehat{\cC}\into \widehat{\cZ}$ over $\widehat{\cM}(Z_0,C)$, where $\widehat{\cC}=C\times \widehat{\cM}(Z_0,C)$. Let $\cQ$ denote the pullback to $\widehat{\cC}$ of a Poincar{\'e} line bundle on $C\times \Pic^0(C)$ via the map induced by the other projection $\widehat{\cM}(Z_0,C)\to \Pic^0(C)$. The \emph{universal restriction functor} is then
\[\widehat{\Psi}=\cQ\tensor\bbL \widehat{s}^{\,*}(-)\colon \D(\widehat{\cZ})\to \D(\widehat{\cC}).\]
By construction, it restricts to the functor $\Psi$ on the fibres over a point $(Z,\Psi,\lambda)\in \widehat{\cM}(Z_0,C)$.

\begin{prop} \label{prop_relative_ex}
Let $\bE_0=(E_{1,0}, \dots, E_{n,0})$ be a well-cut very strong exceptional collection of bundles on $Z_0$. Then there exists 
a well-cut very strong $\pi_K$-relative exceptional collection of bundles $\bE=(E_1, \dots, E_n)$ such that $\lambda_K([E_{i,0}])=[E_{i,x}]$ for every point $x=(Z, \Psi, \lambda) \in \widehat{\cM}(Z_0,C)$ and all $1\leq i \leq n$.
\end{prop}

\begin{proof}
Suppose first that $Z_0$ is not isomorphic to $\bP^1 \times \bP^1$.
By the construction in the proof of Prop. \ref{tor}, the universal family $\pi_K: \widehat{\cZ} \rightarrow \widehat{\cM}(Z_0, C)$ is obtained by blowing up distinct sections $s_1, \dots, s_b$ of a 
$\bP^2$-bundle $\pi_P: \bP(V) \rightarrow \widehat{\cM}(Z_0, C)$, where $V$ denotes the pullback of the bundle $\cH^\vee$. Let $D_1, \dots, D_b \subset \widehat{\cZ}$ be the corresponding exceptional divisors.  
Pulling back the standard Beilinson $\pi_P$-relative full exceptional collection $\O_{\bP(V)}, \O_{\bP(V)}(1), \O_{\bP(V)}(2)$ and adding the objects $\O_{D_1}(-1), \dots, \O_{D_b}(-1)$ on the left, gives, 
 by Orlov's blow-up formula \cite[Theorem 4.3]{Orlov}, 
a $\pi_K$-relative full exceptional collection $\bG=(G_1, \dots, G_n)$.

Choose an embedding $s_0:C \hookrightarrow Z_0$ as an anti-canonical divisor, and 
let $x_0=(Z_0, \Psi_0, \mathrm{id}) \in \widehat{\cM}(Z_0,C)$, where the restriction functor is $\Psi_0=\bbL s_0^*$, and the $\NS$-framing is the 
 identity map
$\mathrm{id}: \NS(Z_0)\rightarrow \NS(Z_0)$. 
Then the restriction $\bG_{x_0}$
is a full exceptional collection of sheaves on $Z_0$. By \cite[Theorem 7.7]{KO}, any two full exceptional collections of sheaves on $Z_0$ are related by a sequence of mutations. Hence  there is a sequence of mutations $\mathbf{m}$ such that $\mathbf{m}(\bG_{x_0})=\bE_0$. 
Applying the same sequence of mutations relatively to $\pi_K$, we obtain a $\pi_K$-relative full exceptional collection $\bE=(E_{1}, \dots, E_{n}):=\mathbf{m}(\bG)$, with $\bE_{x_0}=\bE_0$.

Since the universal $\NS$-framing on $\pi_K: \widehat{\cZ} \rightarrow \widehat{\cM}(Z_0,C)$ is induced by the blow-up description, we have $\lambda_K([G_{i,x_0}])=[G_{i,x}]$, for all $x=(Z, \Psi, \lambda) \in \widehat{\cM}(Z_0,C)$ and $1 \leq i \leq n$. Moreover, the action of mutations on Grothendieck groups is entirely determined by the Euler form. As $\lambda_K$ is an isometry with respect to the Euler forms, it follows that $\lambda_K([E_{i,x_0}])=[E_{i,x}]$ for all $x$
and all $1 \leq i \leq n$. 

Thus it remains to show that $\bE$ is a $\pi_K$-relative very strong exceptional collection of bundles. For every $x \in \widehat{\cM}(Z_0,C)$ and $1 \leq i\leq n$, the object $E_{i,x}$ is exceptional in $D(Z_x)$, where $Z_x =\pi_K^{-1}(x)$. By Prop. \ref{pop}, $E_{i,x}$ is a shift of a sheaf. By upper semi-continuity of coherent cohomology, this shift is a locally constant function of $x$. 
Since $\widehat{\cM}(Z_0,C)$ is connected by \eqref{eq_MK} and Prop. \ref{tor}, and this shift is zero at $x=x_0$, it is zero for any $x$. Thus $\bE_x$ is a full exceptional collection of sheaves for every $x$. Since $\lambda_K$ preserves rank and degree, the sheaves $E_{i,x}$ have positive rank, and are therefore bundles by Prop. \ref{pop}, and moreover $\mu(E_{i,0})=\mu(E_{i,x})$ for all $i$ and all $x$. Since $\bE_0$ is well-cut very strong, Prop. \ref{prop_very_strong}\,(ii) gives
\[ \mu(E_{1,0}) \leq \dots \leq \mu(E_{n,0}) < \mu(E_{1,0})+K_{Z_0}^2 \,.\] Thus the same inequality holds on every fibre
and so $\bE_x$ is well-cut very strong by the converse direction of Prop. \ref{prop_very_strong}\,(ii).

When $Z_0=\bP^1\times\bP^1$, the universal family constructed in the proof of Prop. \ref{tor} is the fibre product of two projective bundles $\bP(\cH_1^\vee)$ and $\bP(\cH_2^\vee)$. Denote by $\cO(1,0)$ and $\cO(0,1)$ the pullbacks of the relative tautological line bundles on these two projective bundles. Then, we obtain a full relative exceptional collection
\[ \bG=(\cO, \cO(1,0), \cO(0,1), \cO(1,1))\,. \]
Its restriction to each fibre is the standard full exceptional collection on $\bP^1\times\bP^1$. The same argument as above, applying \cite[Theorem 7.7]{KO} to obtain a suitable sequence of relative mutations, then gives the required well-cut very strong collection $\bE$.
\end{proof}

In the situation of Prop. \ref{prop_relative_ex} let $\bw=\bw(\bE_0)$ be the balanced seed associated to the exceptional collection $\bE_0$, and consider the isomorphism
\[\widehat{p}_{\bE_0}: \widehat{\cM}(Z_0,C) \to
 \Base_\bw^{\ord,*}(C) \,,\]
 of Cor. \ref{cor_isom_base_star}. Also let $\bF=(F^n,\ldots,F^1)$ be the dual $\pi_K$-relative exceptional collection to $\bE$.

\begin{lemma}\label{lem_p_E}
For every point  $x=(Z, \Psi, \lambda) \in \widehat{\cM}(Z_0,C)$, we have 
\[\widehat{p}_{\bE_0}(x)=(\Psi([F_{x}^i]))_{1 \leq i \leq n} \,.\]
\end{lemma}

\begin{proof}
It follows from the definition of $\widehat{\per}$ in Section \ref{sec_lift_torelli} and of $\iota_{\bE_0}$ in Section \ref{sec_periods_K_lifts} that $\widehat{p}_{\bE_0}:=\iota_{\bE_0} \circ \widehat{\per}$ satisfies
\[ \widehat{p}_{\bE_0}(x) = (\Psi(\lambda_K([F^i_{0}])))_{1 \leq i \leq n} \,,\]
for every $x=(Z, \Psi, \lambda) \in \widehat{\cM}(Z_0,C)$. Thus it remains to show that $[E_{i,x}]=\lambda_K([E_{i,0}])$
for all $1 \leq i \leq n$ implies $[F^i_x]=\lambda_K([F^i_0])$
for all $1 \leq i \leq n$.
By duality between $\bE_0$ and $\bF_0$, we have 
\[ [E_{i,0}]=\sum_{j=1}^n \chi(E_{j,0}, E_{i,0})[F^j_0] \,.\]
Applying $\lambda_K$ to both sides and using that $\lambda_K$ is an isometry with respect to the Euler form, we obtain 
\[ [E_{i,x}] = \sum_{j=1}^n \chi(E_{j,x}, E_{i,x}) \lambda_K([F_0^j]) \,.\]
On the other hand, by duality between $\bE$ and $\bF$, we also have \[ [E_{i,x}] = \sum_{j=1}^n \chi(E_{j,x}, E_{i,x}) [F_x^j] \,.\]
Since both $(\lambda_K([F_0^i]))_{1 \leq i \leq n}$ and $([F_x^i])_{1 \leq i \leq n}$ are solutions to the same invertible triangular linear system of equations, we obtain that $[F^i_x]=\lambda_K([F^i_0])$
for all $1 \leq i \leq n$, and this concludes the proof.
\end{proof}

\subsection{Main result}

Let $C$ be a smooth projective  curve of genus 1, and let $\bw=\{w_i : i\in I\} \subset \bZ^2$ 
be a balanced seed of del Pezzo type.
Let $\Base_\bw^*(C) \subset \Base_\bw^0(C)$ be the dense open subset parameterising generic $K$-lifts introduced in Section \ref{sec_periods_K_lifts}, and let $\Boom^*_\bw(C)\subset \Boom^0_\bw(C)$ be its preimage under the map \eqref{pi}. Fix a del Pezzo surface $Z_0$ whose deformation class corresponds to the mutation class of $\bw$ under the bijection given by Theorem \ref{thm_bijection}.

By Corollary \ref{cor_del_pezzo_type},
up to acting on $\bw$ with $\GL_2(\bZ)$, which does not change $\Base_\bw(C)$ and $\Boom_\bw(C)$, or their quotients by the group $\Aut^0\D(C)$, by Prop. \ref{lem_GL2}, there exists a well-cut very strong exceptional collection of bundles
$\bE_0=(E_{1,0}, \dots, E_{n,0})$ such that $\bw(\bE_0)=\bw$. By Cor. \ref{cor_isom_base_star}, we have a corresponding isomorphism 
\[\widehat{p}_{\bE_0}: \widehat{\cM}(Z_0,C) \xrightarrow{\isom}
\Base_\bw^{\ord,*}(C) \,.\]
The following result, from which Theorem \ref{b} will be deduced in Cor. \ref{cor_main_2}, is the main result of this paper.
\begin{thm}
\label{thm_main}
There is a Cartesian diagram
\begin{equation}
\label{maths2}\begin{tikzcd}
B \bC^* \times  (\widehat{\cZ} \setminus \widehat{\cC})  \arrow[d]\arrow[r] & \Boom_\bw^*(C)\arrow[d,"\pi"] \\
 \widehat{\cM}(Z_0,C) \arrow[r] &\Base_\bw^*(C)
\end{tikzcd}\end{equation}
in which the bottom arrow is the composite of the isomorphism $\widehat{p}_{\bE_0}$ with the quotient map $\Base^{\ord,*}_\bw(C)\to \Base^*_\bw(C)$. In particular, the horizontal arrows are $G_\bw$-torsors, and when the elements of $\bw$ are pairwise distinct, the stack $\Boom^*_\bw(C)$ is isomorphic to $B \bC^* \times  (\widehat{\cZ} \setminus \widehat{\cC})$.
\end{thm}

\begin{proof}
Set $S:=\widehat{\cM}(Z_0,C)$, and let $\cY$ denote the fibre product of $\Boom^*_\bw(C)$ and $S$ over $\Base^*_\bw(C)$, formed using the map $\pi$ and the bottom arrow of the diagram \eqref{maths2}. Thus, given a morphism $T\to S$, a $T$-point of $\cY$ lying over it is a family of polystable boomerangs over $T$ of $N$-type $\bw$ whose $K$-type is the composite of $T\to S$ with the bottom arrow of \eqref{maths2}. We must construct an isomorphism of stacks $B \bC^* \times  (\widehat{\cZ} \setminus \widehat{\cC})\to \cY$ over $S$. We first construct a morphism of stacks
$B \bC^* \times  (\widehat{\cZ} \setminus \widehat{\cC}) \rightarrow \cY$ over $S$ using a relative version of the argument of Section \ref{sec_sky_boom}.
Let $\pi_K: \widehat{\mathcal{Z}} \rightarrow S$ be the universal family of del Pezzo surfaces.
By Prop. \ref{prop_relative_ex}, the collection $\bE_0$ extends to a $\pi_K$-relative well-cut very strong full exceptional collection of bundles
$\bE=(E_1,\ldots,E_n)$,
such that $\lambda_K([E_{i,0}])=[E_{i,x}]$ for every $x=(Z, \Psi, \lambda) \in \widehat{\cM}(Z_0,C)$ and all $1\leq i \leq n$. 
Let $\bF=(F^n, \dots, F^1)$ be the $\pi_K$-relative dual exceptional collection to $\bE$.

Let $T\to S$ be a morphism of finite type, and set $\widehat{\cZ}_T=\widehat{\mathcal Z}\times_S T$, with induced morphism 
$\pi_T: \widehat{\cZ}_T \rightarrow T$, and $\widehat{\mathcal C}_T=\widehat{\mathcal C}\times_S T$. Let $\bE_T=(E_{1,T}, \dots, E_{n,T})$ and $\bF_T=(F^n_T, \dots, F^1_T)$ be the pullbacks of $\bE$ and $\bF$ to $\widehat{\cZ}_T$.
A $T$-point of
$ B\bC^*\times(\widehat{\mathcal Z}\setminus\widehat{\mathcal C})$
is equivalently a section
$$ x:T\longrightarrow \widehat{\mathcal Z}_T\setminus \widehat{\mathcal C}_T $$ of $\pi_T$
together with a line bundle $L$ on $T$. Associate to it the
sheaf
$Q_{x,L}:=\mathcal O_{\Gamma_x}\otimes \pi_T^*L$
on $\widehat{\mathcal{Z}}_T$, where 
$\Gamma_x\subset \widehat{\mathcal{Z}}_T$ is the graph of $x$.

Since $\bF_T=(F^n_T, \dots, F^1_T)$ is a 
$\pi_T$-relative full exceptional collection, it defines a semi-orthogonal decomposition 
\begin{equation} \label{eq_semi_orthog}
\Perf(\widehat{\mathcal{Z}}_T)=\left\langle
 \bbL \pi_T^* \Perf(T) \Ltensor F^n_T , \dots, \bbL \pi_T^* \Perf(T) \Ltensor F^1_T \right\rangle \,.\end{equation}
Successive projections of $Q_{x,L}$ onto the semi-orthogonal factors define a sequence of triangles
\begin{equation}
\begin{tikzcd}[column sep=small]\label{prime2}
0 = R'_0 \arrow[rr, "f'_1"] && R'_1 \arrow[rr, "f'_2"] \arrow[dl]  && \cdots \arrow[rr, "f'_{n-1}"] && R'_{n-1} \arrow[rr, "f'_n"]  && R'_n = Q_{x,L} \arrow[dl] \\
& T'_1 \arrow[ul, dashed]  &&& &  && T'_n \arrow[ul, dashed]
\end{tikzcd}
\end{equation}
and each $T'_{j} \in
\langle \bbL \pi_T^* \Perf(T) \Ltensor F^j_T \rangle$. By duality between $\bE_T$ and $\bF_T$, we necessarily have 
\[ T_j' =  \bbL \pi_T^* \,\bbR\lHom_{\O_{T}}(E_{j,T}, Q_{x,L}) \otimes F^j_T
= \pi_T^*( L \otimes x^* E_{j,T}^\vee) \otimes F^j_T \,.\]
Thus applying the functor 
$\Psi_T: D(\widehat{\mathcal{Z}}_T) \rightarrow D(\widehat{\mathcal{C}}_T)$
given by the pullback to $T$ of the universal restriction functor $\widehat{\Psi}\colon D(\widehat{\mathcal{Z}}) \rightarrow D(\widehat{\mathcal{C}})$, we obtain a
diagram in $\D(\widehat{\mathcal{C}}_T)=\D(T\times C)$
\begin{equation} \label{eq_boom_C}
\begin{tikzcd}[column sep=small]
0 = R_0 \arrow[rr, "f_1"] && R_1 \arrow[rr, "f_2"] \arrow[dl]  && \cdots \arrow[rr, "f_{n-1}"] && R_{n-1} \arrow[rr, "f_n"]  && R_n = 0 \arrow[dl] \\
& T_1 \arrow[ul, dashed]  &&& &  && T_n \arrow[ul, dashed]
\end{tikzcd}
\end{equation}
in which $T_j=\Psi_T(T'_j)=\pi_T^*( L \otimes x^* E_{j,T}^\vee) \otimes \Psi_T(F^j_T)$, and the object $R_n=\Psi_T(Q_{x,L})$ vanishes because the support of $Q_{x,L}$ is disjoint from $\widehat{\cC}_T$. Each object $\Psi_T(F^j_T)$ is a family of stable objects over $T$, so grouping together the terms of the same phase, exactly as in Section \ref{sec_sky_boom}, we obtain a family of polystable boomerangs over $T$ of $N$-type $\bw$. Note that the factors of this family are very flat: this follows from Lemma \ref{lem_local_structure}\,(i) after applying suitable auto-equivalences of $\D(C)$, as in the proof of Prop. \ref{later2}.

By Lemma \ref{lem_p_E}, we have $\widehat{p}_{\bE_0}((Z, \Psi, \lambda)) =(\Psi([F^i_x]))_{1 \leq i \leq n}$, for all $x=(Z, \Psi, \lambda) \in\widehat{\cM}(Z_0,C)$. Since $S$ is reduced, it follows that the composite of the given map $T\to S$ with the isomorphism $\widehat{p}_{\bE_0}$ is the morphism whose components are the classifying maps of the families of stable objects $\Psi_T(F^j_T)$, and the $K$-type of our family of boomerangs is therefore the composite of the given map $T\to S$ with the bottom arrow of the diagram \eqref{maths2}. Thus we have constructed a $T$-point of $\cY$ lying over the given $T$-point of $S$. This defines a morphism of stacks $B \bC^* \times  (\widehat{\cZ} \setminus \widehat{\cC}) \rightarrow \cY$ over $S$.

We now construct an inverse morphism, as in Section \ref{sec_from_boom}. 
As above, we fix $T \rightarrow S$. Let $T \rightarrow \Boom^*_\bw(C)$ be
such that the induced diagram
\begin{equation}
\label{diag}
\begin{tikzcd}
T   \arrow[d]\arrow[r,""] & \Boom^*_\bw(C) \arrow[d,"\pi"] \\
 S \arrow[r] &\Base_\bw^*(C)
\end{tikzcd}\end{equation}
commutes, where the bottom arrow is that of the diagram \eqref{maths2}. This is the same thing as a $T$-point of $\cY$ lying over the given morphism $T\to S$. Consider
the associated family of polystable boomerangs over $T$. Its $K$-type is the image under the quotient map of the composite $\kappa\colon T\to \Base^{\ord,*}_\bw(C)$ of the map $T\to S$ with the isomorphism $\widehat{p}_{\bE_0}$. As in the first part of the proof, the components of $\kappa$ are the classifying maps of the families of stable objects $\Psi_T(F^j_T)$. Arguing as in Section \ref{sec_from_boom}, we can replace our family of boomerangs by a rotation, and so assume that the stable summands of its factors are the restrictions of the objects $\Psi_T(F^j_T)$ themselves, rather than even shifts of these objects. Applying Lemma \ref{lem_isotypic} to each of the factors, with the lift of its $K$-type given by the relevant components of $\kappa$, we can then refine the family of boomerangs to a diagram of the form \eqref{eq_boom_C} in $\D(T\times C)$, in which $T_j=\pi_T^*(V_j)\tensor \Psi_T(F^j_T)$, with $V_j$ a rank $\ell_j$ bundle on $T$.

We want to find a diagram \eqref{prime2} in $\Perf(\widehat{\mathcal{Z}}_T)$ which, on applying $\Psi_T$, becomes isomorphic to \eqref{eq_boom_C}. By the above, 
for all $1 \leq j \leq n$, 
we can write $T_j = \Psi_T(T_j')$, with $T_j' = \pi_T^* (V_j) \otimes F^j_T$. 
Suppose that the first $i$ triangles have been lifted. Then the object $R'_i$ belongs to the subcategory
\[
\left\langle
\pi_T^*\operatorname{Perf}(T)\Ltensor F^1_T,\ldots,
\pi_T^*\operatorname{Perf}(T)\Ltensor F^i_T
\right\rangle.
\]
Since
$T'_{i+1}\in
\pi_T^*\operatorname{Perf}(T)\Ltensor F^{i+1}_{T}$,
 the semi-orthogonality of the decomposition \eqref{eq_semi_orthog} gives
\[\bbR\lHom_{\O_{T}}(R'_i,T'_{i+1})=0.\]
Grothendieck-Serre duality therefore gives
$
\bbR\lHom_{\O_{T}}
\bigl(T'_{i+1},R'_i\otimes\omega_{\pi_T}\bigr)=0.
$
Let $s_T: \widehat{\mathcal{C}}_T \hookrightarrow \widehat{\mathcal{Z}}_T$ be the inclusion morphism.
Applying
$\bbR\lHom_{\O_T}(T'_{i+1},-)$
to the standard triangle
\[
R'_i\otimes\omega_{\pi_T}\longrightarrow R'_i
\longrightarrow \bbR s_{T*}\,\bbL s_T^*(R'_i)
\]
shows that $\bbL s_T^*$ induces an isomorphism
\[
\bbR\lHom_{\O_T}(T'_{i+1},R'_i)
\isom
\bbR\lHom_{\O_{T}}
\bigl(\bbL s_T^*(T'_{i+1}),\bbL s_T^*(R'_i)\bigr)\,. \]
The restriction functor $\Psi_T$ differs from $\bbL s_T^*$ by tensoring with a line bundle on the left, and so 
\[ \bbR\lHom_{\O_{T}}
\bigl(\bbL s_T^*(T'_{i+1}),\bbL s_T^*(R'_i)\bigr) \isom \bbR\lHom_{\O_{T}}
\bigl(\Psi_T(T'_{i+1}),\Psi_T(R'_i)\bigr) \,.
\]
Since $\Psi_T(T_{i+1}')=T_{i+1}$ and $\Psi_T(R_i')=R_i$, one deduces that $\Psi_T$ induces an isomorphism 
\[
\bbR\lHom_{\O_{T}}(T'_{i+1},R'_i)
\isom
\bbR \lHom_{\O_T}
\bigl(T_{i+1},R_i) \,. \]
Consequently, the morphism
$T_{i+1}\longrightarrow R_i[1]$ 
in \eqref{eq_boom_C} has a unique lift $T_{i+1}' \rightarrow R_i'[1]$. 

Proceeding by induction the whole diagram \eqref{eq_boom_C} can be lifted to a diagram \eqref{prime2}, except the object $R'_n$ is not yet determined.
By Section \ref{sec_from_boom}, for every $t \in T$, we have $(R_n')_t=\O_{x_t}$ for some point $x_t$ in the fibre of $\widehat{\mathcal{Z}}_T \setminus \widehat{\mathcal{C}}_T$ over $t$. Thus $R'_n$ is a perfect object whose derived restriction to each fibre of $\pi_T$ is a skyscraper sheaf, and it is therefore a $T$-flat family of skyscraper sheaves. It follows that there exists a section $x: T \rightarrow \widehat{\mathcal{Z}}_T \setminus \widehat{\mathcal{C}}_T$ of $\pi_T$, together with a line bundle $L$ on $T$ such that $R_n'=\cO_{\Gamma_x} \otimes \pi_T^* L$, where $\Gamma_x \subset \widehat{\mathcal{Z}}_T$
is the graph of $x$.
Thus we have defined a map 
 $\cY \rightarrow
 B \bC^* \times (\widehat{\cZ} \setminus \widehat{\cC}) $.

 The semi-orthogonal decomposition \eqref{eq_semi_orthog} implies
  the uniqueness of the sequence of triangles of the form \eqref{prime2} for fixed $R_n'$ and with $T_j' \in  \pi_T^* \Perf(T) \Ltensor F^j_T $ for all $1 \leq j \leq n$.
  It follows that the map  $\cY \rightarrow
 B \bC^* \times (\widehat{\cZ} \setminus \widehat{\cC}) $ 
 is the inverse of the previously constructed map $B \bC^* \times  (\widehat{\cZ} \setminus \widehat{\cC}) \rightarrow \cY$, and this concludes the proof.
\end{proof}

As a corollary, we obtain a similar statement for the moduli space $\cM(Z_0,C)$ introduced in Section \ref{sec_torelli}. The action of the group $\Aut^0\D(C)$ on $\widehat{\cM}(Z_0,C)$ does not change the underlying surface of a triple, and therefore lifts to the universal family $\widehat{\cZ}$. We denote by $\cZ \setminus \cD \rightarrow \cM(Z_0,C)$ the quotient of the family $\widehat{\cZ} \setminus \widehat{\cC} \rightarrow \widehat{\cM}(Z_0,C)$ by this action. Recall that the isomorphism $p_{\bE_0}$ was introduced in Cor. \ref{cor_isom_base_star}.

\begin{cor}
\label{cor_main_2}
There is a Cartesian diagram
\[\begin{tikzcd}
B \bC^* \times  (\cZ \setminus \cD) \arrow[d]\arrow[r] & \Boom_\bw^*(C)/\Aut^0 \D(C)\arrow[d,"\pi"] \\
 \cM(Z_0,C) \arrow[r]&\Base_\bw^*(C)/\Aut^0 \D(C)
\end{tikzcd}\]
in which the bottom arrow is the composite of the isomorphism
\[p_{\bE_0}\colon \cM(Z_0,C)\to \Base^{\ord,*}_\bw(C)/\Aut^0 \D(C)\]
with the quotient map by the group $G_\bw$.
\end{cor}

\begin{proof}
This follows from quotienting the diagram in Theorem \ref{thm_main} by the action of $\Aut^0 \D(C)$ since  $\cM(Z_0,C) = \widehat{\cM}(Z_0,C)/\Aut^0 \D(C)$ by \eqref{eq_quotient}--\eqref{eq_MK}. Note that Theorem \ref{b} follows by taking $Z_0=Z_\bw$, since $\Pairs_\bw(C)=\cM(Z_\bw,C)$, the stack $\Coh_0^1(\cZ\setminus \cD)$ is the product $B \bC^* \times (\cZ \setminus \cD)$, and $\Boom^*_\bw(C)$ is by definition the preimage under $\pi$ of the open subset $\Base^*_\bw(C)$.
\end{proof}

The preceding results admit a natural generalization. Let $\bw$ be a balanced seed of del Pezzo type as above. For $k\in \bN$, consider the balanced seed $k\bw=\{kw_i:i\in I\}\subset \bZ^2$. Notice that, for $k>1$, the seed $k\bw$ is no longer of del Pezzo type.
A balanced $K$-lift of $\bw$ is also a balanced $K$-lift of $k\bw$, and this identifies $\Base_\bw(C)$ with an open and closed subscheme of $\Base_{k\bw}(C)$: for a balanced $K$-lift $\bs$ of $k\bw$ the element $\sum_{i\in I} \ell_i\cdot s_i$ is a $k$-torsion point of $\ch^{-1}(0)\isom \Pic^0(C)$, and $\Base_\bw(C)$ is the locus where it vanishes. Under this identification we have $\Base_\bw^0(C) \subset \Base_{k\bw}^0(C)$. Denote by $\Boom^*_{k \bw}(C) \subset \Boom^0_{k \bw}(C)$ the preimage of $\Base_\bw^*(C) \subset \Base_{k\bw}^0(C)$ under the map $\pi\colon \Boom^0_{k\bw}(C) \rightarrow \Base_{k\bw}^0(C)$.
Finally, denote by $\mathrm{Coh}_0^k(\widehat{\mathcal{Z}} \setminus \widehat{\mathcal{C}})$ the relative moduli stack over $\widehat{\cM}(Z_0,C)$ parameterising zero-dimensional sheaves of length $k$ on the fibres of the family $\widehat{\mathcal{Z}} \setminus \widehat{\mathcal{C}}$.

\begin{thm}
\label{thm_main_k}
For every $k \in \bN$, there is a Cartesian diagram
\[\begin{tikzcd}
\mathrm{Coh}_0^k(\widehat{\mathcal{Z}} \setminus \widehat{\mathcal{C}})  \arrow[d]\arrow[r] & \Boom^*_{k\bw}(C)\arrow[d,"\pi"] \\
  \widehat{\cM}(Z_0,C) \arrow[r] &\Base_{\bw}^*(C)
\end{tikzcd}\]
in which the bottom arrow is the composite of the isomorphism $\widehat{p}_{\bE_0}$ with the quotient map.
\end{thm}

\begin{proof}
The proof is identical to that of Theorem \ref{thm_main}, with $Q_{x,L}$ replaced by a family of zero-dimensional sheaves of length $k$. \end{proof}

\begin{remark}
    For $k=1$, we have $\mathrm{Coh}_0^1(\widehat{\mathcal{Z}} \setminus \widehat{\mathcal{C}}) 
    =B \bC^* \times (\widehat{\cZ} \setminus \widehat{\cC})$, and so Theorem \ref{thm_main_k} reduces to Theorem \ref{thm_main}.
\end{remark}


\section{Mutations of boomerangs}
\label{sec:mutations}

In this section we lift the partially-defined operation of mutation on balanced seeds defined in Section \ref{sec_symmetric_form} to the corresponding moduli spaces of boomerangs. 

\subsection{Mutation of boomerangs}
Let $C$ be a smooth projective curve of genus 1. Given an element $v\in \bZ^2$ we introduce the map
\[\tw_v\colon \bZ^2\to \bZ^2, \qquad \tw_v(u)= u-\<v,u\> v.\]
Similarly, given an element $s\in K(C)$ we set
\[\tw_s\colon K(C)\to K(C), \qquad \tw_s(t)=t-\chi(s,t)s.\]
When $S\in \D(C)$ is a spherical object with class $s=[S]\in K(C)$, the spherical twist $\Tw_S\in \Aut \D(C)$ of Section \ref{stab} induces the transformation $\tw_s$ on the Grothendieck group $K(C)$. Via the Chern character map \eqref{chmap} this then induces the map $\tw_v$ on $\bZ^2$ where $v=\ch(s)$.

We consider a balanced seed $\bw=\{w_i:i\in I\}\subset \bZ^2$ and write $w_i=\ell_i\cdot v_i$ with $\ell_i\in \bN$ and $v_i\in \bZ^2$ primitive. Given an element $k\in I$ we write as in Section \ref{sec_symmetric_form}
\begin{equation}
\label{mut1}v'_i=\begin{cases}  v_i & \text{if }i\neq k \text{ and }\langle v_i,v_k\rangle<0,\\
\tw_{v_k}(v_i) &\text{if }i\neq k \text{ and }\langle v_i,v_k\rangle \geq 0, \\
-v_k&\text{if }i=k.
\end{cases}\end{equation}
\begin{equation}
\label{form}\ell'_i=\begin{cases} \ell_i & \text{if }i\neq k \\
-\ell_i+\sum_{j} \ell_j\cdot \max(0,\langle v_j,v_k\rangle)& \text{if }i=k.\end{cases}\end{equation}
We set $w'_i=\ell'_i\cdot v'_i$ and $\bw'=\{w'_i:i\in I\}\subset \bZ^2$.
Recall that $\bw$ is said to be mutable in the element $w_k$ if $\ell'_k>0$, in which case $\bw'=\{w'_i:i\in I\}\subset \bZ^2$ is a balanced seed. Even if $\bw$ is not mutable in $w_k$, one can still define $\Base^{\ord}_{\bw'}(C)$ and $\Base_{\bw'}^{\ord,0}(C)$ as in Section \ref{sec_factor}. Applying the formula \eqref{mut1} to ordered balanced $K$-lifts, with the map $\tw_{v_k}$ replaced by $\tw_{s_k}$, gives a canonical isomorphism 
\[\mu\colon \Base^{\ord}_\bw(C)\to \Base^{\ord}_{\bw'}(C).\]
This map need not preserve the subsets of non-degenerate elements, so we define
\[\Base^{\ord,\mu_k}_\bw(C)=\Base^{\ord,0}_\bw(C)\cap \mu^{-1}(\Base^{\ord,0}_{\bw'}(C)),\qquad \Base^{\ord,\mu_k}_{\bw'}(C)=\mu(\Base^{\ord,\mu_k}_{\bw}(C)).\]
We denote by $\Boom^{\mu_k}_{\bw}(C)$ the fibre product
\[\Boom^{\mu_k}_{\bw}(C)=\Boom^0_\bw(C)\times_{\Base^0_\bw(C)}\Base^{\ord,\mu_k}_\bw(C),\]
formed using the map $\pi$ of \eqref{pi} and the restriction of the quotient map $\Base^{\ord,0}_\bw(C)\to \Base^0_\bw(C)$. Thus an object of $\Boom^{\mu_k}_{\bw}(C)$ is a polystable boomerang of $N$-type $\bw$, together with an ordered balanced $K$-lift $\bs\in \Base^{\ord,\mu_k}_\bw(C)$ whose $G_\bw$-orbit is the $K$-type of the boomerang, and we denote by $\pi\colon \Boom^{\mu_k}_{\bw}(C)\to \Base^{\ord,\mu_k}_\bw(C)$ the map sending such an object to $\bs$. When $\bw$ is mutable in $w_k$, we define $\Boom^{\mu_k}_{\bw'}(C)$ similarly. If the elements of $\bw$ are pairwise distinct, the group $G_\bw$ is trivial, and $\Boom^{\mu_k}_{\bw}(C)$ is simply the open substack $\pi^{-1}(\Base^{\ord,\mu_k}_\bw(C))$ of $\Boom^0_\bw(C)$. In general the choice of $\bs$ is needed because, when there are other elements $w_i$ of the balanced seed which are equal to $w_k$, one must specify which of the corresponding stable summands of the factors of the boomerang is to be mutated. Note also that the groups $G_\bw$ and $G_{\bw'}$ may differ, as in Example \ref{ex_mutable} below.

\begin{example}
\label{ex_mutable}
    The balanced seed $\mathbf w =\{(-1,-2),(1,0), (1,2), (-1,0)\}$ is mutable in the element $(-1,0)$. The mutated seed is $\mu_4(\mathbf w)=\{ (-1,-2), (1,0)^2, (-1,2)\}$, see Figure~\ref{mutable}. Note that the number of edges of the polygon changes in this example.

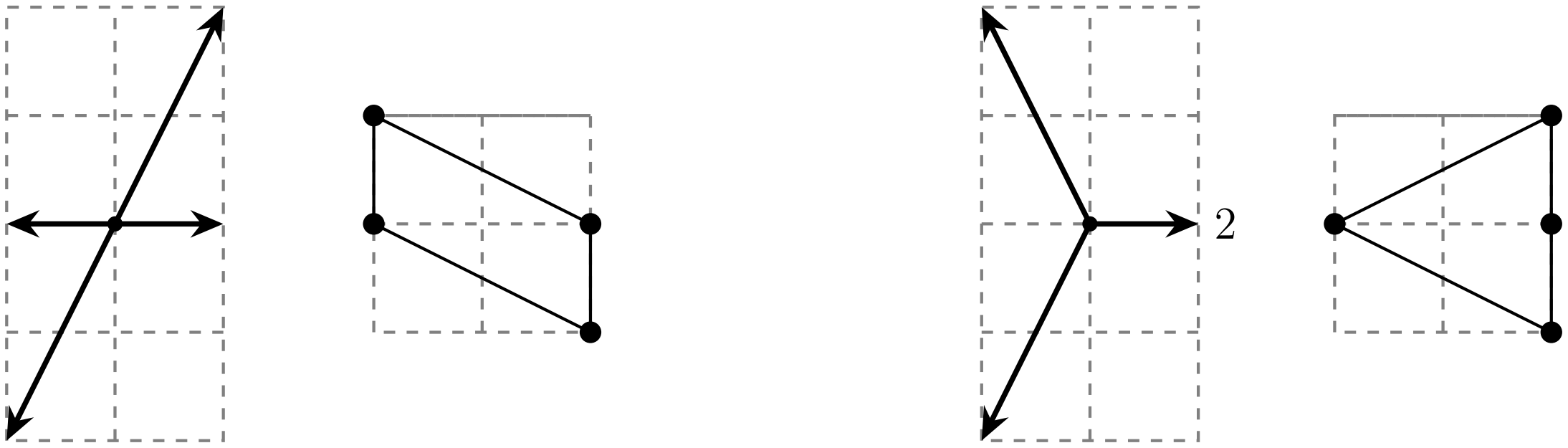
\begin{figure}[ht]
\centering
\begin{minipage}{0.24\textwidth}
\centering
\begin{tikzpicture}[scale=1, transform shape, baseline={(current bounding box.south)}, >={Stealth[length=3mm,width=2.5mm]}]
\path[use as bounding box] (-1,-2) rectangle (1,2);
\draw[dashed, gray, thick] (-1,-2) rectangle (1,2);
\draw[dashed, gray, thick] (0,-2) -- (0,2);
\draw[dashed, gray, thick] (-1,1) -- (1,1);
\draw[dashed, gray, thick] (-1,-1) -- (1,-1);
\fill (0,0) circle (2pt);
\draw[->, line width=1.4pt] (0,0) -- (-1,0);
\draw[->, line width=1.4pt] (0,0) -- (-1,-2);
\draw[->, line width=1.4pt] (0,0) -- (1,0);
\draw[->, line width=1.4pt] (0,0) -- (1,2);
\end{tikzpicture}
\end{minipage}
\hfill
\begin{minipage}{0.24\textwidth}
\begin{tikzpicture}[scale=1, baseline={(current bounding box.south)}]
\path[use as bounding box] (0,0) rectangle (2,2);
\draw[dashed, gray, thick] (0,0) rectangle (2,2);
\draw[dashed, gray, thick] (1,0) -- (1,2);
\draw[dashed, gray, thick] (0,1) -- (2,1);
\draw[dashed, gray, thick] (0,2) -- (2,2);
\draw[thick]
(0,1) -- (2,0) -- (2,1) -- (0,2)-- cycle;
\fill (0,1) circle (0.10);
\fill (2,0) circle (0.10);
\fill (2,1) circle (0.10);
\fill (0,2) circle (0.10);
\end{tikzpicture}
\end{minipage}
\hfill
\begin{minipage}{0.24\textwidth}
\centering
\begin{tikzpicture}[scale=1, baseline={(current bounding box.south)}, >={Stealth[length=3mm,width=2.5mm]}]
\path[use as bounding box] (-1,-2) rectangle (1,2);
\draw[dashed, gray, thick] (-1,-2) rectangle (1,2);
\draw[dashed, gray, thick] (0,-2) -- (0,2);
\draw[dashed, gray, thick] (-1,0) -- (1,0);
\draw[dashed, gray, thick] (-1,1) -- (1,1);
\draw[dashed, gray, thick] (-1,-1) -- (1,-1);
\fill (0,0) circle (2pt);
\draw[->, line width=1.4pt] (0,0) -- (-1,2);
\draw[->, line width=1.4pt] (0,0) -- (-1,-2);
\draw[->, line width=1.4pt] (0,0) -- (1,0);
\node at (1.25, 0) {$2$};
\end{tikzpicture}
\end{minipage}
\begin{minipage}{0.24\textwidth}
\begin{tikzpicture}[scale=1, baseline={(current bounding box.south)}]
\path[use as bounding box] (0,0) rectangle (2,2);
\draw[dashed, gray, thick] (0,0) rectangle (2,2);
\draw[dashed, gray, thick] (1,0) -- (1,2);
\draw[dashed, gray, thick] (0,1) -- (2,1);
\draw[dashed, gray, thick] (0,2) -- (2,2);
\draw[thick]
(0,1) -- (2,2) -- (2,0) -- cycle;
\fill (0,1) circle (0.10);
\fill (2,0) circle (0.10);
\fill (2,2) circle (0.10);
\fill (2,1) circle (0.10);
\end{tikzpicture}
\end{minipage}
\caption{\label{mutable}A balanced seed $\mathbf w$  with associated decorated polygon  on the left. The mutated seed $\mu_4(\mathbf w)$ and the associated decorated polygon on the right.}
\end{figure}

\end{example}

\begin{prop}
\label{last}
Assume that $\bw$ is mutable in the element $w_k$. 
There exists an isomorphism of stacks $f$ fitting into a commutative diagram
\[\begin{tikzcd}
 \Boom^{\mu_k}_{\bw}(C) \arrow["\pi",d]\arrow{r}{f} &\Boom^{\mu_k}_{\bw'}(C)\arrow[d,"\pi"] \\
 \Base^{\ord,\mu_k}_{\bw}(C) \arrow{r}{\mu} &\Base^{\ord,\mu_k}_{\bw'}(C)
\end{tikzcd}\]
\end{prop}

\begin{proof}
Consider an object of $\Boom^{\mu_k}_{\bw}(C)$, that is, a polystable boomerang together with an ordered balanced $K$-lift $\bs=\{s_i:i\in I\}\in \Base^{\ord,\mu_k}_\bw(C)$ whose $G_\bw$-orbit is its $K$-type. Set $s=s_k$, let $S$ be the stable object with class $s$ which is a summand of one of the factors of the boomerang, and define $\phi=\phi(S)-1$. Applying a rotation we can assume that the phase range of the boomerang is contained in the interval $(\phi,\phi+2]$, and since $\phi(S)=\phi+1$ lies in this interval, the object $S$ is still a summand of one of the factors. For each $i\in I$ there is then a stable object $S_i$ with class $s_i$ which is a summand of one of the factors of the boomerang, with multiplicity $\ell_i$. In particular $S_k=S$, and for each $i\in I$ there are equivalences
\begin{gather*}
\phi(S_i)\in (\phi,\phi+1] \iff \<v_i,v_k\>> 0\text{ or }v_i=v_k, \\ \phi(S_i)\in (\phi+1,\phi+2] \iff \<v_i,v_k\>< 0\text{ or }v_i=-v_k.\end{gather*}
Comparing with \eqref{mut1} we see that the element $\bs'=\mu(\bs)$ is given by
\begin{equation}
\label{mut_s}
s'_i=\begin{cases} \tw_s(s_i) &\text{if }i\neq k\text{ and }\phi(S_i)\in (\phi,\phi+1],\\
s_i &\text{if }\phi(S_i)\in (\phi+1,\phi+2],\\
-s&\text{if }i=k.\end{cases}
\end{equation}
Here we have used the fact that $\tw_s(s_i)=s_i$ when $v_i=\pm v_k$. Since $\bs'$ is assumed to be non-degenerate, it follows that $s_i\neq -s$ for all $i\in I$.

Set $\cA=\cP((\phi,\phi+1])$.
By Prop. \ref{lem_doubly_filtered} our boomerang corresponds to a double filtration in $\cA$ 
\[0=P_0\subset P_1\subset \cdots \subset P_p=E, \qquad 0=Q_0\subset Q_1\subset \cdots \subset Q_q=E,\]
with polystable factors $U_i=P_i/P_{i-1}$ and $V_i=Q_i/Q_{i-1}$ satisfying
\[\phi<\phi(U_1)<\cdots <\phi(U_p)=\phi+1, \qquad \phi<\phi(V_1)<\cdots < \phi(V_q)\leq \phi+1.\]

We can write $U_p=T\oplus S^{\oplus \ell_k}$, where $T$ is the direct sum of the objects $S_j^{\oplus \ell_j}$ over the elements $j\neq k$ satisfying $v_j=v_k$. Note that it is possible that $T=0$. Since $\Ext^1_C(S,T)=\Hom_C(S,T)=0$ it follows that there is a unique filtration \[P_{p-1}\subset \tilde{P}_p\subset P_p, \qquad \tilde{P}_p/P_{p-1}\isom T, \qquad P_p/\tilde{P}_p\isom S^{\oplus \ell_k}.\]

We now consider a new  double filtration in $\cA$
\[0=P'_0\subset P'_1\subset \cdots \subset P'_{p}=E', \qquad 0=Q'_0\subset Q'_1\subset \cdots \subset Q'_{q+1}= E',\]
where  \[P'_i=\Tw_S(P_i)\text{ for }1\leq i\leq p-1, \qquad P'_p=\Tw_S(\tilde{P}_p),\qquad Q'_i=Q_i \text{ for }1\leq i \leq q,\]
and we set $E':=P'_{p}$ and define $Q'_{q+1}=E'$. In the case $T=0$ we have $P'_p=P'_{p-1}$, and this term should be omitted from the first filtration.
All these objects lie in $\cA$ by Lemma \ref{preserve}, applied to the stable object $S[-1]$, since $\Tw_S=\Tw_{S[-1]}$.
The inclusions are the obvious induced maps except  $Q'_q=E\subset Q'_{q+1}=E'$ which requires some explanation.

Since $-s$ does not appear among the elements of $\bs$ it follows that no object of the form $S^{\oplus a}$ appears as a summand of a factor in the $Q$-filtration.
Since $\phi(S)=\phi+1$ it follows that $\Hom_C(S,V_j)=0$ for all $j$ and hence $\Hom_C(S,E)=0$.  Since $S,E\in \cA$ this means that $\Hom^{\blob}_C(S,E)$ is concentrated in degree 1.
We now have short exact sequences in $\cA$
\begin{equation}
\label{tri}0\lra  E \lRa{\alpha} \Tw_S(E)\lRa{\beta} \Hom^1_C(S,E)\tensor S\lra 0.\end{equation}
\[0\lra  E'=\Tw_S(\tilde{P}_{p})\lRa{\gamma} \Tw_S(E)\lRa{\delta} S^{\oplus \ell_k}\lra 0.\]

Since \eqref{tri} is the universal extension of  $E$ by $S$, it follows from the long exact sequence in $\Hom_C(S,-)$ that the map
\[\alpha_*\colon \Hom^1_C(S,E)\to \Hom^1_C(S,\Tw_S(E))\]
is zero. Serre duality then implies that the map
\[\alpha^*\colon \Hom_C(\Tw_S(E),S)\to \Hom_C(E,S)\]
is also zero. It follows 
that $\delta\circ \alpha=0$ and hence $\alpha$ factors via $\gamma$. This gives the required injective map $\epsilon\colon Q'_q=E\to E'=Q'_{q+1}$, and a commutative diagram
\begin{equation}
\label{bigdiag}\begin{tikzcd}
 E \arrow{r}{\epsilon}\arrow["=",d] & E'\arrow[r]\arrow["\gamma",d] &V'_{q+1}\arrow[d] \\
  E \arrow{r}{\alpha}& \Tw_S(E)\arrow["\delta",d]\arrow{r}{\beta} & S^{\oplus h} \arrow[d]\\
    & S^{\oplus \ell_k}\arrow["=",r] & S^{\oplus \ell_k} 
\end{tikzcd}\end{equation}
in which the rows and columns are short exact sequences in $\cA$, and $h=\dim \Hom^1_C(S,E)$.

The polystable factors of the new double filtration are \[U'_i=\Tw_S(U_i)\text{ for }1\leq i\leq p-1, \qquad U'_p=\Tw_S(T)=T, \qquad V'_i=V_i\text{ for }1\leq i\leq q,\]
together with $V'_{q+1}=E'/E$. 
Since $S\in \cA$ is a simple object, it is easily checked using the right-hand column of \eqref{bigdiag}  that \[V'_{q+1}\isom S^{\oplus (h-\ell_k)}, \qquad  h=\chi(E,S).\]
To compare with the formula \eqref{form} note that $\ch(E)$ is the sum of the elements $w_i$ over those $i\in I$ satisfying $\phi(S_i)\in (\phi,\phi+1]$, and that these are precisely the elements for which $\<v_i,v_k\>$ is positive, together with some elements for which this pairing vanishes. Thus
\[h=\<\ch(E),v_k\>=\sum_{j\in I}\ell_j\cdot \max(0,\<v_j,v_k\>)=\ell_k+\ell'_k,\]
and so $V'_{q+1}\isom S^{\oplus \ell'_k}$, with $\ell'_k>0$ by the assumption that $\bw$ is mutable in $w_k$. Since the objects $U'_i$ and $V'_i[1]$ are the factors of the boomerang corresponding to the new double filtration, the stable object $S[1]$, whose class is $-s$, appears with multiplicity $\ell'_k$, in agreement with \eqref{mut1} and \eqref{form}. Similarly, the description \eqref{mut_s} of the element $\mu(\bs)$ shows that the $G_{\bw'}$-orbit of this element is the $K$-type of the new boomerang.
 Now $\phi(V'_q)\leq \phi+1=\phi(S)=\phi(V'_{q+1})$ and the other required phase inequalities follow from Lemma \ref{used}. In the case $\phi(V'_q)=\phi+1$ we now omit $Q'_q$ from the filtration to give  a filtration whose factors have strict phase inequalities. We remark again that the period of the resulting mutated boomerang may be different from that of the original one.

The above construction is functorial, and can be carried out for families over a base scheme: the component of the given lift of the $K$-type indexed by $k$ is the classifying map of a family of stable objects restricting to the object $S$ on each fibre, which is well-defined up to tensoring with a line bundle pulled back from the base. Lemma \ref{lem_isotypic} then gives the decomposition $U_p=T\oplus S^{\oplus \ell_k}$ in families, and one uses the associated relative spherical twist. We leave the details to the reader. In this way we obtain a morphism of stacks $f$ fitting into the stated diagram.

To see that $f$ is an isomorphism, note first that the balanced seed $\bw'$ is mutable in the element $w'_k=-\ell'_k\cdot v_k$, since applying the formula \eqref{form} to $\bw'$ returns the integer $\ell_k$. A direct calculation shows that the resulting balanced seed is $\bw''=\{\tw_{v_k}(w_i):i\in I\}$, and that the composite of the corresponding maps of ordered balanced $K$-lifts $\Base^{\ord}_\bw(C)\to \Base^{\ord}_{\bw'}(C)\to \Base^{\ord}_{\bw''}(C)$ sends $\{s_i:i\in I\}$ to $\{\tw_{s_k}(s_i):i\in I\}$. It follows that $\Base^{\ord,\mu_k}_{\bw'}(C)$ is precisely the subset of $\Base^{\ord,0}_{\bw'}(C)$ over which the mutation of boomerangs of $N$-type $\bw'$ in the element $w'_k$ is defined. Unwinding the definitions, and using the diagram \eqref{bigdiag}, one finds that applying the above construction twice sends an object of $\Boom^{\mu_k}_{\bw}(C)$ to its image under the auto-equivalence $\Tw_S$, and the same is true with the roles of $\bw$ and $\bw'$ exchanged. Since the operation of applying the functor $\Tw_S$ is invertible, it follows that $f$ is an isomorphism.
\end{proof}


\section{Examples}
\label{eggy}

In this section, building on the example treated in Section \ref{eggegg},  we give explicit descriptions of the   double ascending filtrations associated with two other balanced seeds of del Pezzo type.  The second of these examples allows us to make contact with existing work on monodromy manifolds for $q$-difference connections.

\subsection{Example: $dP_{8'}$}
\begin{figure}
\begin{minipage}{0.32\textwidth}
    \centering 
\begin{tikzpicture}[scale=1, >={Stealth[length=3mm,width=2.5mm]}]
\draw[dashed, gray, thick] (-1,-1) rectangle (1,1);

\draw[dashed, gray, thick] (0,-1) -- (0,1);
\draw[dashed, gray, thick] (-1,0) -- (1,0);
\fill (0,0) circle (2pt);
\draw[->, line width=1.4pt] (0,0) -- (1,-1);
\draw[->, line width=1.4pt] (0,0) -- (-1,1);
\draw[->, line width=1.4pt] (0,0) -- (-1,-1);
\draw[->, line width=1.4pt] (0,0) -- (1,1);
\end{tikzpicture}
\end{minipage}
\begin{minipage}{0.32\textwidth}
\centering
\begin{tikzpicture}[scale=1]
\draw[dashed, gray, thick] (0,0) rectangle (2,2);
\draw[dashed, gray, thick] (1,0) -- (1,2);
\draw[dashed, gray, thick] (0,1) -- (2,1);
\draw[thick]
(1,0) -- (2,1) -- (1,2) -- (0,1) -- cycle;
\fill (1,0) circle (0.10);
\fill (2,1) circle (0.10);
\fill (1,2) circle (0.10);
\fill (0,1) circle (0.10);
\end{tikzpicture}
\end{minipage}

\caption{A balanced seed and associated polygon  of del Pezzo type $dP_{8'}$.\label{new_fig0}}
\end{figure}
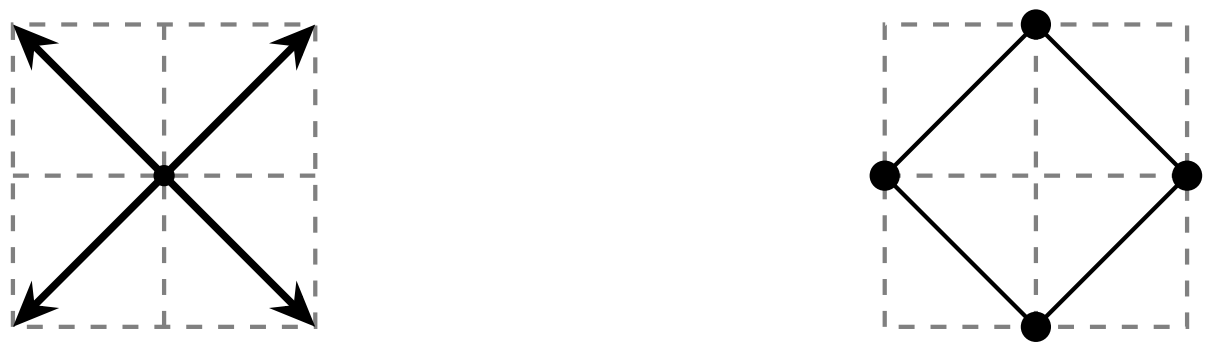

Take $I=\{1,2,3,4\}$ and consider the balanced seed 
\[\bw=\{w_1,w_2,w_3,w_4\}=\left\{(1,-1),(1,1),(-1,1),(-1,-1)\right\}\subset \bZ^2\] shown in Figure \ref{new_fig0}. It is of del Pezzo type and corresponds to the del Pezzo surface $\bP^1\times \bP^1$.

Double ascending filtrations of this $N$-type take the form
\[0=P_0\subset P_1\subset P_2=E, \qquad 0=Q_0\subset Q_1\subset Q_2=E,\]
with semistable factors $U_1=P_1$ and $V_1=Q_1$ of Chern character $(1,-1)$, and $U_2=P_2/P_1$ and $V_2=Q_2/Q_1$ of Chern character $(1,1)$. Since all the vectors $v_i=w_i$ are primitive, the factors are automatically stable, and so the double filtration is  polystable. We have $U_1,V_1\in \Pic^{-1}(C)$ and $U_2,V_2\in \Pic^1(C)$, and there is a constraint $[U_1]+[U_2]=[V_1]+[V_2]\in K(C)$. Thus
\[\Base_\bw(C)=\Pic^{-1}(C)^2\times \Pic^1(C)\isom C^3.\] 

Once we have fixed the $U_i,V_i$, the corresponding fibre of the map $\pi\colon \Boom^0_\bw(C)\to \Base_\bw(C)$ parameterises pairs of short exact sequences
\begin{equation}\label{exten0}0\lra U_1\lra E\lra U_2\lra  0,\qquad 0\lra V_1\lra E\lra V_2\lra  0,\end{equation}
with the same central term.  If one of the sequences is non-split then  the bundle $E$ is semistable of degree 0, and  then the other sequence is also non-split.

If  both sequences \eqref{exten0} are split then $U_1=V_1$ and $U_2=V_2$ and we claim that, in the notation of Section \ref{sec_periods_K_lifts},  the balanced $K$-lift
\[\bs=\{s_1,s_2,s_3,s_4\}=\left\{[U_1],[U_2],-[V_1],-[V_2]\right\}\subset K(C)\]
lies in the complement $\Base^0_\bw(C)\setminus \Base_\bw^*(C)$. Indeed, since $w_1+w_3=0$ the element $e_1+e_3\in \bZ^I$ lies in the kernel of the form $\<-,-\>_\bv$,  and by the formula \eqref{eq_bilinear} it satisfies $[e_1+e_3,e_1+e_3]_{\bv}=2$. The claim then follows from the relation  $s_1+s_3=0$. 

Suppose then that the balanced $K$-lift $\bs$ is generic. By the argument above $s_1+s_3\neq 0$, so that $U_1\ncong V_1$, and hence both sequences \eqref{exten0} are non-split. Since $\Ext^1_C(U_2,U_1)\isom \bC^2$, the first sequence in \eqref{exten0} is parameterised by an element $\lambda\in \bP^1$ and determines a corresponding extension $E_\lambda$. This is a semistable bundle of rank 2 and degree 0, and is therefore either a direct sum $M_1\oplus M_2$ of line bundles of degree 0, or a non-split extension of such a line bundle $M$ by itself. Note that $E_\lambda$ is never of the form $M\oplus M$, since for any $M\in \Pic^0(C)$ the space $\Hom_C(M,E_\lambda)$ embeds in $\Hom_C(M,U_2)\isom \bC$. The second case occurs for exactly four values of $\lambda$, one for each line bundle $M$ satisfying $M^{\otimes 2}\isom U_1\otimes U_2$. Now $\Hom_C(V_1,E_\lambda)\isom \bC^2$ so there is another  $\bP^1$ whose points $\mu$ parameterise nonzero maps $f_\mu\colon V_1\to E_\lambda$ up to scale. In fact, since $U_1\ncong V_1$, composing with the map $E_\lambda\to U_2$ identifies $\Hom_C(V_1,E_\lambda)$ with $\Hom_C(V_1,U_2)$, so this second copy of $\bP^1$ does not depend on $\lambda$. All the maps $f_\mu$ are injective, and if $\coker(f_\mu)$ is locally-free then it is necessarily isomorphic to $V_2$, and we obtain the second sequence in \eqref{exten0}.

 It is easy to check that $\coker(f_\mu)$ fails to be locally-free precisely if $f_\mu$ factors through a degree 0 line bundle $M\subset E_\lambda$. Generically, when $E_\lambda\isom M_1\oplus M_2$ with $M_1\neq M_2$, there are exactly two such bad maps $f_\mu$, corresponding to the unique maps $V_1\to M_i$ up to scale. When $E_\lambda$ is a non-split extension of a line bundle $M\in \Pic^0(C)$ by itself, this line bundle is the unique degree 0 line subbundle of $E_\lambda$, and there is a unique bad map $f_\mu$ up to scale.
 
 In this way one can check that the moduli space of pairs of sequences \eqref{exten0} is indeed isomorphic to $(\bP^1\times \bP^1)\setminus C$, where $C$ is identified with the set of  pairs $(\lambda,\mu)\in \bP^1\times \bP^1$ for which $f_\mu\colon V_1\to E_\lambda$ factors via a degree 0 line bundle $M\subset E_\lambda$.

\subsection{Example: $dP_4$}
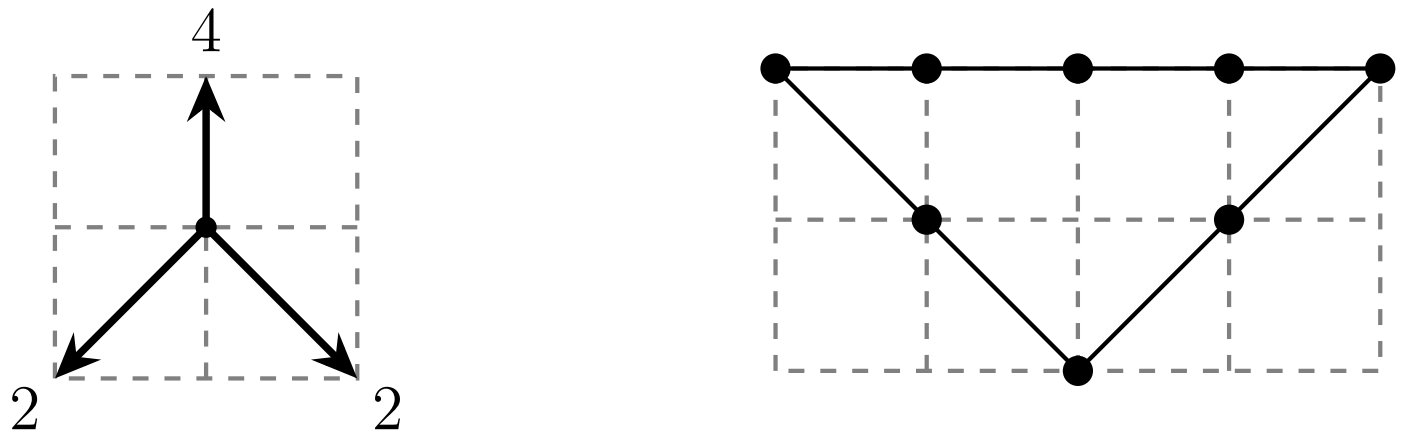
\begin{figure}
\begin{minipage}{0.32\textwidth}
    \centering 
\begin{tikzpicture}[scale=1, >={Stealth[length=3mm,width=2.5mm]}]
\draw[dashed, gray, thick] (-1,-1) rectangle (1,1);
\draw[dashed, gray, thick] (0,-1) -- (0,1);
\draw[dashed, gray, thick] (-1,0) -- (1,0);
\fill (0,0) circle (2pt);
\draw[->, line width=1.4pt] (0,0) -- (1,-1);
\draw[->, line width=1.4pt] (0,0) -- (0,1);
\draw[->, line width=1.4pt] (0,0) -- (-1,-1);
\node at (0,1.3) {4}; 
\node at (-1.2,-1.2) {2}; 
\node at (1.2,-1.2) {2}; 
\end{tikzpicture}
    \end{minipage}
\begin{minipage}{0.32\textwidth}
    \centering 
\begin{tikzpicture}[scale=1]
\draw[dashed, gray, thick] (0,0) rectangle (4,2);
\draw[dashed, gray, thick] (1,0) -- (1,2);
\draw[dashed, gray, thick] (2,0) -- (2,2);
\draw[dashed, gray, thick] (3,0) -- (3,2);
\draw[dashed, gray, thick] (0,1) -- (4,1);
\draw[thick]
(0,2) -- (4,2) -- (2,0)  -- cycle;
\fill (0,2) circle (0.10);
\fill (1,2) circle (0.10);
\fill (2,2) circle (0.10);
\fill (2,0) circle (0.10);
\fill (1,1) circle (0.10);
\fill (3,1) circle (0.10);
\fill (4,2) circle (0.10);
\fill (3,2) circle (0.10);
\end{tikzpicture}
\end{minipage}
\caption{A balanced seed and associated polygon  of del Pezzo type  $dP_4$.\label{new_fig2}}
\end{figure}

Consider the balanced seed $\{(1,-1)^2,(0,1)^4,(-1,-1)^2\}$ shown in Figure \ref{new_fig2}. It is of del Pezzo type and corresponds to the family of del Pezzo surfaces of degree 4.

Double ascending filtrations of this $N$-type take the form
\[0=P_0\subset P_1\subset P_2=E, \qquad 0=Q_0\subset Q_1=E,\]
with semistable factors $U_1=P_1$, $U_2=P_2/P_1$ and $V_1=E$ with Chern characters $(2,-2)$, $(0,4)$ and $(2,2)$ respectively. Let us consider only polystable double filtrations. Then we can write \[U_1=L\oplus L', \qquad U_2=\bigoplus_{i=1}^4 \O_{x_i}, \qquad V_1=M\oplus M', \] with $L, L'\in \Pic^{-1}(C)$ distinct,  $M,M'\in \Pic^1(C)$ distinct and $x_1,\ldots,x_4\in C$ distinct points. There is a constraint $[U_1]+[U_2]=[V_1]\in K(C)$. So \[\Base^{\ord}_\bw(C)=\Pic^{-1}(C)^2\times \Pic^1(C)^2\times C^3 \isom C^7.\] Note that the $K$-type of the double filtration only determines the unordered pairs $\{L,L'\}$ and $\{M,M'\}$, and the set of points $\{x_1,\ldots,x_4\}$. Thus it defines a point of the quotient $\Base_\bw(C)$ of this space by the group $G_\bw=\mathfrak{S}_2\times \mathfrak{S}_4\times \mathfrak{S}_2$. 

Once we have fixed $U_1,U_2$, and  $V_1$, the corresponding fibre of the map $\pi\colon \Boom^0_\bw(C)\to \Base_\bw(C)$ parameterises short exact sequences
\begin{equation}\label{exten2}0\lra U_1\lra V_1\lra U_2\lra 0,\end{equation}
up to isomorphism, that is, up to the actions of the groups $\Aut_C(U_1)=(\bC^*)^2$, $\Aut_C(U_2)=(\bC^*)^4$ and $\Aut_C(V_1)=(\bC^*)^2$.
Now \[\Hom_C(V_1,U_2)=\bigoplus_{i=1}^4 (V_1)^*_{(x_i)}\] is just the direct sum of the duals of the fibres of the bundle $V_1$ at the points $x_i$. The corresponding map is surjective precisely when we take nonzero elements at each point, and up to the action of $\Aut_C(U_2)$ such a map is determined by a point of $(\bP^1)^4$. The kernel of the map is then required to be isomorphic to $U_1$.

Multiples of the identity in $\Aut_C(V_1)$ act trivially on the  space of extensions \eqref{exten2}. Thus ignoring the trivial $\bC^*$-gerbe,  the moduli of extensions is embedded in the quotient $(\bP^1)^4/\bC^*$.

\begin{remark}
Under the equivalence of \cite[Theorem 1.2]{BvdP} between $q$-difference connections over $\bC(x)$ and double ascending filtrations, this example corresponds to the $q$-difference connections arising in the Lax description of  $q$-Painlev{\'e} VI. The generalised monodromy of these equations  was studied by Ohyama, Ramis and  Sauloy \cite{ORS}, and Joshi and Roffelsen \cite{JR2} using the Birkhoff connection matrix. For generic values of the associated parameters, the resulting monodromy manifold has a natural embedding \cite[Theorem 2.15]{JR2} in $(\bP^1)^4/\bC^*$ and was  identified in \cite{JR2} with the complement of an anti-canonical curve in a smooth  del Pezzo surface of degree $4$. This is in perfect agreement with our result. But note that  the above authors did much more than we attempt here:  they study the Riemann-Hilbert map in detail and show that it gives an isomorphism between the relevant de Rham space of $q$-connections and the Betti (monodromy) space. 
\end{remark}


\bibliographystyle{plain}
\bibliography{bibliography}

@article{aharony1998webs,
  author  = {Aharony, Ofer and Hanany, Amihay and Kol, Barak},
  title   = {Webs of {$(p,q)$} 5-branes, five dimensional field theories and grid diagrams},
  journal = {J. High Energy Phys.},
  volume  = {1998},
  number  = {1},
  pages   = {002},
  year    = {1998},
}

@article{AAB,
  author   = {Alexeev, Valery and Arg{\"u}z, H{\"u}lya and Bousseau, Pierrick},
  title    = {Non-toric brane webs, {C}alabi-{Y}au 3-folds, and 5d {SCFT}s},
  journal  = {Comm. Math. Phys.},
  volume   = {406},
  number   = {11},
  pages    = {Paper No. 287, 76},
  year     = {2025},
  doi      = {10.1007/s00220-025-05461-9},
  mrnumber = {4969838},
}

@article{AAB_KSBA,
  author   = {Alexeev, Valery and Arg{\"u}z, H{\"u}lya and Bousseau, Pierrick},
  title    = {The {KSBA} moduli space of stable log {C}alabi-{Y}au surfaces},
  journal  = {Forum Math. Pi},
  volume   = {13},
  pages    = {Paper No. e22, 72},
  year     = {2025},
  doi      = {10.1017/fmp.2025.10014},
  mrnumber = {4969384},
}

@article{arguz20265d,
  author  = {Arg{\"u}z, H{\"u}lya and Bourget, Antoine and Bousseau, Pierrick and Grimminger, Julius and Sch{\"a}fer-Nameki, Sakura},
  title   = {5d {SCFT}s and intersection theory of generalized toric threefolds},
  journal = {arXiv preprint arXiv:2611.00366},
  year    = {2026},
}

@article{BMMNPS,
  author   = {Bayer, Arend and Lahoz, Mart{\'i} and Macr{\`i}, Emanuele and Nuer, Howard and Perry, Alexander and Stellari, Paolo},
  title    = {Stability conditions in families},
  journal  = {Publ. Math. Inst. Hautes {\'E}tudes Sci.},
  volume   = {133},
  pages    = {157--325},
  year     = {2021},
  doi      = {10.1007/s10240-021-00124-6},
  mrnumber = {4292740},
}

@article{BiquardBoalch2004,
  author  = {Biquard, Olivier and Boalch, Philip},
  title   = {Wild non-abelian {H}odge theory on curves},
  journal = {Compos. Math.},
  volume  = {140},
  number  = {1},
  pages   = {179--204},
  year    = {2004},
  doi     = {10.1112/S0010437X03000010},
}

@article{BK,
  author   = {Bondal, Alexey and Kapranov, Mikhail},
  title    = {Representable functors, {S}erre functors, and reconstructions},
  journal  = {Izv. Akad. Nauk SSSR Ser. Mat.},
  volume   = {53},
  number   = {6},
  pages    = {1183--1205, 1337},
  year     = {1989},
  doi      = {10.1070/IM1990v035n03ABEH000716},
  mrnumber = {1039961},
}

@article{bondal,
  author   = {Bondal, Alexey},
  title    = {Representations of associative algebras and coherent sheaves},
  journal  = {Izv. Akad. Nauk SSSR Ser. Mat.},
  volume   = {53},
  number   = {1},
  pages    = {25--44},
  year     = {1989},
  doi      = {10.1070/IM1990v034n01ABEH000583},
  mrnumber = {992977},
}

@article{bourget20265d,
  author  = {Bourget, Antoine and Bolla, Ignacio Carre{\~n}o and Lamouret, Quentin},
  title   = {Generalized toric threefolds from scattering diagrams and broken lines},
  journal = {arXiv preprint arXiv:2611.00206},
  year    = {2026},
}

@article{bousseau2026geometric,
  author  = {Bousseau, Pierrick},
  title   = {Geometric helices on del {P}ezzo surfaces from tilting},
  journal = {arXiv preprint arXiv:2603.22065},
  year    = {2026},
}

@article{Stab,
  author   = {Bridgeland, Tom},
  title    = {Stability conditions on triangulated categories},
  journal  = {Ann. of Math. (2)},
  volume   = {166},
  number   = {2},
  pages    = {317--345},
  year     = {2007},
  doi      = {10.4007/annals.2007.166.317},
  mrnumber = {2373143},
}

@article{BS,
  author   = {Bridgeland, Tom and Stern, David},
  title    = {Helices on del {P}ezzo surfaces and tilting {C}alabi-{Y}au algebras},
  journal  = {Adv. Math.},
  volume   = {224},
  number   = {4},
  pages    = {1672--1716},
  year     = {2010},
  doi      = {10.1016/j.aim.2010.01.018},
  mrnumber = {2646308},
}

@article{BvdP,
  author  = {Bridgeland, Tom and van der Put, Marius},
  title   = {Riemann-{H}ilbert for linear {$q$}-difference equations},
  journal = {arXiv preprint arXiv:XXXX.XXXXX},
  year    = {2026},
}

@article{coh_jump_loci,
  author   = {Budur, Nero and Wang, Botong},
  title    = {Cohomology jump loci of differential graded {L}ie algebras},
  journal  = {Compos. Math.},
  volume   = {151},
  number   = {8},
  pages    = {1499--1528},
  year     = {2015},
  doi      = {10.1112/S0010437X14007970},
  mrnumber = {3383165},
}

@article{CS,
  author   = {Canonaco, Alberto and Stellari, Paolo},
  title    = {Uniqueness of dg enhancements for the derived category of a {G}rothendieck category},
  journal  = {J. Eur. Math. Soc. (JEMS)},
  volume   = {20},
  number   = {11},
  pages    = {2607--2641},
  year     = {2018},
  doi      = {10.4171/JEMS/820},
  mrnumber = {3861804},
}

@article{Chen,
  author   = {Chen, Xiaofa},
  title    = {Exact dg categories {I}: {F}oundations},
  journal  = {Adv. Math.},
  volume   = {489},
  pages    = {Paper No. 110809, 85},
  year     = {2026},
  doi      = {10.1016/j.aim.2026.110809},
  mrnumber = {5022879},
}

@article{cherkis_ward,
  author   = {Cherkis, Sergey and Ward, Richard},
  title    = {Moduli of monopole walls and amoebas},
  journal  = {J. High Energy Phys.},
  volume   = {2012},
  number   = {5},
  pages    = {090},
  year     = {2012},
  doi      = {10.1007/JHEP05(2012)090},
  mrnumber = {3042954},
}

@article{cherkis2014phases,
  author  = {Cherkis, Sergey},
  title   = {Phases of five-dimensional theories, monopole walls, and melting crystals},
  journal = {J. High Energy Phys.},
  volume  = {2014},
  number  = {6},
  pages   = {027},
  year    = {2014},
  doi     = {10.1007/JHEP06(2014)027},
}

@article{Corlette1988,
  author   = {Corlette, Kevin},
  title    = {Flat {$G$}-bundles with canonical metrics},
  journal  = {J. Differential Geom.},
  volume   = {28},
  number   = {3},
  pages    = {361--382},
  year     = {1988},
  doi      = {10.4310/jdg/1214442469},
  mrnumber = {965220},
}

@article{Donaldson1987,
  author   = {Donaldson, Simon},
  title    = {Twisted harmonic maps and the self-duality equations},
  journal  = {Proc. Lond. Math. Soc. (3)},
  volume   = {55},
  number   = {1},
  pages    = {127--131},
  year     = {1987},
  doi      = {10.1112/plms/s3-55.1.127},
  mrnumber = {887285},
}

@article{elliptic_zastava,
  author   = {Finkelberg, Michael and Matviichuk, Mykola and Polishchuk, Alexander},
  title    = {Elliptic zastava},
  journal  = {J. Algebraic Geom.},
  volume   = {32},
  number   = {2},
  pages    = {183--237},
  year     = {2023},
  doi      = {10.1090/jag/803},
  mrnumber = {4554422},
}

@article{Fom,
  author  = {Fomin, Sergey and Neville, Scott},
  title   = {Cyclically ordered quivers},
  journal = {arXiv preprint arXiv:2406.03604},
  year    = {2024},
}

@article{GG,
  author   = {Grassi, Antonella and Gugiatti, Giulia and Lutz, Wendelin and Petracci, Andrea},
  title    = {Reflexive polygons and rational elliptic surfaces},
  journal  = {Rend. Circ. Mat. Palermo (2)},
  volume   = {72},
  number   = {6},
  pages    = {3185--3221},
  year     = {2023},
  doi      = {10.1007/s12215-023-00922-3},
  mrnumber = {4622146},
}

@article{GHK,
  author   = {Gross, Mark and Hacking, Paul and Keel, Sean},
  title    = {Moduli of surfaces with an anti-canonical cycle},
  journal  = {Compos. Math.},
  volume   = {151},
  number   = {2},
  pages    = {265--291},
  year     = {2015},
  doi      = {10.1112/S0010437X14007611},
  mrnumber = {3314827},
}

@article{HKS,
  author   = {Haiden, Fabian and Katzarkov, Ludmil and Simpson, Carlos},
  title    = {Spectral networks and stability conditions for {F}ukaya categories with coefficients},
  journal  = {Comm. Math. Phys.},
  volume   = {405},
  number   = {11},
  pages    = {Paper No. 264, 68},
  year     = {2024},
  doi      = {10.1007/s00220-024-05138-9},
  mrnumber = {4808258},
}

@article{HKKP,
  author  = {Haiden, Fabian and Katzarkov, Ludmil and Kontsevich, Maxim and Pandit, Pranav},
  title   = {Towards categorical {K}{\"a}hler geometry},
  journal = {arXiv preprint arXiv:2609.00978},
  year    = {2026},
}

@article{Hitchin1987,
  author   = {Hitchin, Nigel},
  title    = {The self-duality equations on a {R}iemann surface},
  journal  = {Proc. Lond. Math. Soc. (3)},
  volume   = {55},
  number   = {1},
  pages    = {59--126},
  year     = {1987},
  doi      = {10.1112/plms/s3-55.1.59},
  mrnumber = {887284},
}

@book{huyb,
  author    = {Huybrechts, Daniel},
  title     = {Fourier-{M}ukai transforms in algebraic geometry},
  series    = {Oxford Mathematical Monographs},
  pages     = {viii+307},
  publisher = {The Clarendon Press, Oxford University Press},
  address   = {Oxford},
  year      = {2006},
  doi       = {10.1093/acprof:oso/9780199296866.001.0001},
  mrnumber  = {2244106},
  isbn      = {978-0-19-929686-6; 0-19-929686-3},
}

@article{IMS,
  author   = {Intriligator, Kenneth and Morrison, David R. and Seiberg, Nathan},
  title    = {Five-dimensional supersymmetric gauge theories and degenerations of {C}alabi-{Y}au spaces},
  journal  = {Nuclear Phys. B},
  volume   = {497},
  number   = {1-2},
  pages    = {56--100},
  year     = {1997},
  doi      = {10.1016/S0550-3213(97)00279-4},
  mrnumber = {1467883},
}

@article{JR1,
  author   = {Joshi, Nalini and Roffelsen, Pieter},
  title    = {On the {R}iemann-{H}ilbert problem for a {$q$}-difference {P}ainlev{\'e} equation},
  journal  = {Comm. Math. Phys.},
  volume   = {384},
  number   = {1},
  pages    = {549--585},
  year     = {2021},
  doi      = {10.1007/s00220-021-04024-y},
  mrnumber = {4252884},
}

@article{JR2,
  author   = {Joshi, Nalini and Roffelsen, Pieter},
  title    = {On the monodromy manifold of {$q$}-{P}ainlev{\'e} {VI} and its {R}iemann-{H}ilbert problem},
  journal  = {Comm. Math. Phys.},
  volume   = {404},
  number   = {1},
  pages    = {97--149},
  year     = {2023},
  doi      = {10.1007/s00220-023-04834-2},
  mrnumber = {4655797},
}

@article{KN,
  author   = {Karpov, Boris and Nogin, Dmitrii Yu.},
  title    = {Three-block exceptional sets on del {P}ezzo surfaces},
  journal  = {Izv. Ross. Akad. Nauk Ser. Mat.},
  volume   = {62},
  number   = {3},
  pages    = {3--38},
  year     = {1998},
  doi      = {10.1070/IM1998v062n03ABEH000205},
  mrnumber = {1642152},
}

@article{KNP,
  author   = {Kasprzyk, Alexander and Nill, Benjamin and Prince, Thomas},
  title    = {Minimality and mutation-equivalence of polygons},
  journal  = {Forum Math. Sigma},
  volume   = {5},
  pages    = {Paper No. e18, 48},
  year     = {2017},
  doi      = {10.1017/fms.2017.10},
  mrnumber = {3686766},
}

@incollection{Kell,
  author    = {Keller, Bernhard},
  title     = {On differential graded categories},
  booktitle = {International {C}ongress of {M}athematicians. {V}ol. {II}},
  pages     = {151--190},
  publisher = {Eur. Math. Soc.},
  address   = {Z{\"u}rich},
  year      = {2006},
  mrnumber  = {2275593},
  isbn      = {978-3-03719-022-7},
}

@article{Kel,
  author   = {Keller, Bernhard},
  title    = {The periodicity conjecture for pairs of {D}ynkin diagrams},
  journal  = {Ann. of Math. (2)},
  volume   = {177},
  number   = {1},
  pages    = {111--170},
  year     = {2013},
  doi      = {10.4007/annals.2013.177.1.3},
  mrnumber = {2999039},
}

@misc{Ktalk,
  author       = {Kontsevich, Maxim},
  title        = {Riemann-{H}ilbert correspondence for {$q$}-difference modules},
  howpublished = {Talk at the conference ``Algebraic Analysis in honor of Masaki Kashiwara's 70th birthday'', IH{\'E}S},
  year         = {2017},
}

@article{KO,
  author   = {Kuleshov, Sergei and Orlov, Dmitri O.},
  title    = {Exceptional sheaves on del {P}ezzo surfaces},
  journal  = {Izv. Ross. Akad. Nauk Ser. Mat.},
  volume   = {58},
  number   = {3},
  pages    = {53--87},
  year     = {1994},
  doi      = {10.1070/IM1995v044n03ABEH001609},
  mrnumber = {1286839},
}

@article{kuzn2011,
  author   = {Kuznetsov, Alexander},
  title    = {Base change for semiorthogonal decompositions},
  journal  = {Compos. Math.},
  volume   = {147},
  number   = {3},
  pages    = {852--876},
  year     = {2011},
  doi      = {10.1112/S0010437X10005166},
  mrnumber = {2801403},
}

@article{LV,
  author   = {Leung, Naichung Conan and Vafa, Cumrun},
  title    = {Branes and toric geometry},
  journal  = {Adv. Theor. Math. Phys.},
  volume   = {2},
  number   = {1},
  pages    = {91--118},
  year     = {1998},
  doi      = {10.4310/ATMP.1998.v2.n1.a4},
  mrnumber = {1635926},
}

@article{lutz,
  author   = {Lutz, Wendelin},
  title    = {Mirrors to del {P}ezzo surfaces and the classification of {$T$}-polygons},
  journal  = {SIGMA Symmetry Integrability Geom. Methods Appl.},
  volume   = {20},
  pages    = {Paper No. 095, 20},
  year     = {2024},
  doi      = {10.3842/SIGMA.2024.095},
  mrnumber = {4843384},
}

@article{Mer,
  author   = {M{\'e}rindol, Jean-Yves},
  title    = {Les singularit{\'e}s simples elliptiques, leurs d{\'e}formations, les surfaces de del {P}ezzo et les transformations quadratiques},
  journal  = {Ann. Sci. {\'E}cole Norm. Sup. (4)},
  volume   = {15},
  number   = {1},
  pages    = {17--44},
  year     = {1982},
  url      = {http://www.numdam.org/item?id=ASENS_1982_4_15_1_17_0},
  mrnumber = {672474},
}

@article{Mizuno,
  author   = {Mizuno, Yuma},
  title    = {{$q$}-{P}ainlev{\'e} equations on cluster {P}oisson varieties via toric geometry},
  journal  = {Selecta Math. (N.S.)},
  volume   = {30},
  number   = {2},
  pages    = {Paper No. 19, 37},
  year     = {2024},
  doi      = {10.1007/s00029-023-00906-2},
  mrnumber = {4695875},
}

@article{Moch,
  author  = {Mochizuki, Takuro},
  title   = {Doubly periodic monopoles and {$q$}-difference modules},
  journal = {arXiv preprint arXiv:1902.03551},
  year    = {2019},
}

@article{morrison_seiberg,
  author   = {Morrison, David R. and Seiberg, Nathan},
  title    = {Extremal transitions and five-dimensional supersymmetric field theories},
  journal  = {Nuclear Phys. B},
  volume   = {483},
  number   = {1-2},
  pages    = {229--247},
  year     = {1997},
  doi      = {10.1016/S0550-3213(96)00592-5},
  mrnumber = {1439440},
}

@article{Murata,
  author   = {Murata, Mikio},
  title    = {Lax forms of the {$q$}-{P}ainlev{\'e} equations},
  journal  = {J. Phys. A},
  volume   = {42},
  number   = {11},
  pages    = {115201, 17},
  year     = {2009},
  doi      = {10.1088/1751-8113/42/11/115201},
  mrnumber = {2485835},
}

@article{Nar_loo,
  author   = {Naruki, Isao},
  title    = {Cross ratio variety as a moduli space of cubic surfaces},
  journal  = {Proc. Lond. Math. Soc. (3)},
  volume   = {45},
  number   = {1},
  pages    = {1--30},
  year     = {1982},
  note     = {With an appendix by Eduard Looijenga},
  doi      = {10.1112/plms/s3-45.1.1},
  mrnumber = {662660},
}

@article{ORS,
  author   = {Ohyama, Yousuke and Ramis, Jean-Pierre and Sauloy, Jacques},
  title    = {The space of monodromy data for the {J}imbo-{S}akai family of {$q$}-difference equations},
  journal  = {Ann. Fac. Sci. Toulouse Math. (6)},
  volume   = {29},
  number   = {5},
  pages    = {1119--1250},
  year     = {2020},
  doi      = {10.5802/afst.1659},
  mrnumber = {4245859},
}

@article{Orlov,
  author   = {Orlov, Dmitri O.},
  title    = {Projective bundles, monoidal transformations, and derived categories of coherent sheaves},
  journal  = {Izv. Ross. Akad. Nauk Ser. Mat.},
  volume   = {56},
  number   = {4},
  pages    = {852--862},
  year     = {1992},
  doi      = {10.1070/IM1993v041n01ABEH002182},
  mrnumber = {1208153},
}

@article{Poli,
  author   = {Polishchuk, Alexander},
  title    = {Poisson structures and birational morphisms associated with bundles on elliptic curves},
  journal  = {Internat. Math. Res. Notices},
  volume   = {1998},
  number   = {13},
  pages    = {683--703},
  year     = {1998},
  doi      = {10.1155/S1073792898000415},
  mrnumber = {1636545},
}

@article{Sak,
  author   = {Sakai, Hidetaka},
  title    = {Rational surfaces associated with affine root systems and geometry of the {P}ainlev{\'e} equations},
  journal  = {Comm. Math. Phys.},
  volume   = {220},
  number   = {1},
  pages    = {165--229},
  year     = {2001},
  doi      = {10.1007/s002200100446},
  mrnumber = {1882403},
}

@article{Sauloy,
  author   = {Sauloy, Jacques},
  title    = {La filtration canonique par les pentes d'un module aux {$q$}-diff{\'e}rences et le gradu{\'e} associ{\'e}},
  journal  = {Ann. Inst. Fourier (Grenoble)},
  volume   = {54},
  number   = {1},
  pages    = {181--210},
  year     = {2004},
  doi      = {10.5802/aif.2015},
  mrnumber = {2069126},
}

@book{SauloyBook,
  author    = {Sauloy, Jacques},
  title     = {Basic modern theory of linear complex analytic {$q$}-difference equations},
  series    = {Mathematical Surveys and Monographs},
  volume    = {287},
  pages     = {xxv+664},
  publisher = {American Mathematical Society},
  address   = {Providence, RI},
  year      = {2024},
  note      = {With a foreword by Jean-Pierre Ramis},
  mrnumber  = {4813033},
  isbn      = {978-1-4704-7840-7; 978-1-4704-7892-6},
}

@article{seiberg,
  author   = {Seiberg, Nathan},
  title    = {Five-dimensional {SUSY} field theories, non-trivial fixed points and string dynamics},
  journal  = {Phys. Lett. B},
  volume   = {388},
  number   = {4},
  pages    = {753--760},
  year     = {1996},
  doi      = {10.1016/S0370-2693(96)01215-4},
  mrnumber = {1421732},
}

@article{Simpson1992,
  author   = {Simpson, Carlos},
  title    = {Higgs bundles and local systems},
  journal  = {Publ. Math. Inst. Hautes {\'E}tudes Sci.},
  volume   = {75},
  pages    = {5--95},
  year     = {1992},
  doi      = {10.1007/BF02699491},
  mrnumber = {1179076},
}

@article{vdP,
  author   = {van der Put, Marius and Reversat, Marc},
  title    = {Galois theory of {$q$}-difference equations},
  journal  = {Ann. Fac. Sci. Toulouse Math. (6)},
  volume   = {16},
  number   = {3},
  pages    = {665--718},
  year     = {2007},
  mrnumber = {2379057},
}

@article{webster2026geometry,
  author  = {Webster, Ben},
  title   = {On the geometry of {C}oulomb branches},
  journal = {arXiv preprint arXiv:2607.15177},
  year    = {2026},
}
\end{document}